\newif\iflipics
\newif\iffull
\fulltrue
\lipicsfalse

\iflipics
\documentclass[a4paper,UKenglish,cleveref, autoref, thm-restate,notab]{socg-lipics-v2021}
\else
\documentclass{article}
\fi

\iflipics
\else
\usepackage[utf8]{inputenc}
\usepackage{amsfonts, amssymb, amsmath, amsthm}
\usepackage{mathtools}
\usepackage{enumerate}
\usepackage{graphicx}
\usepackage{fullpage}
\usepackage{verbatim}
\usepackage{hyperref}
\usepackage{tikz}
\usepackage[normalem]{ulem}
\hypersetup{colorlinks=true, linkcolor=red, urlcolor=blue, citecolor=blue, pdfpagemode=UseNone, pdfstartview=FitH, bookmarksopen=true}
\hypersetup{pdftitle=Title}

\usepackage{thm-restate}
\fi

\usepackage{framed}

\iflipics
  \let\oldframed\framed
  \let\oldendframed\endframed

  \renewenvironment{framed}{%
    \oldframed
    \internallinenumbers
    \addtolength{\linenumbersep}{\dimexpr\FrameSep+\FrameRule\relax}%
  }{%
    \par
    \oldendframed
  }
\fi

\iflipics
\else
\newtheorem*{theorem*}{Theorem}
\newtheorem{theorem}{Theorem}[section]

\newtheorem*{lemma*}{Lemma}
\newtheorem{lemma}[theorem]{Lemma}

\newtheorem*{proposition*}{Proposition}
\newtheorem{proposition}[theorem]{Proposition}
\newtheorem*{fact*}{Fact}

\newtheorem*{question*}{Question}

\newtheorem*{corollary*}{Corollary}
\newtheorem{corollary}[theorem]{Corollary}
\newtheorem*{claim*}{Claim}
\newtheorem{claim}[theorem]{Claim}

\theoremstyle{remark}
\newtheorem*{remark*}{Remark}
\newtheorem{remark}[theorem]{Remark}

\theoremstyle{definition}
\newtheorem*{definition*}{Definition}

\newtheorem*{observation*}{Observation}

\fi

\newcommand{\R}{\mathbb{R}}

\newcommand{\N}{\mathbb{N}}

\newcommand{\TT}{\mathcal{T}}

\newcommand{\lc}{\textsc{Link Complement} }

\newcommand{\EMB}{\textsc{EMB}}

\newcommand{\PREP}{\textsc{PREP}}
\newcommand{\Tstandard}{\mathcal{P}}

\DeclareMathOperator{\interior}{int}

\DeclareMathOperator{\id}{id}

\newif\ifcmnts
\cmntsfalse 
\ifcmnts
\newcommand{\marrow}{\marginpar{\boldmath$\longleftarrow$}}
\newcommand{\martin}[1]{\ifhmode\newline\fi\marrow
  \textsf{\textcolor{blue}{\bf
      Martin:} #1\newline}}
\newcommand{\arnaud}[1]{\ifhmode\newline\fi\marrow
  \textsf{\textcolor{red}{\bf
      Arnaud:} #1\newline}}
\newcommand{\red}[1]{\begingroup\color{red}#1\endgroup}
\newcommand{\blue}[1]{\begingroup\color{blue}#1\endgroup}
\newcommand{\magenta}[1]{\begingroup\color{magenta}#1\endgroup}
\else
\newcommand{\martin}[1]{}
\newcommand{\arnaud}[1]{}
\newcommand{\red}[1]{}
\newcommand{\blue}[1]{#1}
\newcommand{\magenta}[1]{}
\fi

\iflipics
\title{Recognition of Link Complements in Doubly Exponential Time}

\author{Anonymous Authors}{Anonymous Affiliations}{}{}{}

\authorrunning{Anonymous}

\Copyright{Anonymous}



\else
\title{Recognition of Link Complements in Doubly Exponential Time}
\author{Arnaud de Mesmay\thanks{Supported by the ANR-SNF project SUGAR (ANR-25-CE40-0416)
(SNF Grant number 200021E\_238147).}\,  and Martin Tancer\thanks{Supported by
the GA\v{C}R grant 25-16847S.}}

\fi 

\begin{document}

\maketitle{}

\begin{abstract}
  We investigate the \lc problem: given a triangulated connected $3$-manifold $X$ such that all its boundary components are tori, decide whether $X$ is homeomorphic to a link complement, or equivalently decide whether $X$ embeds into the $3$-sphere. Our main result is an algorithm to solve this problem in doubly exponential time. Previously, it was only known that the problem is decidable [\emph{Matou\v{s}ek, Sedgwick, Tancer, Wagner, J. ACM 2018}] and NP-hard [\emph{de Mesmay, Rieck, Sedgwick, Tancer, J. ACM 2020}].
\end{abstract}

\section{Introduction}
Despite significant progress in the past decades, the computational complexity of problems arising in low-dimensional topology and knot theory is still in general poorly understood. For instance, the \textsc{Unknot Recognition} problem (given a simple closed curve in $\mathbb{R}^3$, can it be deformed to a circle without creating self-intersections?) and the \textsc{3-Sphere Recognition} problem (given a triangulated $3$-manifold, is it homeomorphic to a $3$-dimensional sphere?)
are both known to belong to NP~\cite{hass1999computational,ivanov01,schleimer11}
as well as to co-NP\footnote{In the case of \textsc{3-Sphere Recognition}, this initially relied on the generalized Riemann
hypothesis~\cite{zentner18} but this requirement can now be circumvented~\cite{baldwin20263}.}~\cite{lackenby21,zentner18}. However, no polynomial time algorithm is known for these
problems. More strikingly, the best known algorithm for the \textsc{Knot Equivalence} problem (given two simple closed curves in $\mathbb{R}^3$, can one be deformed into the other without creating self-intersections?) is elementary recursive~\cite{kuperberg2019algorithmic} but the problem is not known to be NP-hard.

In this article, we investigate one such problem coming from $3$-dimensional topology where the gap between the best known algorithm and complexity lower bound is very significant. A \emph{knot} is a simple closed curve in the $3$-dimensional sphere\footnote{The study of knots and links is equivalent in $\mathbb{R}^3$ and $S^3$ and it is more customary to work with the latter for compactness.} $S^3$, and a \emph{link} $L$ is a union of knots, i.e., a set of disjoint simple closed curves in $S^3$. Two knots, or two links, are considered equivalent if there exists an ambient isotopy (informally, a continuous deformation) of $S^3$ sending one to the other. Given a link $L$, we denote by $N(L)$ an open regular neighborhood of $L$ in $S^3$, and the \emph{complement} of $L$ is the space $S^3 \setminus N(L)$. A link complement is thus a three-dimensional space (formally, a $3$-manifold with boundary) where all the boundaries are tori. A fundamental idea, underlying much of knot theory~\cite{rolfsen2003knots}, is that knots and links can be investigated by understanding the topology of their complements. For instance, the celebrated Gordon-Luecke theorem~\cite{mca1989knots} states that two knots are equivalent if and only if their complements are (orientation-preserving) homeomorphic. Thus it is natural to consider the following algorithmic problem:

\begin{framed}
  \lc
  
  \textbf{Input:} A triangulation of a $3$-manifold $X$ such that all the boundary components are tori.
  
  \textbf{Output:} Is $X$ homeomorphic to a link complement?
\end{framed}

The \lc problem also arises naturally from the point of view of embeddability problems, which generalize planarity testing~\cite{hopcroft1974efficient}. The problem \textsc{EMB}$(k,d)$, first investigated by Matou\v{s}ek, Tancer and Wagner~\cite{matousek2011hardness}, is to decide whether a given $k$-dimensional simplicial complex embeds into $\mathbb{R}^d$. It is now understood that the computational complexity of this problem varies drastically depending on the values of $k$ and $d$~\cite{matousek2011hardness,cadek2014polynomial,krvcal2013polynomial,vcadek2017algorithmic,mstw18,dmrst20} and that the case where $d=3$, first investigated by Matou\v{s}ek,
Sedgwick, Tancer and Wagner~\cite{mstw18}, is very different from the other cases. 

Now, it follows from a theorem of Fox~\cite{Fox1948imbedding} that a connected $3$-manifold with boundary tori embeds into $S^3$ if and only if it is a link complement. Therefore, \lc is a special case of the main problem treated by Matou\v{s}ek,
Sedgwick, Tancer and Wagner~\cite{mstw18} where we are given a triangulated $3$-manifold (with no constraint on the boundary) and need to decide whether it embeds in $S^3$. In that work, the authors showed that the problem is decidable but did
not provide any complexity bounds for their algorithm. By inspecting the
algorithm in~\cite{mstw18}, the complexity of the algorithm is at least a
tower of exponentials of height quadratic in $t$ where $t$ is the number of
tetrahedra in $X$. (Roughly speaking, a tower of exponentials of height linear
in $t$ is needed for a construction of a so-called annulus curve. Then the height
becomes quadratic because of the recursion in the algorithm: It guesses a so-called meridian, fills it with a (thickened) meridional disk and performs a
recursion.) Without modifying the algorithm, it does not seem that restricting to \lc and thus to toroidal boundary components would mean a significant
improvement regarding the complexity of the algorithm used in~\cite{mstw18}. We are not aware of any other algorithm for the \lc problem.

For a complexity lower bound, it has been proved by de Mesmay, Rieck,
Sedgwick and Tancer~\cite[Corollary~1.2]{dmrst20} that \lc is NP-hard. 

\paragraph*{Our results} The aim of this contribution is to provide an algorithm for \lc of doubly
exponential complexity:

\begin{theorem}
\label{t:main}
 There is an algorithm that for a given triangulated manifold $X$ with
  nonempty boundary\footnote{The case of empty boundary is not really
  interesting in this context. Indeed, if we do not consider $S^3$ as a link
  complement, then the answer is always NO. If we consider $S^3$ as a
  complement of the empty link, then our recognition problem is exactly
  \textsc{3-Sphere Recognition} for which we do not improve any bounds.} consisting of toroidal
  boundary components decides whether $X$ is a link component in time
  $2^{t2^{O(k)}}$ where $t$ is the number of tetrahedra in the triangulation
and $k$ is the number of boundary components. 
\end{theorem}

We conjecture that the problem \lc lies in the complexity class NP, but as we
shall see, our techniques fall short of that. This would be interesting given
that, as alluded to above, there are only few known natural NP-complete
problems in low-dimensional topology and knot theory
(see~\cite{agol2006computational,de2021unbearable}). Note that the complexity
of our algorithm improves if we fix the number of boundary components, and that
it is merely exponential in the case of a fixed number of boundaries. This could
mean that our algorithm could be practically feasible at least for small
instances.

\paragraph*{Related work} In addition to the work of Matou\v{s}ek et al.~\cite{mstw18} mentioned above, which is our main inspiration, we should also point out that Jaco and Sedgwick~\cite{js03} considered a
special case of \lc for $X$ with exactly one boundary component: this is thus the problem of recognizing \emph{knot} complements. Although they do not
provide complexity bounds, our work builds on some of their techniques. In~\cite[p.2396]{schick2015topologie}, it was announced that this problem of recognizing knot complements lies in NP, but as far as we know the proof has never been published.

A later article of Jaco, Rubinstein and Sedgwick~\cite{jrs09} provides algorithms to find planar surfaces in what they call link-manifolds, which are exactly our $3$-manifolds with toroidal boundaries. As we shall see, the search for such planar surfaces is closely related to our embeddability problem, yet the details differ and we cannot use their results directly in our algorithm.

More directly related to our work is a recent article of Dunfield, Obeidin and Rudd~\cite{dunfield2024computing}, which provides algorithms to compute diagrams of knots and links from triangulations of their complements. Their focus is more experimental than theoretical, in that they strive to provide algorithms which are implemented and effective in practice. But more importantly, a crucial difference between their work and ours is that in the case of links, their algorithm is provided in the input with a set of so-called \emph{meridional curves} on the boundary of the manifold. In contrast, we do \emph{not} assume that we are given these meridional curves, and actually finding them is the main focus of our algorithm and the source of the doubly-exponential complexity (note that finding these meridional curves is also the main source of the NP-hardness for \lc that is proved in~\cite{dmrst20}). Note that the exponential space lower bound that is provided in~\cite[Section~9]{dunfield2024computing} does not apply to our \lc problem since we do not aim at finding a diagram of the link.

More generally, in the past years, there has been an ever growing body of work establishing complexity results for problems in low-dimensional topology and in particular knot theory. Recent highlights include NP algorithms for recognizing a fixed link type~\cite{lackenby2026polynomial}, recognizing cusped non-hyperbolic manifolds~\cite{haraway2019complexity}, recognizing Seifert fibered spaces with boundary~\cite{jackson2025recognition}, elliptic~\cite{lackenby2025recognising} or fibered~\cite{baroni2026fibredness} manifolds, and we refer to the slightly older survey of Lackenby~\cite{lackenby2022algorithms} for an overview of the state of the art of this area.

\paragraph*{Acknowledgements.} We are grateful to Eric Sedgwick and Saul Schleimer for helpful discussions.

\section{Main ideas and the algorithm}
\label{s:sketch}
The purpose of this section is to sketch the main ideas needed for the proof of
Theorem~\ref{t:main}. Then we describe the actual algorithm needed in the proof\blue{, and a technical overview of the paper.}
However, the full description of the algorithm requires a number of
preliminaries which we do not provide in this section, thus some steps of the algorithm are only described informally.

\subsection{Main ideas}

\begin{figure}[ht]
\includegraphics[width=\textwidth]{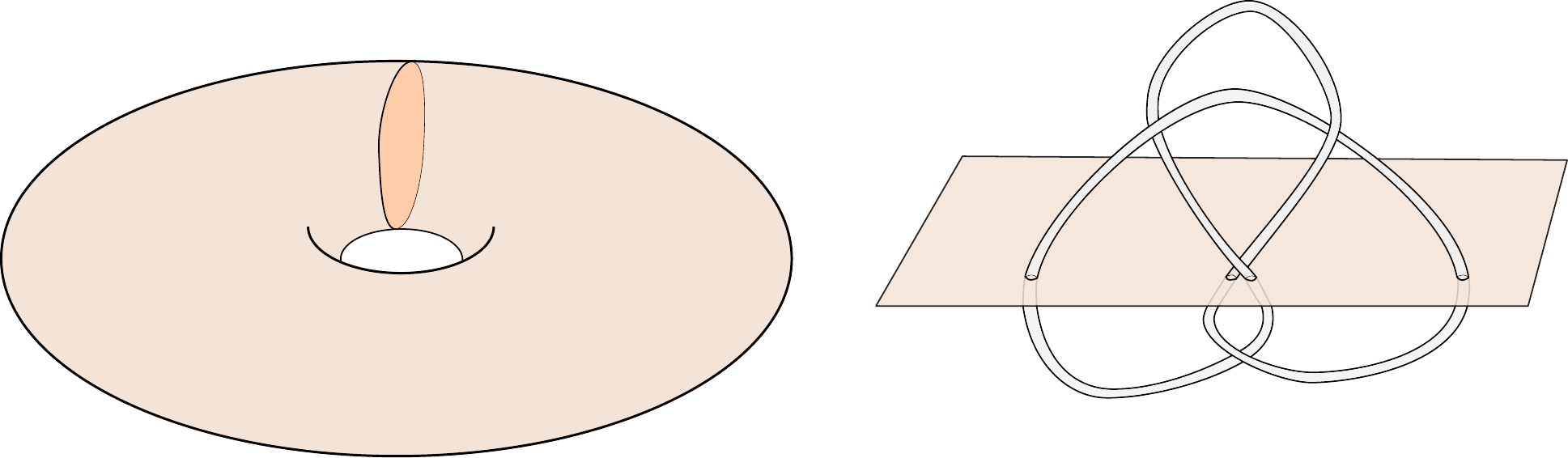}
\caption{Left: A single slope on the boundary of a solid torus bounds a disk. Right: The complement of the figure-eight knot embeds in $S^3$, and the pictured planar surface intersects its boundary in meridians.}
\label{F:meridional}
\end{figure}

\paragraph*{High level overview} The starting idea behind our algorithm is elementary. If a manifold $X$ with toroidal boundaries is a link complement, then after filling the boundaries with solid tori, we obtain $S^3$. Since testing whether a $3$-manifold is homeomorphic to $S^3$ is in NP~\cite{ivanov01,schleimer11}, this might seem to readily give an algorithm for \lc. However, there are many different ways to glue a solid torus on a torus boundary component, and different gluings will in general yield different manifolds. This gluing process, called \emph{Dehn filling}, can be controlled with one additional information. A \emph{slope} is a homotopy class of a simple closed curve on a torus. In a solid torus, there is exactly one slope on the boundary that bounds a disk, see Figure~\ref{F:meridional}, left. Specifying that slope fixes the homeomorphism class of the manifold after gluing in the solid torus. Therefore, the key challenge for the \lc problem is to find an appropriate set of slopes on the boundary tori, such that Dehn filling according to these slopes yields $S^3$.

On a high level, in order to do so, we proceed in a way similar to the one in~\cite{mstw18}. We first
need to reduce to the setting when the manifold $X$ is \emph{irreducible} and
\emph{boundary irreducible}. The first condition means that $X$ contains not 2-sphere that is \emph{essential}, i.e., that does not bound a 3-ball.
The second condition means that whenever a
curve $\gamma$ in $\partial X$ bounds a disk $D$ in $X$, it also bounds a disk
$D'$ in $\partial X$. 
Once $X$ satisfies these conditions, assuming that $X$ embeds in $S^3$, the main technical result in~\cite[Theorem~1.4]{mstw18} is to establish that there must be a short meridian. Here a \emph{meridian} is a slope $\mu$ on $\partial X$ such that $\mu$ bounds a disk in the complement of some embedding of $X$ into
$S^3$. In addition, ``short'' means that it does not intersect the 1-skeleton
of the triangulation of $X$ too many times---the number of these intersections
can be bounded by a suitable computable function. (This number of intersections
is called the \emph{length}.) Once we have a result on the
existence of the short meridian, we can try all possible candidates for the
meridian, fill them with a disk (or more precisely, we fill the corresponding
boundary component with a solid torus corresponding to this meridian) and then
we recursively continue on this manifold. If we arrive at a 3-sphere after
several choices of meridians, our manifold embeds in $S^3$. Otherwise, it does
not embed.

On a lower level, however, our approach significantly differs in details when compared
with~\cite{mstw18}.

\paragraph*{Short meridian curves} First of all, we need a significantly stronger upper bound on the length of
a short meridian when compared with~\cite{mstw18}. The main tool to bound the length
of a meridian is \emph{normal surface theory}~\cite{haken1961theorie,hass1999computational}. Roughly speaking, a normal
surface (or an almost normal surface) is a surface that meets each tetrahedron
of the triangulation of $X$ in nice pieces; we provide details in \iffull Section~\ref{ss:normal_curve_surface} \fi.
If an (irreducible and boundary irreducible) $3$-manifold $X$ embeds in $S^3$, then known results in low-dimensional topology show that there exists a planar normal or almost normal surface $P$ which meets $\partial X$
typically in meridians (possibly with a single exception), see Figure~\ref{F:meridional}, right. Furthermore, normal surface theory endows the set of (almost) normal surfaces with an additive structure, and allows us to decompose the surface $P$ into a set of \emph{fundamental surfaces} $F_j$, i.e., we can write $P = \sum k_j F_j$, where the $k_j$ are positive integers. Then it is a classical fact that there is at most an exponential number of fundamental surfaces, and that there is an exponential bound on the length of the boundary of each fundamental surface. Therefore, if we, in addition, manage to bound the coefficients $k_j$
in the decomposition, then we can bound the total length of the boundary of $P$ and
this allows us to deduce the existence of a short meridian. However, it is usually
not directly feasible to bound the coefficients $k_j$ absolutely. Instead, we strive for a bound that is relative to the number of boundary components of $P$, which will allow us to control the length of one of its boundary meridians (even though we have no control on the overall complexity of $P$). This is enough for our algorithm to proceed. Such a
bound is called an \emph{average length estimate}~\cite{js03,jrs09,mstw18}. In~\cite{mstw18}, the
average length estimate is performed with the aid of a so-called annulus curve,
mentioned in the introduction. This provides a computable upper bound but its order of growth is a tower of exponentials in the complexity of the input triangulation, which is much too large for our purpose.

In order to improve the complexity, in our average length estimate, we bypass the use of the annulus curve. It
turns out that the most difficult fundamental surfaces to be treated in the average
length estimate are annuli. In order to explain how to address such annuli, we
first explain how we treat triangulations. As is customary in algorithms in $3$-dimensional topology (see for example~\cite{burton2013computational,matveev2007algorithmic}), we work with triangulations which are more general than simplicial complexes (see \iffull Section~\ref{ss:normal_curve_surface} \fi). In particular, these generalized triangulations allow for one-vertex triangulations of the
boundary components, and in our setting we can assume that every boundary component is a torus with
one-vertex triangulation.\red{\footnote{In fact, we assume a bit more but this is
not important for the purpose of this sketch.}} (It is easy to achieve this.) This allows us to employ tools developed by Jaco and Sedgwick~\cite{js03} characterizing
normal curves in one-vertex triangulations of a torus. For annuli $A$ such
that both boundary components of $A$ are on the same component of $\partial X$, this allows us to show
that the boundary components of $A$ are parallel with some boundary component
of $P$ which in turn allows us to bound directly the length of the meridian on that
boundary component of $P$. It remains to bound coefficients for annuli $A$ with
their boundary in two different boundary components of $\partial X$. This
requires a bit more work and it can be decomposed in two steps. The first step
is to bound the coefficient in terms of the number of intersections of
(a slightly modified) $P$ and $A$ on $\partial X$. This is similar to the proof
of Lemma~11.10 in~\cite{mstw18} but here again, the structure of one-vertex triangulations of tori allows us to greatly simplify the argument, bypassing the need of the huge annulus curve. In the second step, we need to bound the
number of aforementioned intersections in terms of the number of boundary
components of $P$. One of the tools that we use is a description of how the regular
neighborhood of $A$ and the two affected boundary components may meet $P$. For
this we need to solve a certain Diophantine equation; see \iffull Lemma~\ref{l:diophantine}\fi.

\paragraph*{The inductive step} Apart from improving the bound on the length of the short meridian, we also have to
completely rework the recursion. It is no longer sufficient to say that once
we guess a short meridian, we fill the corresponding boundary component and we
apply the algorithm to the instance with a smaller number of boundary
components. The main difficulty is that the first guessed meridian may already
be of exponential size in the size of the input. Then we may need exponentially
many tetrahedra in order to fill the corresponding boundary component.
Consequently the bound on the length of the second guessed meridian may be
doubly exponential, for the third one it might be triply exponential, etc.

In order to avoid this problem, we proceed somewhat differently.
The arguments sketched above provide us with an exponential upper bound on the length of the first
meridian. We still \blue{want to} fill the corresponding boundary component, which may require
exponentially many tetrahedra, but we choose a particular one-vertex triangulation of the solid torus realizing the meridian, called a \emph{minimal layered solid torus}, studied by Jaco and Rubinstein~\cite{jr06}. A key property of such a minimal layered solid torus is that despite its possibly exponential size, there is a strong control on the planar normal surfaces inside and on their complexity, as was shown by Jaco and Sedgwick~\cite{js03} and in more detail by Jaco and Rubinstein~\cite{jr06}. This allows us to
introduce and use a new variant of a normal surface theory. We show that the
(almost) normal surfaces we are interested in cannot intersect the layered
solid torus in too complicated a way, and then we treat a minimal layered solid torus as a single
``cell'' (though not homeomorphic to a 3-ball) in which a planar normal
surface $P$ has a finite number of well understood possible pieces. In order to distinguish
this from the standard (almost) normal surface theory, we call these \emph{quasi
(almost) normal pieces}. This allows a decomposition of $P$ into quasi (almost)
normal fundamental surfaces. By adjusting the standard proof of Hass, Lagarias and
Pippenger~\cite{hass1999computational} on the size of fundamental surfaces, we can bound the size (more precisely the
weight) of fundamental surfaces and the number of fundamental surfaces. Crucially, this bound avoids the tower of exponentials blow-up in complexity of the naive approach. We then repeat this
procedure with a next meridian, etc. Our bounds, after a
fixed number of steps, are still exponential but the constant in the exponent
slightly grows. Altogether this aggregates to a doubly exponential bound until
we treat all boundary components. 

\paragraph*{Crushing} There is an additional difficulty in the aforementioned approach, in the fact that the
bound for the short meridian in the average length estimate requires working
with what is called a $0$-efficient triangulation~\cite{jr03}. Also, after filling some boundary
components, it may happen that the filled manifold is no longer irreducible or boundary
irreducible, which we also need. In order to get both the $0$-efficiency and the required topological properties, a standard approach is
to rely on an operation called \emph{crushing}~\cite{jr03,burton14}. For example, a $0$-efficient triangulation can be
(algorithmically) obtained by a repeated application of crushings on normal disks and normal spheres. However, this crushing operation is very destructive, and may interfere with the precise structure of minimal layered solid tori that we rely on in the quasi normal surface theory in the intermediate steps. If we crush without any restrictions, it is hard to keep track of what
happens with the layered solid tori, which might degenerate.  In order to avoid these
problems, we carefully pick which crushings are performed algorithmically
without really degenerating the layered solid tori and which crushings are
performed only for the purpose of the analysis of the algorithm---namely for
the proof of the upper bound on the length of the short meridian. (This makes
the algorithm slightly more complicated.)

  \subsection{The algorithm}
Now we describe the algorithm used in the proof of Theorem~\ref{t:main}. More
precisely, here we describe the main steps in the algorithm without providing
detailed implementation and without justifying some claims on these steps.
These missing items are supplied once we have enough preliminaries.

We
start with a preprocessing algorithm $\PREP(X)$. The algorithm $\PREP(X)$
either answers NO meaning that $X$ is not a link complement, or it returns an
orientable manifold $X'$ such that $X$ is a link complement if and only if $X'$
is a link complement; $X'$ has toroidal boundary components with 1-vertex
triangulations and \blue{$X'$ has $O(t)$ tetrahedra, where $t$ is the number of tetrahedra of $X$.}

\begin{framed}
$\PREP(X)$:
  \begin{itemize}
    \item[0a.] Test whether $X$ is connected and orientable. 

    If so, continue to the next step.

    If not, output FALSE.
  \item[0b.] Test whether the triangulation of every boundary component is a one-vertex
    triangulation, if it is so, return $X$. If not, modify $X$ to have this property by doing some local triangulations on the boundary, see Proposition\iffull~\ref{prop:preprocessing}\fi, thus
    obtaining $X'$, and return $X'$.
\end{itemize}
\end{framed}

Now we assume that $X$ is an orientable triangulated manifold such that $\partial X$ is a
collection of tori with one-vertex triangulations. (This holds in particular,
if $X$ is preprocessed but we drop the assumption that $X$ is connected.)  By a \emph{partial collection of slopes} on $\partial X$ we mean a
collection $\Gamma$ of nontrivial slopes on $\partial X$ such that for every
component of $\partial X$ there is at most one slope of $\Gamma$ in this boundary
component. Given a partial collection of slopes $\Gamma$, by $X(\Gamma)$ we denote the
triangulated manifold obtained from $X$ so that for each
slope $\gamma \in \Gamma$ we fill the component of $\partial X$ corresponding to
$\gamma$ with the minimal layered solid torus with slope $\gamma$.
Given a partial collection of slopes $\Gamma$, we say that $X$ is
\emph{$\Gamma$-irreducible}, if
for every $\Gamma' \subseteq \Gamma$, the manifold $X(\Gamma')$ is irreducible.
Equivalently $X$ is $\Gamma$-irreducible if none of the
$X(\Gamma')$ for $\Gamma' \subseteq \Gamma$ contain essential spheres.
Similarly, we say that $X$ is \emph{$\Gamma$-boundary irreducible}, if for
every $\Gamma' \subseteq \Gamma$, the manifold $X(\Gamma')$ is boundary
irreducible. \blue{We say that a nontrivial slope on $\partial X$ is
\emph{small}, if it intersects each edge of $\partial X$ at most twice. There
is a constant number of small slopes on each boundary component (namely six). Given a small slope $\gamma$ on
$\partial X$ and assuming that the triangulation of $X$ has $t$ tetrahedra, then
$X(\{\gamma\})$ has at most $t + c$ tetrahedra where $c$ is some (small)
constant that we do not enumerate explicitly.} A nontrivial slope which is not
small is \emph{large}.

Now we describe an algorithm $\EMB = \EMB(X, \Gamma)$ for the following problem:

On input, we are given a possibly
empty orientable triangulated manifold $X$ such that $\partial X$ is a
collection of tori with one-vertex triangulations, and in addition a partial
collection of \blue{large}\footnote{\blue{We make this distinction because some
technical ingredients in our proofs work only for large slopes. If we really want to run our
algorithm with $\Gamma$ that also contains small slopes, we can proceed as
follows: We identify the collection $\Gamma'$ of small slopes. Then we run
$\EMB(X(\Gamma'),\Gamma \setminus \Gamma')$.}} slopes $\Gamma$, possibly empty. We want to decide whether $X(\Gamma)$ embeds
into a disjoint union of copies of the $3$-sphere $S^3$. In general, the complexity of the algorithm depends on both $X$ and
$\Gamma$, not only $X(\Gamma)$.

As mentioned in the introduction, a connected 3-manifold with boundary tori
embeds into $S^3$ if and only if it is a link complement. 
\blue{Thus we can determine whether $X$ is link complement by running
$\PREP(X)$, obtaining $X'$, and then by running $\EMB(X', \emptyset)$. }
The
preprocessing starts with testing connectedness, but recursive calls might
decompose $X$ into multiple connected components. This is why at this stage, we
formulate $\EMB$ as detecting embeddability into a disjoint union of 3-spheres
and not just one $S^3$.

\begin{framed}
$\EMB(X, \Gamma)$:

  \begin{enumerate}[1.]
  \item 
    \label{step:conn}
    Test whether $X$ is nonempty and then test whether $X(\Gamma)$ (equivalently $X$) is connected. 

    Return TRUE if $X$ is empty.

    If $X$ is nonempty and disconnected, write $X(\Gamma) = X_1(\Gamma_1) \cup \cdots \cup
    X_{\ell}(\Gamma_\ell)$ as a
    disjoint union of $\ell > 1$ connected components where $\Gamma_1, \dots, \Gamma_\ell \subseteq \Gamma$. Return $\EMB(X_1, \Gamma_1) \wedge \cdots \wedge
    \EMB(X_\ell, \Gamma_\ell)$.

    If $X$ is nonempty and connected, continue to the next step.

  \item 
    \label{step:crush}
    Search for a (non-vertex-linking; defined later) normal sphere $N$ which is
    essential in $X(\Lambda)$ for some $\Lambda \subseteq \Gamma$. The test is also allowed to find a normal
    sphere $N$ which is not essential. However, it is required that whenever
    such an
    essential normal sphere exists, it finds some (non-vertex-linking)
    normal sphere. In addition, if $N$ exists, it can be chosen so that
    it intersects each layered solid torus corresponding to $\Lambda$ in
    \blue{ at least one meridional disk.}
      \red{meridional disks and each such
      intersection is nonempty (for a suitable choice of $\Lambda$).}

    If $N$ is found, set $Y := X(\Lambda)$. We apply Proposition\iffull~\ref{p:crush_ess_sphere}\fi, which roughly speaking controls the effect of crushing $X(\Gamma)$ along $N$, yielding a new triangulation $Y'$ and a partial collection of slopes $\Gamma'$. If this proposition yields the conclusion that $X(\Gamma)$ does not embed in $S^3$, return FALSE. Otherwise, let $Y'$ and
    $\Gamma'$ be as in Proposition\iffull~\ref{p:crush_ess_sphere}\fi, and return $\EMB(Y', \Gamma')$. 

    If $N$ is not found, $X$ is $\Gamma$-irreducible and continue with the next step.

 \item 
   \label{step:solid_torus}
   Using Proposition\iffull~\ref{p:recognizesolidtorus}\fi, test whether for any
   $\Lambda \subseteq \Gamma$, $X(\Lambda)$ is the solid torus and if so, test
    whether $X(\Gamma)$ is embeddable in $S^3$. (In this special case,
    either $\Lambda = \Gamma$ which immediately means that $X(\Gamma)$ embeds
    in $S^3$, or $\Gamma = \Lambda \cup \{\gamma\}$ for some $\gamma$. In the
    latter case we
    need to check whether $\gamma$ meets the meridional slope of $X(\Lambda)$
    nicely; the details are given in the proof of
    Proposition\iffull~\ref{p:recognizesolidtorus}\fi.)

   If not, $X$ is in addition $\Gamma$-boundary irreducible and continue to the
    next step.

  \item 
    \label{step:sphere}
    If $X(\Gamma)$ has an empty boundary, test whether $X(\Gamma)$ is homeomorphic to
    $S^3$ using Proposition\iffull~\ref{p:3-sphere}\fi. Return TRUE if so, otherwise return FALSE.
    
  \item 
    \label{step:meridian}
    Enumerate all connected \blue{non-contractible} curves $\gamma_1, \dots, \gamma_m$ on the boundary of $X(\Gamma)$ of length
    bounded by the short meridian theorem (Theorem\iffull~\ref{t:ale}\fi). \blue{Assume
    that $\gamma_1, \dots, \gamma_h$ are all the small slopes.}
    
    Return $\EMB(X(\{\gamma_1\}), \Gamma) \vee \cdots \vee \EMB(X(\{\gamma_h\}),
    \Gamma) \vee \EMB(X, \Gamma \cup
    \{\gamma_{h+1}\}) \vee \cdots \vee \EMB(X, \Gamma \cup
    \{\gamma_m\})$.

\end{enumerate}
\end{framed}

\iffull

\paragraph*{Organization of the paper}
We first recall the required preliminaries in Section~\ref{sec:prelim}, including the specific properties of layered solid tori that we rely on. and then introduce quasi (almost) normal surface theory in Section~\ref{s:quasi}. Two sections on crushing follow: Section~\ref{s:crush} investigates the crushing of spheres carried out in our algorithm $\EMB(X,\Gamma)$, while Section~\ref{s:irr+crush} studies the more delicate crushing to yield 0-efficiency, mostly used in the proof of the average length estimate. Then Section~\ref{sec:ale} is devoted to the proof of the average length estimate, with one technical proposition occupying the subsequent Section~\ref{sec:blackmagic}. Algorithms for solid torus and 3-sphere recognition are provided in Section~\ref{S:3-sphere}, and the final Section~\ref{S:correctness} wraps the analysis up, providing the proofs of correctness and complexity of our algorithm and thereby proving Theorem~\ref{t:main}.

\section{Preliminaries}\label{sec:prelim}

We make an effort to introduce and define the concepts that we use, but familiarity with geometric topology and low-dimensional topology will definitely help the reader. We refer the reader to standard textbooks, e.g., Hatcher~\cite{hatcher2002algebraic,hatcher2007notes} and Schultens~\cite{schultens2014introduction} for the topology and Matveev~\cite{matveev2007algorithmic} for an introduction to the algorithmic aspects.

\subsection{3-manifolds and their topology}
Throughout this paper, when we say $3$-manifold, we mean a compact $3$-manifold, possibly with boundary. Most of the time, the $3$-manifolds we work with are furthermore connected, orientable and the boundary components are homeomorphic to tori. Furthermore, every surface $S$ in a 3-manifold $X$ that we consider is properly embedded, i.e., it is embedded and its boundary satisfies $\partial S \subset \partial X$. \blue{By $|\partial S|$, we denote the number of boundary components of $S$}. A \emph{slope} $\sigma$ on a torus $T$ is an isotopy class of a simple closed curve on $T$. The $d$-sphere, denoted by $S^d$, is any $d$-manifold homeomorphic to $\{z \in \mathbb{R}^{d+1} \mid \|z\|=1\}$. The solid torus, denoted by $U$, is any $3$-manifold homeomorphic to $D^2 \times S^1$, where $D^2$ is a $2$-dimensional disk $\{z \in \mathbb{R}^2 \mid \|z\| \leq 1 \}$.

A 3-manifold $X$ is \emph{irreducible} if every sphere embedded in $X$ bounds a
ball, and it is \emph{boundary irreducible} if any curve in $\partial X$
bounding a disk in $X$ also bounds a disk in $\partial X$. A \emph{compression
disk} for a surface $S$ in $X$ is a disk $D \subset X$ such that $S \cap D
=\partial D$ and $\partial D$ is a non-contractible curve in $S$. A
\emph{boundary compression disk} for a surface $S$ in $X$ is a (not properly
embedded) disk $D \subset X$ such that $\partial D=s \cup m$, $S \cap D=s$ and
$D \cap \partial X=m$ where $s$ is an essential (i.e., not cobounding a disk in $S$ with an arc of $\partial S$) arc of $S$ and
$m$ is an arc of $\partial X$ (and thus $\partial m=\partial s$). A surface is
\emph{compressible}, resp. \emph{boundary compressible} if it has a compression
disk, resp. a boundary compression disk. Conversely, it is
\emph{incompressible}, resp. \emph{boundary incompressible}, if it has no
compression disk, resp. no boundary compression disk. A surface $S$ in $X$ is
\emph{essential} if it is incompressible, boundary incompressible, not a sphere
bounding a ball and not a disk co-bounding a ball with a disk of $\partial X$. A
properly embedded annulus in $X$ is \emph{boundary-parallel} if it can be
isotoped into $\partial X$.

The following lemma is standard, see for example Hatcher~\cite[Item (4), p.11]{hatcher2007notes}.
\begin{lemma}
\label{l:irred_incompress}
  Let $X$ be a connected $3$-manifold such that all its boundary components are tori. Assume
  that $X$ is irreducible. Then either $X$ is boundary irreducible, or it is
  the solid torus.
\end{lemma}

The following, significantly harder, lemma seems to be folklore and is for example stated without proof in Martelli~\cite[Proof of Theorem~3.1]{martelli2005links} or Jaco-Rubinstein-Sedgwick~\cite[p.39]{jrs09}.

\begin{lemma}
  \label{l:stronglemma}
  Let $X$ be an irreducible, connected, orientable $3$-manifold different from $T \times I$ such that all its boundary components are tori. Let $T$ be one of these boundary tori, and let $A_1$ and $A_2$ be two essential annuli, each with one boundary on $T$ and another boundary on another boundary component $T'$. Then $A_1$ and $A_2$ have the same slope on $T$.
\end{lemma}

For completeness, we provide a proof based on a theorem of Culler, Gordon, Luecke and Shalen~\cite{cgls87}.

\begin{proof}
  Let us denote by $r_1$ and $r_2$ the two boundary slopes of respectively $A_1$ and $A_2$ on $T$, and denote by $\Delta(s_1,s_2)$ the minimal number of intersections between two (simple closed curves representing) slopes $s_1$ and $s_2$. If $r_1$ and $r_2$ are different, then $\Delta(r_1,r_2) \neq 0$.  By Theorem~2.4.3 of~\cite{cgls87} and given the fact that $X$ is different from $T \times I$, we have that $\Delta(r_1,r_2)=1$ (by item (b)). Now, let $r_3$ be a slope on $T$ different from $r_1$ and $r_2$ such that $\Delta(r_1,r_3)=1$ while $\Delta(r_2,r_3) \neq 1$. Such a slope exists since we can choose a homology basis of $H_1(T)$ such that $r_1$ and $r_2$ have homology $(1,0)$ and $(0,1)$, and then any $r_3$ of homology $(k,1)$ for $k >1$ will do. Then we have that $T'$ is compressible in the manifolds obtained by filling $X$ along $r_1$, $r_2$ or $r_3$ because of the item (c) of Theorem~2.4.3 of~\cite{cgls87} and the fact that $\Delta(r_1,r_3)=1$. However, since $\Delta(r_2,r_3) \neq 1$, by item (b) of that theorem, $T'$ is incompressible, and we reach a contradiction. Therefore $r_1=r_2$.
\end{proof}

A two-sided surface $S$ in $X$ is \emph{bi-compressible} if it admits a pair of
disks which are either a compression disk or a boundary compression disk, one
on each side. It is \emph{simultaneously bi-compressible} if the two disks
can be chosen to be
disjoint. A surface is \emph{strongly irreducible} if it is bi-compressible
using compression disks but not simultaneously so. It is \emph{boundary
strongly irreducible} if it is bi-compressible (using either compression disks
or boundary compression disks) but not simultaneously so.

Let $L$ be a link in $S^3$, we denote a regular neighborhood of $L$ by $N(L)$. A surface $S$ in $S^3 \setminus N(L)$ is \emph{meridional} if every connected component of $\partial S$ bounds a disk in $N(L)$, and \emph{almost meridional} if all but at most one connected component of $\partial S$ bounds a disk in $N(L)$.

\begin{theorem}\label{th:PlanarMeridional}
  Let $X$ be an irreducible and boundary irreducible $3$-manifold which is homeomorphic to a link complement $S^3 \setminus N(L)$ for $L$ a link in $S^3$. Then there exists a connected planar almost meridional surface in $S^3 \setminus N(L)$ which is either
  \begin{enumerate}
  \item[(i)] essential, or
  \item[(ii)] strongly irreducible and boundary strongly irreducible.
  \end{enumerate}
\end{theorem}

\begin{proof}
  It follows from a theorem of Li~\cite[Proposition~3]{li2010thin}, that one of our two conclusions hold, or there exists a non-separating incompressible almost meridional planar surface. In our setting, as in~\cite{mstw18} (cf.~\cite[Lemma~4.5]{mstw18}), this last possibility implies that the first conclusion holds.
\end{proof}

\subsection{Triangulations and normal surface theory}
\label{ss:normal_curve_surface}

\paragraph*{Triangulations.} We work with a class of generalized triangulations which is a bit more general than simplicial complexes. This is not just a matter of convenience and is actually crucial for our algorithm, which relies on specific properties of particular one-vertex triangulations of solid tori. In this article, a \emph{triangulation} $\mathcal{T}$ consists of a set of $t$ tetrahedra and a collection of \emph{face gluings}: affine identifications of some or all of their $4t$ faces in pairs. We allow a face to be identified with another face of the same tetrahedron, and as a result of the face gluings, different edges and vertices become identified, possibly within the same tetrahedron. Actually, for most of the arguments we will work with triangulations with exactly one vertex on each boundary component, and no additional vertices. A triangulation $\mathcal{T}$ is a \emph{triangulation of a $3$-manifold $X$} if the topological space resulting from these affine identifications is homeomorphic to $X$. We will often identify a manifold and its triangulation, e.g., saying that in this case $X$ is a triangulated manifold, and talking about the tetrahedra of $X$, etc.

  \begin{figure}[ht]
    \begin{center}
      \includegraphics[height=2.5cm]{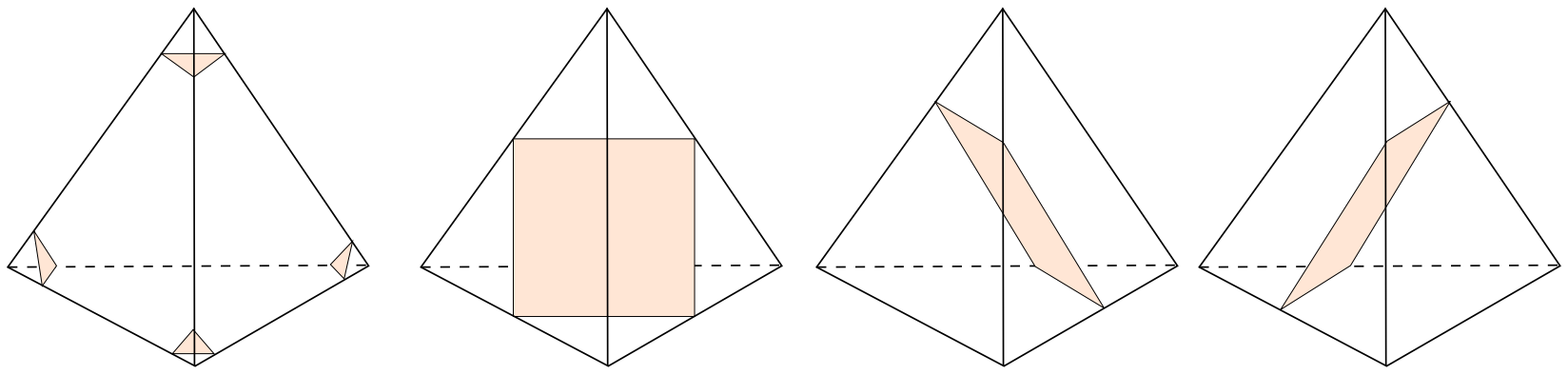}
      \caption{The seven different types of normal disks in a normal surface: four triangles and three quadrilaterals.}
      \label{fig:normal}
    \end{center}
  \end{figure}

  \blue{
The following standard proposition allows us to transform any triangulated manifold $X$ with toroidal boundary components to the case where each boundary component is a one-vertex triangulation.
  
  \begin{proposition}\label{prop:preprocessing}
    Given a triangulated manifold $X$ with $t$ tetrahedra where each boundary component is a torus, one can compute in polynomial time a triangulation $X'$ with at most $O(t)$ tetrahedra of the same manifold, where the triangulation of each boundary component is a one-vertex triangulation.
  \end{proposition}

  We refer to Haraway~\cite[Algorithm~3, Proposition~13]{haraway2014determining} for an algorithm and a proof in the setting of a single boundary torus; the techniques apply directly in the presence of more boundaries, adding at most $3$ tetrahedra on each boundary, hence our stated bound of $O(t)$.}

\paragraph*{Normal surface theory.}We will introduce in Section~\ref{s:quasi}
an extension of (almost) normal surface theory, so we first recall here the
standard notions of normal surface theory. Let $T$ denote a triangulation of a
$3$-manifold $X$ made of $t$ tetrahedra. A \emph{normal isotopy} is an isotopy
of $X$ that respects the structure of $T$, i.e., maps each vertex, edge, face
or tetrahedron of $T$ to itself. A surface $S$ in $X$ is \emph{normal} if it
intersects every tetrahedron of $T$ in a set of \emph{normal pieces}, which are
either triangles or quadrilaterals, as pictured in Figure~\ref{fig:normal}.
Up to a normal isotopy, there are four equivalence classes, called
\emph{types}, of triangles and three classes of quadrilaterals. A normal piece
intersects a face of $T$ in a \emph{normal arc}, of which there are three types
in each triangular face, up to a normal isotopy.

A normal surface can be described by a vector $v$ in $\mathbb{N}^{7t}$ counting the number of triangles and quadrilaterals in each tetrahedron. Such a vector naturally satisfies two sets of equations:

\begin{itemize}
\item The \emph{matching equations}, stipulating that for each non-boundary face $f$ of $T$, the number of pieces on each side intersecting $f$ along a type of normal arcs is equal on both sides. Such equations are all of the type $t_i+q_i=t_j+q_j$, where $t_i$ and $q_i$ denote the number of triangles (resp. quadrilaterals) of one given normal type in the $i$-th tetrahedron.
  \item The \emph{quadrilateral equations}, or \emph{compatibility conditions} stipulating that at most one type of quadrilateral is non-zero in each tetrahedron.
\end{itemize}

The quadrilateral equations follow from the fact that normal surfaces are embedded, while the matching equations follow from the fact that they are properly embedded. A standard fact~\cite[Hauptsatz~2]{haken1961theorie}~\cite[Theorem~5.1]{hass1999computational} is that any \emph{normal vector} $v \in \mathbb{N}^{7t}$ satisfying these two sets of equations corresponds to a unique normal surface (up to normal isotopy). Two normal surfaces $S_1$ and $S_2$ are \emph{compatible} if the sum of their vectors satisfy the quadrilateral conditions. In that case, their sum corresponds to a unique normal surface (up to a normal isotopy) called the \emph{Haken sum} and denoted by $S_1+S_2$. 

  \begin{figure}[ht]
    \begin{center}
      \includegraphics[height=2.5cm]{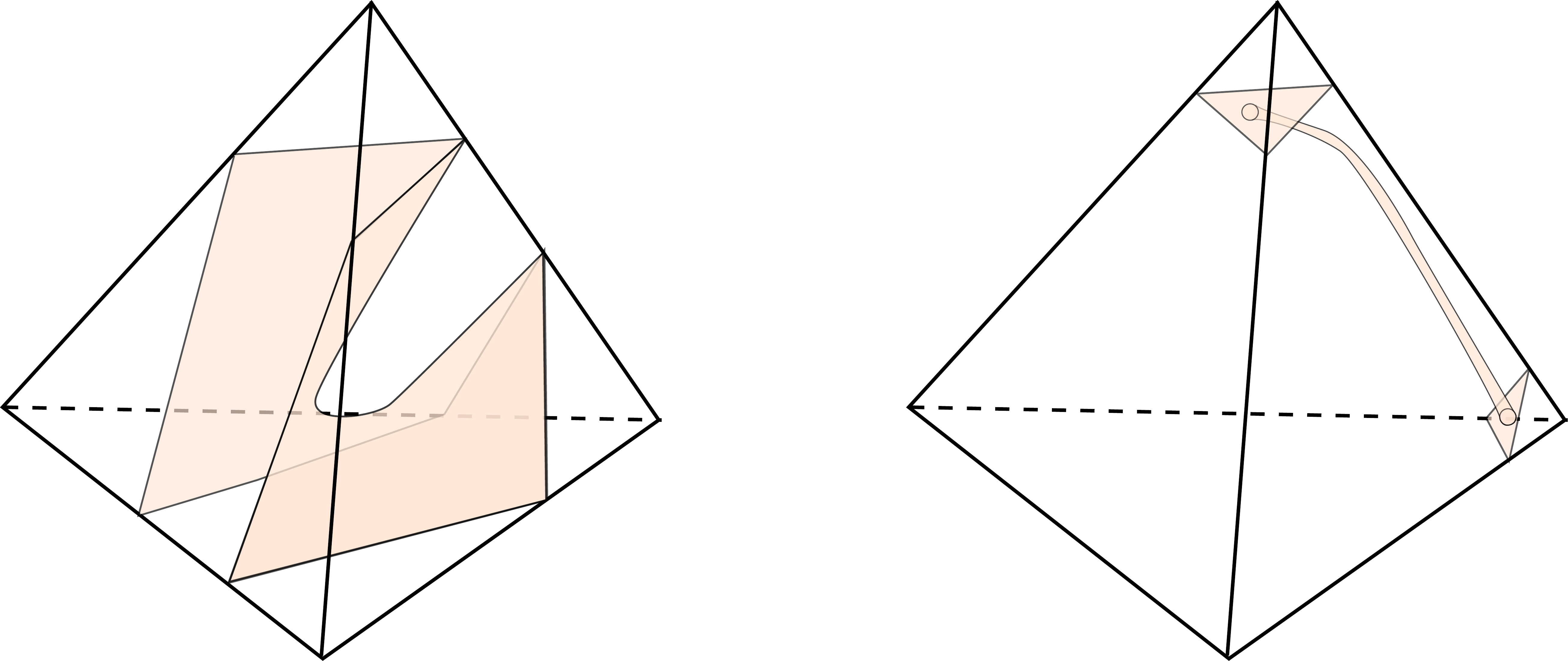}
      \caption{In an almost normal surface, exactly one exceptional piece is allowed in exactly one tetrahedron. It can be an octagon (left) or a pair of normal disks tubed together (right).}
      \label{fig:almostnormal}
    \end{center}
  \end{figure}

A surface $S$ in $X$ is \emph{almost normal} if it is normal except maybe in
one tetrahedron $\tau$, where it is allowed, in addition to the triangles and
quadrilaterals, to have exactly one \emph{exceptional piece} \blue{(also called
\emph{almost normal piece})}. This piece is
either an octagon, which can come in three types, or a pair of normal pieces
tubed together, see Figure~\ref{fig:almostnormal}, which come in $25$ types
(two quadrilaterals of different types intersect and cannot be tubed together).
As for normal surfaces, every almost normal surface corresponds to an
\emph{almost normal vector} $v \in \mathbb{N}^{O(t)}$, subject to matching
equations and compatibility conditions, with the one added condition that there
is at most one exceptional piece in at most one tetrahedron.

\blue{
\begin{remark}\label{remark:ambiguity} In
contrast to the case of normal surfaces, due to the ambiguous placement of the tube, a given almost normal vector might
correspond to different almost normal surfaces, even up to a normal isotopy. In general, this ambiguity will have no impact on our arguments: in the rest of the text, when we work with \emph{the} almost normal surface corresponding to an almost normal vector, we mean that the placement of the tube can be chosen arbitrarily.
\end{remark}}

A normal surface is \emph{vertex-linking} if it is normally isotopic to the boundary of a regular neighborhood of a vertex. A vertex-linking normal surface is a sphere if the vertex is interior to the manifold, and a disk if the vertex lies on the boundary. 

A key feature of normal surface theory is that topologically interesting surfaces in a 3-manifold can be \emph{normalized}, i.e., found among (almost) normal surfaces, as stated in the following theorem.

\begin{theorem}\label{th:normalization}
Let $X$ be \blue{an irreducible and boundary irreducible} $3$-manifold with a triangulation $\mathcal{T}$, whose boundary is a collection of tori with one-vertex triangulations. An essential surface $S$ in $X$ is isotopic to a normal surface. If $X$ is furthermore orientable, then an orientable, connected, strongly irreducible and boundary strongly irreducible surface $S$ that is not contained in a ball is isotopic to an almost normal surface. 
\end{theorem}

The essential case is originally due to Haken~\cite{haken1961theorie} (see for example~\cite[Proposition~7.1]{mstw18}), while the case of strongly irreducible and boundary strongly irreducible surfaces follows from a theorem of Bachman, Derby-Talbot and Sedgwick~\cite{bachman2013almost}.

\paragraph*{0-efficient triangulations of $3$-manifolds.}
A triangulation $\mathcal{T}$ of a $3$-manifold, possibly with boundary, is \emph{0-efficient} if the only normal spheres are vertex-linking spheres and the only normal disks are vertex-linking disks. This is a very strong condition, and in the case where the boundary is non-empty and has no spherical components (which will always be the case in this paper), it implies that there are actually no normal spheres, and that there is exactly one vertex on each boundary component (see Jaco and Rubinstein~\cite[Proposition~5.15]{jr03}). The use of 0-efficiency drastically simplifies the arguments in normal surface theory, and it will play an important role in the analysis, in particular in the proof of the short meridian theorem and the algorithm for $3$-sphere recognition.

\subsection{Normal curves on the standard torus}\label{ss:normalcurves} In this article, we will always work with triangulated $3$-manifolds whose boundaries are tori endowed with $1$-vertex triangulations. The boundaries of normal surfaces in these manifolds therefore lead to \emph{normal curves} on tori, which we now describe.

Up to homeomorphism, the torus can be endowed with a one-vertex triangulation in
a unique way, and we call it the \emph{standard triangulation} of the
torus, it has two triangles and three edges. We denote this standard triangulation by $\Tstandard$, or, by a slight abuse of notation, simply by $T$ when it poses no ambiguity. As in the three-dimensional case, a \emph{normal isotopy} is an isotopy that respects the triangulation. The \emph{length} of a simple closed curve
intersecting a triangulation transversely is its number of intersections with
the triangulation. A simple closed curve is \emph{tight} if it has minimal
length within its isotopy class. In a \blue{noncontractible} tight curve, it is easy to see that every
connected component in a triangle connects two different edges (such a curve is
called a \emph{normal curve}). Furthermore, in the standard
triangulation, the
isotopy class determines uniquely the normal isotopy class of a tight curve
(see for example~\cite[Lemma~3.5]{js03}). Recall that a \emph{slope} is an isotopy class of a simple closed curve on $T$. A slope on the standard triangulation of the torus is \emph{trivial} if it is contractible, and in that case there is a unique normal curve representing it: the vertex-linking curve~\cite[Lemma~3.4]{js03}, which is normally isotopic to the boundary of a regular neighborhood of the vertex.

It follows that a normal curve on $\Tstandard$ can be uniquely described up to isotopy by a \emph{normal vector} encoding the number of arcs connecting each pair of edges in each triangle. This vector lives in $\mathbb{N}^6$ and satisfies a set of linear matching conditions similar to those for surfaces (there are no non-linear conditions in the realm of normal curves). Conversely, any vector satisfying these equations corresponds uniquely to a disjoint union of normal curves (up to normal isotopy).

In order to adopt a consistent yet simple terminology, we will use the word
slope for (normal isotopy class of) a simple closed normal curve, while when we
say normal curves we allow multicurves, i.e., (normal isotopy class of) a
disjoint union of simple closed tight curves. Then, for any pair $v_1$ and
$v_2$ of vectors describing normal curves $\gamma_1$ and $\gamma_2$, we can
define their Haken sum, which is a normal curve denoted by $\gamma_1+\gamma_2$
corresponding to the vector $v_1+v_2$. This additive structure is the same as
the additive structure described above for normal surfaces, in the sense that
if $S_1$ and $S_2$ are normal surfaces and $\partial$ denotes the boundary,
$\partial (S_1 +S_2)=\partial S_1 + \partial S_2$. The \emph{complexity}, or
\emph{length} of a normal curve or a slope $\gamma$ is the length of a
(collection of) tight curve(s) representing it, it is denoted with
$\|\gamma\|$.

A normal curve is \emph{essential} if none of its connected components is trivial. Two normal curves, or two slopes,  are \emph{complementary} if the addition of their normal vectors is a union of trivial curves.

If $v_1$ and $v_2$ are vectors of disjoint normal curves, then $v_1+v_2$ is simply the vector of their disjoint union. Since a trivial curve is vertex-linking, and a vertex-linking curve can always be normally isotoped to be disjoint from any other normal curve, it follows that if $v$ is the vector of an essential normal curve and $v=v_1+v_2$ for nonzero normal vectors $v_1$ and $v_2$, then both $v_1$ and $v_2$ are essential. 

If $v_1$ and $v_2$ are vectors of normal curves that are not disjoint (and
cannot be made disjoint by normal isotopies), then understanding the normal
curve of vector $v_1+v_2$ requires more work. We first choose normal curves
$\gamma_1$ and $\gamma_2$ of vectors $v_1$ and $v_2$, so that $\gamma_1$ and
$\gamma_2$ are \emph{snug}: this means that their intersections are transverse,
avoid the $1$-skeleton of $\Tstandard$, and the number of intersections between
$\gamma_1$ and $\gamma_2$ is minimized under normal isotopy (and thus also
under isotopy). Each intersection between $\gamma_1$ and $\gamma_2$ can be
resolved in two possible ways: locally a $\times$ is transformed into $\asymp$
or $\mathrel{\rotatebox[origin=c]{90}{$\asymp$}}$ (this is generally called a
\emph{switch} or an \emph{exchange}). Since the two arcs involved in an
intersection are arcs joining distinct edges of a triangle, there must be an
edge incident to two arcs, and therefore exactly one of the two exchanges,
called the \emph{regular exchange} yields a normal curve. Then a classical fact of normal surface theory (see for example~\cite{jaco1984algorithm,jaco1995algorithms}) is that one can obtain
a normal curve $\gamma$ of normal vector $v_1+v_2$ by doing regular exchanges
at each intersection of a snug placement of $\gamma_1$ and $\gamma_2$.

The \emph{normal sign} of an intersection between two snug normal curves $\gamma_1$ and $\gamma_2$ is determined by which of the two possible exchanges is regular: if we place $\gamma_1$ horizontally and $\gamma_2$ vertically, we say that they intersect \emph{positively} if the regular exchange at that intersection connects the southwest quadrant to the northeast quadrant, and they intersect \emph{negatively} otherwise. This is well-defined up to a choice of orientation of the surface (which in our case will always be induced by an orientation of a $3$-manifold), and is flipped when one flips the ordering of the two curves. The following lemma, which is specific to the standard triangulation $\Tstandard$ of the torus, will be key in our arguments.

\begin{lemma}\label{l:normalsigns}
Let $\gamma_1$ and $\gamma_2$ be two normal curves on $\Tstandard$ such that $\gamma_1+\gamma_2$ is essential. Then all the intersections of (snug normal curves representing) any two of $\gamma_1$, $\gamma_2$ and $\gamma_1+\gamma_2$ are of the same normal sign.
\end{lemma}

\begin{figure}
  \begin{center}
    \def\svgwidth{\textwidth}
    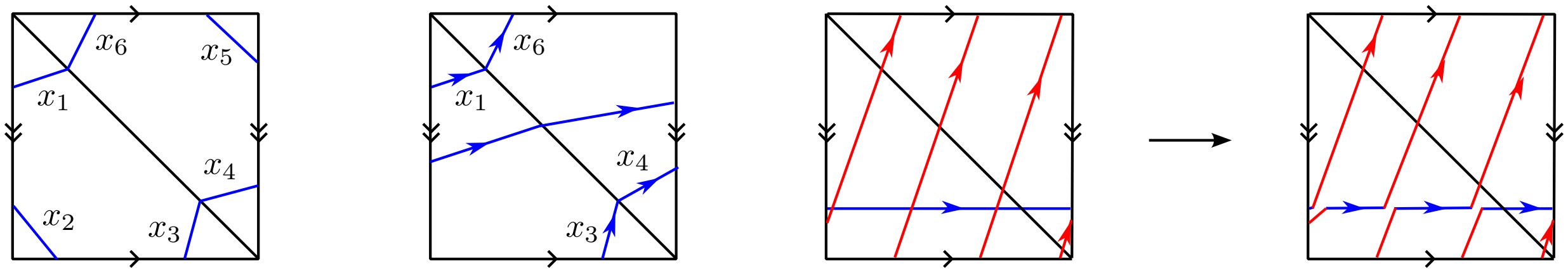
  \end{center}
  \caption{Left: the six types of normal arcs on a torus. Middle: Orienting arcs in the absence of the arcs $2$ and $5$. Right: The regular exchange matches the orientation-preserving exchange.}
  \label{fig:normalcurves}
\end{figure}

\begin{proof}
  The proof follows arguments from Jaco and Sedgwick~\cite[Section~3]{js03}. Since $\Tstandard$ consists of two triangles, there are six types of normal arcs as pictured in the left of Figure~\ref{fig:normalcurves}, and a normal vector consists of six coordinates. One can write down the matching equations

  \[ x_1+x_2=x_4+x_5,\ x_1+x_3=x_4+x_6\textrm{ and } x_2+x_3=x_5+x_6,\]
which reduce to $x_1=x_4$, $x_2=x_5$ and $x_3=x_6$. It follows that since $\gamma_1+\gamma_2$ is essential and the trivial curve has normal coordinates $(1,1,1,1,1,1)$, there are two types of normal arcs that are absent in both $\gamma_1$ and $\gamma_2$, and thus also in $\gamma_1+\gamma_2$. Due to symmetry, without loss of generality we can assume that normal arcs of coordinates $2$ and $5$ are absent, and call such a normal curve \emph{pure}. For any pure normal curve $\delta$, this absence allows us to choose an orientation leading to consistent orientations for each of the four types of normal arcs, as pictured in the middle Figure~\ref{fig:normalcurves}. Then, for any two pure normal curves, the regular exchange is always the one that respects this choice of orientation, as pictured in the right of Figure~\ref{fig:normalcurves}. Finally, we observe that when we choose snug normal curves representing two pure normal curves $\delta_1$ and $\delta_2$ and orient them, all the intersections have the same algebraic sign  (this is obvious for example if we choose them so that each normal arc of $\delta_1$, respectively $\delta_2$, is drawn linearly with the same slope in the classical square representation of the torus, see Figure~\ref{fig:normalcurves}). This leads to all intersections of $\delta_1$ and $\delta_2$ (which can in particular be any two of  $\gamma_1$, $\gamma_2$ and $\gamma_1+\gamma_2$) displaying locally the same orientations, and since the regular exchange respects the orientation, all the intersections have the same normal sign.
\end{proof}

\begin{remark}\label{remark:bitcomplexity} A key feature of normal curve and normal surface theory is that it inherently allows for exponential compression. Indeed a(n) (almost) normal surface $S$ corresponding to a normal vector $v \in \mathbb{N}^{O(t)}$ with all coordinates bounded by some integer $M$, can be encoded using $O(t \log M)$ bits. Similarly, the normal vectors corresponding to slopes allow to encode slopes of exponential complexity in polynomial space. Throughout this article, whenever normal curves, slopes and normal surfaces appear in our algorithms, they are encoded using this compression. Furthermore, we distinguish their \emph{complexity}, or \emph{weight}, which is the sum of the coordinates of the normal vector, and their \emph{bit-complexity}, which is the number of bits required to encode them and is therefore logarithmic in the size of the coordinates.

Due to this compression, given a normal curve or surface, determining anything about their topology, for example their connectedness, in time polynomial in their \emph{bit-complexity} is a significant challenge, for which many specific techniques have been designed, see for example~\cite{agol2006computational,schaefer2002algorithms,erickson13}. However, doing so in time polynomial in their \emph{complexity} is straightforward: one can simply build the full combinatorial description of the surface from the normal coordinates and recognize it with standard techniques (e.g., union-find for connectedness, and computing Euler characteristic and counting the number of boundaries for the genus). We will appeal to such recognition routines multiple times in our algorithm. \blue{Note that this ill-defined for almost normal surfaces with tubes (see Remark~\ref{remark:ambiguity}), since the topology might depend on where the tube is: fortunately, throughout this paper those surfaces only occur in the proofs and never in the algorithms.}
\end{remark}

\subsection{Layered solid tori}\label{ss:lst}

We will make use of a specific family of triangulations of the solid torus studied by Jaco and Rubinstein~\cite{jr06}. For $\mathcal{P}$ a one-vertex triangulation of a torus $T$ and $\mu$ a slope on $T$, recall that $\mu$ is \emph{small} if it intersects each edge of $\mathcal{P}$ at most twice. Otherwise we say that it is \emph{large}.  A disk in a solid torus $U=D^2 \times \mathbb{S}^1$ is \emph{meridional} if it is isotopic to $D^2 \times \{0\}$. A \emph{meridian} is a slope on $\partial U$ bounding a meridional disk, it is unique up to isotopy. A \emph{longitude} is a slope on $\partial U$ intersecting a meridian exactly once, it is \emph{not} unique (but in some settings there are choices more natural than others). We summarize the properties that we will use in the following proposition.

\begin{proposition}\label{prop:LST}
  Let $\mathcal{P}$ denote the one-vertex triangulation of a torus $T$, and
  denote by $\mu$ a nontrivial slope of $T$. Then there exists a triangulation $\mathcal{T(\mu)}$ of the solid torus, called the \emph{minimal layered solid torus with meridional slope $\mu$}, with the following properties:
  \begin{enumerate}
\item\label{item:boundary} There is an isomorphism between $\partial \mathcal{T(\mu)}$ and $\mathcal{P}$, and it takes $\mu$ to the meridional slope of $\mathcal{T(\mu)}$.
\item\label{item:complexity} The triangulation $\mathcal{T(\mu)}$ consists of a single vertex and $O(\|\mu\|)$ tetrahedra.
\item\label{item:disks} The normal disks in $\mathcal{T(\mu)}$ are either meridional disks or vertex-linking disks around the unique vertex. The normal meridional disk is unique up to normal isotopy.
  \item\label{item:surfaces1} The connected planar normal surfaces in $\mathcal{T(\mu)}$ are either disks or boundary-parallel annuli, and have boundary slopes of complexity $O(\|\mu\|)$. For each boundary slope, there is at most one such boundary-parallel annulus up to normal isotopy.
  \item\label{item:surfaces2} The connected planar almost normal surfaces in $\mathcal{T(\mu)}$ have at most four boundary components, and have boundary slopes of complexity $O(\|\mu\|)$. For each combination of at most four boundary slopes, there are $O(1)$ types of corresponding connected planar almost normal surfaces with an octagon, up to normal isotopy.
\end{enumerate}

Furthermore, if the slope is large, we also have the following property:
  \begin{enumerate}
    \setcounter{enumi}{5}
\item\label{item:meridional} The normal meridional disk has quadrilaterals in each tetrahedron of $\mathcal{T(\mu)}$.
  \end{enumerate}
\end{proposition}

We insist here on two points: first, the enumeration of (almost) planar normal surfaces in Items~\ref{item:surfaces1} and~\ref{item:surfaces2} applies to all connected (almost) normal surfaces and not just fundamental ones, and second, the complexity of boundary slopes in Items~\ref{item:surfaces1} and~\ref{item:surfaces2} is $O(\|\mu\|)$, while applying the bound of item~\ref{item:complexity} and standard arguments bounding the size of fundamental normal surface (see the upcoming Theorem~\ref{th:fundamental}) would give a bound that is exponential in $\|\mu\|$. These two features make layered solid tori very convenient for our purposes.

The restriction on the slope being large comes from the fact that two specific minimal triangulations, called $1/1$ and $0/1$ by Jaco and Rubinstein~\cite{jr06} are somewhat degenerate; when we encounter them we will proceed differently. Jaco and Rubinstein~\cite{jr06} also define more general layered solid tori which may be not minimal and have more tetrahedra (in particular they may not satisfy Item~\ref{item:complexity}), but throughout this paper we will exclusively deal with the minimal layered solid tori described in Proposition~\ref{prop:LST}, and therefore will omit the word minimal for the sake of concision.

Before proving this proposition, it is convenient to introduce the following object. We think of the circle $\mathbb{S}^1=\partial \mathbb{D}^2$ as being a projective version of the line $\mathbb{R}$ and place all the rational numbers $a/b$ with $gcd(a,b)=1$ on it, as well as a special point at infinity which we denote by $1/0$. The \emph{Farey tessellation} is obtained by drawing inside the disk $\mathbb{D}^2$ an edge between each pair of rationals $a/b$ and $a'/b'$ such that $|ab'-a'b|=1$. This decomposes $\mathbb{D}^2$ into triangles connecting two rationals $\frac{a}{b}, \frac{a'}{b'}$ and their \emph{mediant} $\frac{a''}{b''}:=\frac{a+a'}{b+b'}$, see Figure~\ref{F:farey}.

\begin{figure}[ht]
  \begin{center}
    \def\svgwidth{8cm}
    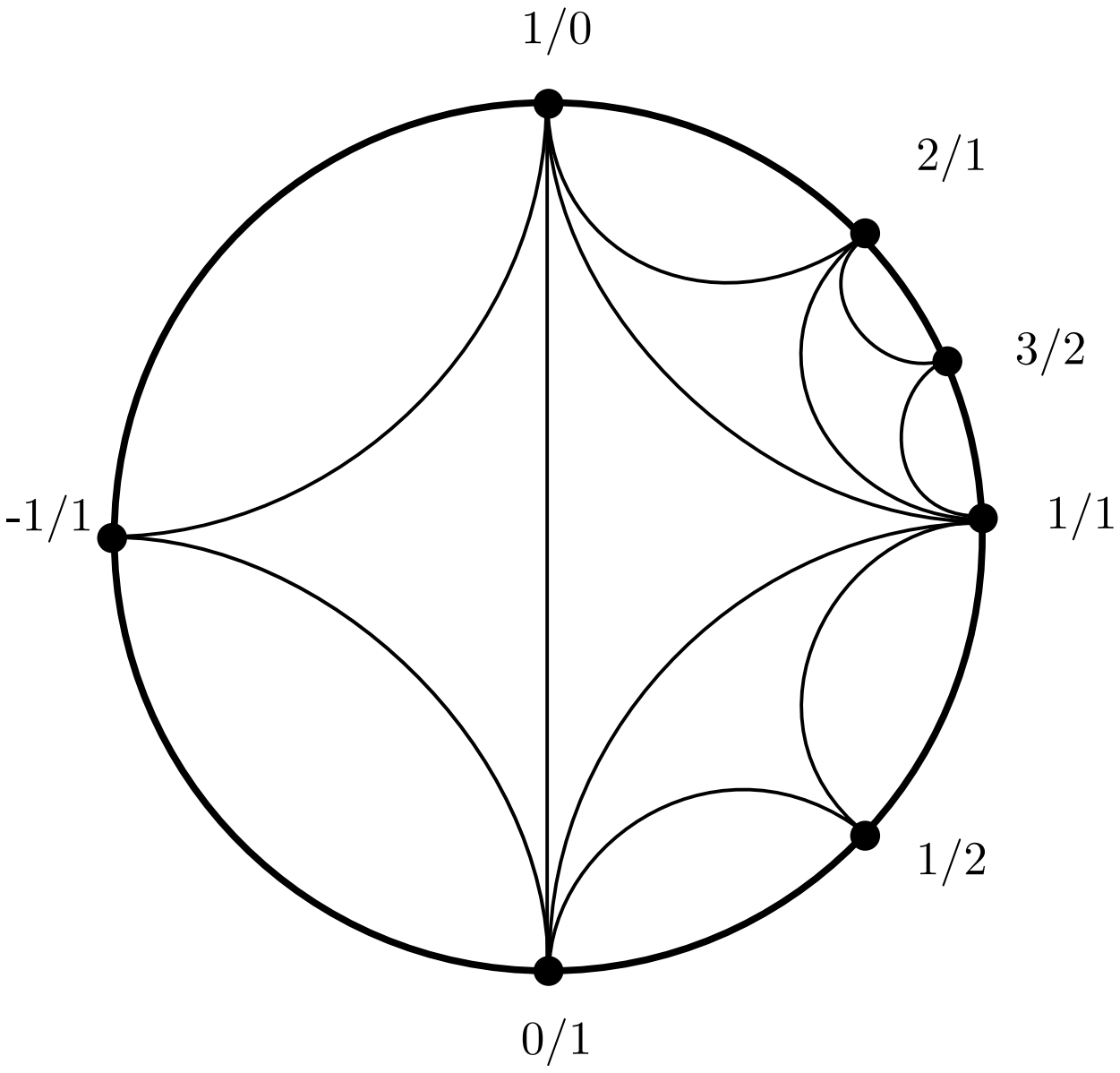
    \caption{A small portion of the Farey tessellation.}
    \label{F:farey}
    \end{center}
\end{figure}

\begin{proof}
  These results, and many more, have been proved by Jaco and Rubinstein~\cite{jr06}. Here, we explain where to find the statements that we need in that work. Item~\ref{item:boundary} is Proposition~4.2 in~\cite{jr06} which is reproved just afterwards in their Theorem~4.3.

  In order to obtain the complexity bound of item~\ref{item:complexity}, we recall how $\mathcal{T(\mu)}$ is defined. Let $p,q$ and $p+q$ denote the number of intersections of $\mu$ with the three edges of $\mathcal{P}$. It is standard that except\footnote{The cases $\{0,1,1\}$ and $\{1,1,2\}$ correspond to a pair of somewhat degenerate minimal layered solid tori with two tetrahedra, described by Jaco and Rubinstein in~\cite[Section~4.2]{jr06}. They also satisfy the items~1-5 that we list~\cite[Lemma~5.2, Theorem~5.3, Theorem~5.7]{jr06}. The last item excludes them via the largeness assumption.} for the triples $\{0,1,1\}$ and $\{1,1,2\}$, $p$ and $q$ are relatively prime and we can assume that $0<p<q$. We \emph{layer} one tetrahedron on $\mathcal{P}^{(0)}:=\mathcal{P}$, i.e., we attach one edge of the tetrahedron and its two adjacent faces to one edge of $\mathcal{P}$ and its two adjacent faces. There are three non-isomorphic ways of doing that, corresponding to the three edges of $\mathcal{P}$. When one layers on the edge intersecting $p+q$ times the meridional slope, we obtain a triangulation of a pinched $T \times [0,1]$, with one boundary $\mathcal{P}^{(0)}$ and a new one-vertex boundary torus $\mathcal{P}^{(1)}$, with these two boundaries meeting at a pinching point which is the vertex. The slope $\mu$ can be defined on $\mathcal{P}^{(1)}$ by isotopy from $\mathcal{P}^{(0)}$, and Jaco and Rubinstein prove~\cite[pp.15-16]{jr06} that the three edges of $\mathcal{P}^{(1)}$ intersect the slope $\mu$ respectively $p$, $q$ and $q-p$ times.

  One sees from this construction that each layering step amounts to applying the Euclidean algorithm to $p$ and $q$, where we decompose each step as a subtraction rather than a division. Without loss of generality we can assume that $q>p$, and after $O(q)=O(\|\mu\|)$ steps, we arrive to a triangulation of a pinched $T \times [0,1]$, where one boundary is $\mathcal{P}^{(0)}$ and the other, $\mathcal{P}^{(t)}$, has edges intersecting $\mu$ respectively $2,1$ and $1$ times. Finally, the two triangles of $\mathcal{P}^{(t)}$ can be glued together with a twist so as to form a Möbius band. This can here again be done in three different ways, and Jaco and Rubinstein prove~\cite[Section~4.2 and Theorem~4.3]{jr06} that one of the resulting triangulations $\mathcal{T}$ is a solid torus satisfying Item~\ref{item:boundary}. Therefore, Item~\ref{item:complexity} follows directly from the fact that the Euclidean algorithm applied to $q>p$ finishes in $O(q)$ subtractions.

  In this construction, each edge $e$ in an intermediate torus $\mathcal{P}^{(k)}$ can be isotoped in a unique way through the pinched $T \times [0,1]$ to a slope in $\mathcal{P}^{(0)}$, we call this slope the \emph{slope of the edge e}.
  
  Connected, normal surfaces in $\mathcal{T(\mu)}$ are enumerated in Theorem~5.3 of~\cite{jr06}. The cases `with tubes' and non-orientable cases are not planar and are not considered in our proposition. There remains:
  \begin{itemize}
  \item A vertex-linking disk, which has trivial boundary slope.
  \item A meridional disk, with boundary slope $\mu$.
  \item An edge-linking annulus\footnote{Note that when the edge is interior to the layered solid torus, the edge-linking annulus is in general \emph{not} normally isotopic to the boundary of a regular neighborhood of that edge, which is a torus with a single boundary.}, which is defined by taking an edge $e$ in one of the $\mathcal{P}^{(k)}$, considering the annulus $A_e:=e \times [0,1]$ in the pinched $T \times [0,1]$ between  $\mathcal{P}^{(k)}$ and  $\mathcal{P}^{(0)}$ and taking the boundary of a regular neighborhood of this annulus in $\mathcal{T}$. Therefore, such an annulus is boundary-parallel in $\mathcal{T}$ and has the slope of an edge.
  \end{itemize}

   The uniqueness of meridional disks and edge-linking annuli is stated in Theorem~5.3 of~\cite{jr06}, and this proves Item~\ref{item:disks}. For Item~\ref{item:meridional}, the structure of meridional disks is explained in~\cite[Example~B, p.23]{jr06} and in~\cite[Section~4]{js03} (the structure of meridional disks can be different for the $0/1$ minimal triangulation, but it is excluded by our largeness assumption).
  
  Connected, orientable, almost normal surfaces in $\mathcal{T(\mu)}$ are enumerated\footnote{\blue{Jaco and Rubinstein~\cite{jr06} exclude almost normal tubes in the parallel region between two copies of a normal surface in their definition of almost normal surfaces, while we allow those: they are all covered by the third item of this enumeration.}} in Theorem~5.7 of~\cite{jr06}. Restricting to the planar ones, one obtains, in addition to the normal surfaces:
  
\begin{itemize}
\item An annulus with an octagonal piece, whose boundary slope is either the slope of an edge, or a particular slope called the \emph{exceptional longitude}.
\item A disk with an octagonal piece with a trivial boundary slope (only in some degenerate case where the slope $\mu$ is small).
\item Pairs of normal surfaces tubed together using a tube piece. Their boundary slopes are therefore either trivial, $\mu$, or the slope of an edge.
   \end{itemize}

It follows from these classifications that these almost normal surfaces have at most four boundary components. In order to prove Item~\ref{item:surfaces1} and Item~\ref{item:surfaces2}, in light of these enumerations, it suffices to prove the following claim.

\begin{claim}
For any edge $e$ of $\mathcal{T}$, the complexity of the slope of $e$ is $O(\|\mu\|)$. The complexity of the exceptional longitude is also $O(\|\mu\|)$. \blue{Furthermore, a boundary slope is the slope of at most one edge $e$.}
\end{claim}

\begin{proof}
  For this proof, it is convenient to visualize the application of the Euclidean algorithm in the combinatorics of the Farey tessellation. We denote by $\lambda$ the \emph{preferred longitude}, i.e., the slope of the edge of  $\mathcal{P}^{(t)}$ intersecting $\mu$ exactly once (there are two such edges in $\mathcal{P}^{(t)}$ but they get identified in the final gluing onto a M\"obius band), and we first prove that the three edges of $\mathcal{P}^{(0)}$ intersect $\lambda$ at most $O(q)$ times. The pair $(\mu,\lambda)$ defines a basis of the first homology group $H_1(T)$, and for each edge $e$ in a $\mathcal{P}^{(k)}$, we can decompose its slope as $[e]=a \lambda +b\mu$. Since each such edge is a primitive curve on the torus we have that $gcd(a,b)=1$ and we associate to $e$ the rational number $a/b$. Since each pair of edges, seen as closed curves, intersect exactly once, for any $k$, the three edges in a triangulation $\mathcal{P}^{(k)}$ correspond to a Farey triangle.

  By construction, $\mathcal{P}^{(k)}$ and $\mathcal{P}^{(k+1)}$ differ by exactly one edge on which the numerator has decreased. It follows that the sequence of triangulations $(\mathcal{P}^{(k)})_k$ corresponds to a path in the graph dual to the Farey tessellation, which is an infinite trivalent tree. Since the numerator of the rational numbers (i.e., the number of intersections with the meridional slope $\mu$) strictly decreases along this path, there is no repetition in this path, which is therefore a shortest path. \blue{It follows that in this shortest path, the triangles containing a fixed vertex form a connected subpath, which corresponds to a single edge in $\mathcal{T}$, and therefore that a boundary slope is the slope of at most one edge $e$.} The last triangulation $\mathcal{P}^{(t)}$  is a Farey triangle whose vertices have numerators $2,1$ and $1$ and one of the rationals corresponds to the longitude $\lambda$, i.e. the rational $1/0$. It follows that this triangle is $1/0, 1/1$ and $2/1$, which we call the base triangle.

  We can now prove inductively that for any rational $a/b$ occurring as the slope of an edge in $\mathcal{T}$, we always have that $a\geq b$. Indeed, this holds for the three slopes of the base triangle, and if $a/b$ and $a'/b'$ satisfy this property, so does $\frac{a+a'}{b+b'}$. Since the denominators of the rationals associated to the three edges of $\mathcal{P}^{(0)}$ count the intersections with the preferred longitude, we obtain the bound $\|\lambda\|=O(\|\mu\|)$.

  Similarly, for any edge $e$ appearing in $\mathcal{P}^{(k)}$ with a slope $a/b$, we prove inductively that for any edge $e'$ in  $\mathcal{P}^{(k')}$ and $k'<k$ with a slope $a'/b'$, we have $i(e,e')=|ab'-a'b|=O(a'+b')$. Indeed, for the start of the induction, this holds trivially for $e'=e$, as well as for $e'$ any other edge in $\mathcal{P}^{(k)}$, since then the intersection number is $1$. And for the induction step, $a'/b'$ is a mediant $\frac{x_1+x_2}{y_1+y_2}$, and thus $i(e,e')=|a(y_1+y_2)-(x_1+x_2)b|\leq |ay_1-bx_1|+|ay_2-bx_2|=O(x_1+y_1+x_2+y_2)$ by induction hypothesis, and thus $i(e,e')=O(a'+b')$. Therefore the slope of any edge $e$ intersects an edge on $\mathcal{P}^{(0)}$ represented by a rational $a/b$ at most $O(a+b)$ times. We know that $a=O(\|\mu\|)$ and by the previous paragraph, $b\leq a$. It follows that the slope of any edge $e$ has complexity $O(\|\mu\|)$.

  Finally, the exceptional longitude is defined by Jaco and Rubinstein~\cite[pp.39--42]{jr06} as a slope $\lambda'$ arising from the boundary of an octagonal piece in the one tetrahedron solid torus with boundary $\mathcal{P}^{(t-1)}$. Since the boundary of an octagonal piece is made of eight edges, it intersects the edges of this tetrahedron $O(1)$ times, and thus we have that $\lambda'=c_1\mu +c_2 \lambda$ for constants $c_1,c_2=O(1)$ (actually $c_2=1$ since $\lambda'$ is a longitude). Therefore, since $\mu$ and $\lambda$ have complexity $O(\|\mu\|)$, so does $\lambda'$.
\end{proof}
\end{proof}

\section{(Quasi) normal surface theory for manifolds with layered solid tori}
\label{s:quasi}

\subsection{Manifolds with degenerate layered solid tori}

Let $X$ be a triangulated manifold. By a \emph{degenerate layered solid
torus} in $X$ we mean a pair $(\hat L, f)$ where $\hat L$ is a layered solid
torus (called the \emph{model torus}) and $f$ is a cellular map $\hat L \to X$ which is a
homeomorphism when restricted to the interior of $\hat L$. We require that $f$
is injective when restricted to the interior of any cell in $\hat L$. In
particular, it maps $k$-cells to $k$-cells.

Given a normal, or an almost normal surface $S$ in $X$ with a degenerate layered solid
torus $(\hat L,f)$, there is a well defined \emph{preimage} (almost) normal surface
$\hat S$ in $\hat L$. Indeed, consider any (almost) normal piece $\pi$
contained in a tetrahedron $\tau$ in $f(\hat L)$. We know that $f$ is a
homeomorphism on the interior of $\hat L$. In
particular, $f^{-1}(\tau)$ is a tetrahedron $\hat \tau$ of $\hat L$, possibly together
with some faces of dimension at most $2$ on $\partial \hat L$. Similarly, $f^{-1}(\pi)$ is a normal or
almost normal piece $\hat \pi$ inside $\hat \tau$ possibly with some faces of
dimension at most $1$ on $\partial \hat L$. We define $\hat S$ as the union of
these $\hat \pi$. Next, we realize that, in fact, $\hat S = f^{-1}(S)$. By
construction, $\hat S \subseteq f^{-1}(S)$. Given $\hat x \in f^{-1}(S)$, there
is a tetrahedron $\hat \tau$ containing $\hat x$. Then $x:= f(\hat x) \in \tau := f(\hat \tau)$.
As $x \in S$ there is a(n almost) normal piece $\pi$ in $\tau$ containing
$x$. Then $\hat x \in \hat \pi \subseteq \hat \tau$ and thus $x \in \hat S$.
Altogether, $\hat S = f^{-1}(S)$ is normal or almost normal surface in $\hat L$
according to whether $S$ is normal or almost normal.

By a \emph{manifold with
degenerate solid tori} we mean a triangulated manifold $X$ together with a collection of
degenerate solid tori $(\hat L_1, f_1), \dots, (\hat L_k, f_k)$ such that if we restrict
$f_i$ to the interiors of $\hat L_i$ for $i \in [k]$ we obtain pairwise disjoint
images. 

\subsection{A posteriori decomposition of a planar normal surface}
\label{s:quasi_decomposition}

Let $X$ be a triangulated manifold with degenerate solid tori $(\hat L_1, f_1), \dots, (\hat L_k, f_k)$. Let $P$ be a planar normal surface in $X$. Then, inside each
$\hat L_i$ we have a preimage surface $\hat P_i := f_i^{-1}(P)$. According to
Proposition~\ref{prop:LST}, $\hat P_i$ is a union of planar surfaces as in the
Items~\ref{item:disks},~\ref{item:surfaces1} and~\ref{item:surfaces2} of that proposition. Considering the connected components of
$\hat P_i$, they meet $\partial \hat L_i$ either in the trivial slope or at
most one nontrivial slope. Let us denote this nontrivial slope $\mu_i$, if it
exists, and say that that $\mu_i$ is \emph{chosen} by $P$.

With the knowledge of $P$ we define quasi normal and quasi almost normal pieces
as follows. A \emph{quasi normal piece} is either the vertex linking disk inside some
$\hat L_i$, the meridional disk inside some $\hat L_i$ with boundary slope $\mu_i$ (if $\mu_i$ is the meridional slope), or the boundary parallel annulus (with tight boundary) with the
slope $\mu_i$ (if $\mu_i$ exists and is the slope of a boundary component
of some normal boundary parallel annulus in $\hat L_i$). Thus there are at most three possible quasi
normal pieces within each $\hat L_i$. According to Items~\ref{item:disks} and~\ref{item:surfaces1} of Proposition~\ref{prop:LST},
if $P$ is
normal, then each \blue{connected component of} $\hat P_i$ is isotopic to a quasi normal piece via an isotopy
of $\hat L_i$ fixing the boundary.

Now assume that $P$ is almost normal. If $P$ contains an almost normal
piece $\pi$ inside some $f_i(\hat L_i)$, let $\hat \pi$ be the corresponding
almost normal piece in $\hat L_i$ and $\hat Q_i$ be the component of $\hat P_i$
containing $\hat \pi$. Then we set $\hat Q_i$ as the (single) \emph{quasi
almost normal piece}. (By the Item~\ref{item:surfaces2} of Proposition~\ref{prop:LST}, we know that
the complexity of the boundary of this piece is bounded.) \red{Otherwise, the
quasi almost normal pieces are defined exactly as the quasi normal pieces
defined just above.}

\blue{A \emph{quasi normal surface} in $X$ is a properly embedded surface
$S$ in $X$ such that it meets every tetrahedron of $X$ which is not contained
in any of $L_i := f(\hat L_i)$ in normal pieces, and for every $i \in [k]$, the
preimage surface $\hat S_i := f^{-1}(S)$ meets $\hat L_i$ in quasi normal
pieces. A \emph{quasi almost normal surface} in $X$ is a properly embedded
surface $S$ which is like quasi normal surface while allowing one exception: either
one tetrahedron of $X$ not in any $L_i$ may use one almost normal
piece, or in $\hat L_i$ we additionally allow a quasi almost normal piece
(coming from $P$).} 

Note that the definition of quasi (almost) normal surface theory always depends
on a fixed (almost) normal planar surface $P$. In the rest of the text, we will
specify this choice of $P$ when it is not obvious from the context by talking
about the $P$-quasi (almost) normal surface theory, $P$-quasi (almost) normal
pieces, or $P$-quasi (almost) normal surfaces. \blue{There are however some exceptions: in Sections~\ref{S:3-sphere} and~\ref{S:correctness} we define quasi
normal surface theory by listing allowed quasi normal pieces without the knowledge of specific $P$.}

\paragraph*{Matching equations.}
Now, let $L_i := f(\hat L_i)$ and let $t$ be the number of tetrahedra in $X$
which are not contained in any $L_i$. A $P$-quasi (almost) normal surface $S$ can be represented as a
vector $v$ in $\N^{35t + 4k}$ as follows: For any tetrahedron $\tau$ not contained
in any $L_i$ we have at most $7$ types of normal and $28$ types of almost normal pieces
inside $\tau$. Each type corresponds to one coordinate of $v$ recording how
many times a piece of this type appears inside $\tau$. For any $i \in [k]$, we
know that components of $\hat S_i:=\hat f_i^{-1}(S)$ are quasi (almost) normal pieces. There are at most
four types of quasi (almost) normal pieces in $\hat L_i$. Again, each such type
corresponds to one coordinate of $v$ recording how many components of $\hat
S_i$ are of this type.

As usual, the coordinates of $v$ satisfy a collection of matching equations.
There are standard matching equations: For every triangle $\vartheta$ of $X$ which is a
boundary of two tetrahedra $\tau$ and $\tau'$ not contained in any $L_i$ (but
it is allowed that $\tau = \tau'$) there are three matching equations, one for
each type $\Gamma$ of a normal arc inside $\vartheta$, corresponding to the
fact that the number of (almost) normal pieces in $\tau$ inducing an arc of
type $\Gamma$ on $\vartheta$ agrees with the number of (almost) normal pieces
in $\tau'$ inducing an arc of type $\Gamma$. (If $\tau = \tau'$, then
two faces of $\tau = \tau'$ are identified to $\vartheta$ in $X$ and here, for
a(n almost) normal piece in $\tau = \tau'$ we distinguish arcs on one face and
on another prior to the identification). 

Then we have additional matching equations coming from images of triangles of
some $\partial \hat L_i$. So let $\vartheta$ be a triangle of a form $f(\hat
\vartheta)$ for some triangle in $\partial \hat L_i$ for some $i \in [k]$.
Assume that this triangle is not on the boundary of $X$, that is, it is
contained in tetrahedra $\tau$ and $\tau'$ of $X$. (Again, we allow $\tau =
\tau'$.) At least one of these tetrahedra, say $\tau$ is contained in $L_i$
(and assume also that the corresponding tetrahedron $\hat \tau$ in $\hat L_i$
contains $\hat \vartheta$).
The other tetrahedron may be contained in $L_i$, or some $L_j$ for $j \neq i$,
or outside all $L_j$. However, in each such case, we again have a matching
equation for each type $\Gamma$ of a normal arc inside $\vartheta$. Indeed, the number of normal arcs in $\tau$ has to be equal the number of
(almost) quasi normal pieces in $\hat L_i$ inducing an arc of that type (after
applying $f_i)$. Similarly, we treat $\tau'$ depending on whether it belongs to
some $L_j$ or not. (In the former case, we use the same approach as for $L_i$;
in the latter case, we use the same approach as in the case of standard
matching equations.) If we are in the exceptional case that both $\tau$ and
$\tau'$ belong to $L_i$, then there is another triangle $\hat \vartheta'$ on the
boundary of $\hat L_i$ with $\vartheta = f(\hat \vartheta')$. Then we
distinguish the contribution of (almost) quasi normal pieces in $\hat L_i$ to
arcs in $\hat \vartheta$ and $\hat \vartheta'$.

\paragraph*{Fundamental and vertex surfaces.} The addition of the coordinate vectors of a quasi (almost) normal surface is
called a \emph{Haken sum}. A quasi (almost) normal surface is
\emph{fundamental} if its (almost) normal vector $v$ cannot be decomposed as
$v=v_1+v_2$ where $v_1,v_2 \neq 0$ are quasi (almost) normal vectors. An
immediate induction shows that the quasi (almost) normal surface $S$ admits a
decomposition $S = \sum k_i F_i$ where the $k_i$ are positive integers and the
$F_i$ are fundamental quasi (almost) normal surfaces. 

We also rely on the stronger notion of a \emph{vertex} quasi (almost)
normal surface.  A vector $v$ in $\N^{35t + 4k}$ representing a quasi (almost)
normal surface $S$ satisfies nonnegativity equations $v_i \geq 0$ as well as
matching equations. These equations define a rational cone $\mathcal{C}$ on
$\R^{35t + 4k}$, and we call the $1$-dimensional faces of this cone its rays. A
\emph{vertex solution}  of the cone $\mathcal{C}$ is a smallest nonzero
integral vector on one of its rays. Each ray carries such a vertex solution
because the matching equations are rational. A \emph{vertex quasi (almost)
normal surface} is a quasi (almost) normal surface whose vector is a vertex
solution of $\mathcal{C}$ or twice a vertex solution. Note that a vertex
quasi (almost) normal surface with a vector which is a vertex solution is
a fundamental quasi (almost) normal surface by definition, but the converse
does not hold in general. Also, it is immediate that a fundamental quasi (almost) normal surface is connected.

The following
central theorem allows us to bound the weight of fundamental quasi (almost)
normal surfaces and the number of vertex quasi (almost) normal surfaces, as well as to enumerate those. The \emph{weight} of a quasi (almost) normal surface is the sum of coordinates of its vector. \blue{When $P$ chooses slopes  $(\mu_1, \ldots, \mu_k)$ (where some $\mu_i$ might be empty) on $(\partial \hat L_1, \ldots, \partial \hat L_k)$, we write $M=(\mu_1, \ldots, \mu_k)$ and $\|M\|=\prod_{i=1}^k \|\mu_i\|$, with the convention that $\|\emptyset\|=1$.}

\begin{theorem}\label{th:fundamental}
  Let $X$ be a triangulated manifold with degenerate solid tori $(\hat L_1,
  f_1), \dots, (\hat L_k, f_k)$, and let $P$ be a(n) (almost) normal planar surface in
$X$ which chooses slopes $M=(\mu_1, \ldots, \mu_k)$ on $(\partial \hat L_1, \ldots, \partial \hat L_k)$. Let $t$ denote the number of tetrahedra in $X$
which do not belong to the image of a degenerate layered solid torus. Then a
  fundamental $P$-quasi (almost) normal surface has weight $2^{O(t+k)}
  \|M\|^{O(1)}$. Furthermore, there are $2^{O(t+k)}$ distinct vertex
  $P$-quasi (almost) normal surfaces and they can be enumerated in time $2^{O(t+k)}
  \|M\|^{O(1)}$. 
\end{theorem}

In that theorem, vertex quasi (almost) normal surfaces differing by the placement of the tube (see Remark~\ref{remark:ambiguity}) are not counted as distinct. Note that the theorem also applies in the classical setting where there are no degenerate solid tori, showing that a fundamental (almost) normal surface has weight $2^{O(t)}$. The proof follows the same blueprint as the one for classical normal surface theory in Hass, Lagarias and Pippenger~\cite{hass1999computational}.

\blue{
\begin{remark*}
  We will also need a variant of Theorem~\ref{th:fundamental} when we specify
  the slopes and allowed quasi normal pieces without specifying $P$. The proof
  uses only this information, thus it applies for this modification as well.
\end{remark*}
}

\begin{proof}[Proof of Theorem~\ref{th:fundamental}]
Let us denote by $v$ the vector in $\N^{35t + 4k}$ representing a quasi (almost) normal surface $S$. The vector $v$ satisfies nonnegativity inequalities $v_i \geq 0$ as well as matching equations which can be partitioned into

  \begin{enumerate}
  \item A collection of $O(t)$ standard matching equations of the form \[\sum_{j\in J} v_{k_j}= \sum_{j' \in J'} v_{k_{j'}},\]
    where $|J|=O(1)$ and $|J'|=O(1)$ record the types of (almost) normal disks incident to a given normal arc.
  \item An additional set of $O(k)$ matching equations involving the quasi (almost) normal pieces meeting at a triangle $\vartheta$ incident to exactly one degenerate layered solid torus $(\hat L_i,f_i)$. These are of the form
    \[\sum_{j=1}^{4} m_j v_{k_j}=\sum_{j' \in J'} v_{k_{j'}},\]
    where, as before $|J'|=O(1)$ and the $4$ comes from the $4$ types of quasi normal pieces within $(\hat L_i,f_i)$, and $m_j$ counts the number of normal arcs of a given type that a quasi normal piece of type $j$ induces on $\vartheta$. Therefore we have that for all $j$, $m_j=O(\|\mu_i\|)$.
   \item An additional set of $O(k)$ matching equations involving the quasi (almost) normal pieces meeting at a triangle $\vartheta$ incident to two degenerate layered solid tori $(\hat L_{i_1},f_{i_1})$ and $(\hat L_{i_2},f_{i_2})$ (possibly identical). These are of the form
    \[\sum_{j=1}^{4} m_j v_{k_j}=\sum_{j'=1}^{4} m_{j'} v_{k_{j'}},\]
    where the $4$ comes from the $4$ types of quasi normal pieces within $(\hat L_{i_1},f_{i_1})$ and $(\hat L_{i_2},f_{i_2})$  and $m_j$ (resp. $m_{j'}$ counts the number of normal arcs of a given type that a quasi normal piece of type $j$ (resp. $j'$) induces on $\vartheta$. Therefore we have that for all $j$, $m_j=O(\|\mu_{i_1}\|)$ and for all $j'$, $m_{j'}=O(\|\mu_{i_2}\|)$
  \end{enumerate}

 By construction, each degenerate layered solid torus $(\hat L_{i},f_{i})$ is involved in $O(1)$ of these additional equations, since there are two triangles on each boundary $\partial \hat L_{i}$. All these equations define the rational cone $\mathcal{C}$ on $\R^{35t + 4k}$.
  
We first intersect the cone $\mathcal{C}$ with the hyperplane
  $H=\{\sum_iv_i=1\}$, thus yielding a polyhedron $\mathcal{P}$. A vertex $v$
  of this polyhedron is thus determined by a set of $O(t+k)$ equations, which
  are either matching equations, nonnegativity equations turned tight, i.e., of
  the form $v_i=0$, or the equation defining the hyperplane $H$. Since a ray is
  defined by a set of $O(t+k)$ equations among $O(t+k)$ possible equations, we
  obtain that the number of vertices of $\mathcal{P}$ is $2^{O(t+k)}$, and thus
  the number of vertex solutions of $\mathcal{C}$ is $2^{O(t+k)}$.
  \blue{(Consequently, this is also an asymptotic bound for the number of
  vertex quasi (almost) normal surfaces.)} Then we
  claim that any vertex solution of $\mathcal{C}$ has weight $2^{O(t+k)}
  \prod_{i=1}^k \|\mu_i\|^{O(1)}$ . Indeed, $v$ satisfies $Av=(0, \ldots,
  0,1)^T$ for some matrix $A$ corresponding to $O(t+k)$ of these equations.
  Importantly, each row $r_i$ of $A$ has $O(1)$ nonzero entries (except the one
  corresponding to $H$), and the size of each entry for standard rows is
  bounded by $1$, while each degenerate layered solid torus $(\hat
  L_{i},f_{i})$ contributes $O(1)$ entries of size bounded by $\|\mu_i\|$ in
  the additional rows. By Cramer's rule, we can obtain the coordinates of $v$
  by the quotients $\det A_j/\det A$, where $A_j$ is the matrix $A$ where the
  $j$-th column has been replaced by $(0, \ldots, 0,1)^T$. Using Hadamard's
  inequality, $(\det A)^2 \leq \prod_{i=1}^{O(t)}\|r_i\|^2= 2^{O(t+k)}
  \prod_{i=1}^k \|\mu_i\|^{O(1)}$: indeed, each row corresponding to a standard
  equation has norm $O(1)$ and there are $O(t)$ of them, the row corresponding to $H$ has norm $O(t+k)$, and each degenerate
  layered solid torus $(\hat L_{i},f_{i})$ contributes $\|\mu_i\|$ at most
  $O(1)$ times in the additional matching equations in this product (note that
  if $\|\mu_i\|=1$, the contribution of $r_i$ can be absorbed in the
  $2^{O(t+k)}$). Similarly, we have $(\det A_j)^2 = 2^{O(t+k)} \prod_{i=1}^k
  \|\mu_i\|^{O(1)}$, and thus the coordinates of the vertices of $\mathcal{P}$
  are bounded by $2^{O(t+k)} \prod_{i=1}^k \|\mu_i\|^{O(1)}$. Since these
  determinants are integers, the same bounds apply to the size of vertex
  solutions. \blue{Similarly, for a fixed system $Av=(0, \ldots, 0,1)^T$,
  computing $v$ can be done in time polynomial in $t,k$ and $\|M\|$ (actually,
  only the bit-complexity of $M$ is needed here, but we will not need this
  fact). Therefore one can enumerate all the vertex solutions in time
  $2^{O(t+k)} \prod_{i=1}^k \|\mu_i\|^{O(1)}$.}

Now, any fundamental quasi (almost) normal surface with vector $v$ can be decomposed projectively on the vertex solutions, i.e., there exist constants $c$ and $c_i$ so that $cv=\sum c_i v_i$, where the vectors $v_i$ are vertex solutions. Furthermore, we have that for any $i$, $c_i/c \leq 1$, otherwise we could write $v=(v-v_i)+v_i$ where both $(v-v_i)$ and $v_i$ have nonnegative coordinates, contradicting the definition of being fundamental. Thus $v=\sum \frac{c_i}{c}v_i$ with $c_i/c \leq 1$, and thus to bound the weight of $v$ it suffices to bound the number of vertex solutions. Since there are $2^{O(t+k)}$ vertex solutions, this proves the bound on the weight of fundamental quasi (almost) normal surfaces.
\end{proof}

We also have a similar bound on the \emph{number} of fundamental quasi (almost) normal surfaces involved in a decomposition of $P$.

\begin{proposition}\label{prop:numberfundamentals}
 Let $X$ be a triangulated manifold with degenerate solid tori $(\hat L_1, f_1), \dots, (\hat L_k, f_k)$, and let $P$ be a(n) (almost) normal planar surface in $X$ which chooses slopes $M=(\mu_1, \ldots, \mu_k)$ on $(\partial \hat L_1, \ldots, \partial \hat L_k)$. Let $t$ denote the number of tetrahedra in $X$ which do not belong to the image of a degenerate layered solid torus. Then there exists a decomposition $P=\sum k_j F_j$ where the $k_j$ are positive integers and where each $F_j$ is a distinct fundamental $P$-quasi (almost) normal surface, and there are $2^{O(t+k)} \|M\|^{O(1)}$ summands in the decomposition.
\end{proposition}

\begin{proof}
  We argue as in the proof of Theorem~\ref{th:fundamental}, working with the rational cone $\mathcal{C}$ of solutions to the matching equations.

  Now, we decompose the vector corresponding to $P$ among vertex solutions, yielding a decomposition $P= \sum_{\ell} c_\ell V_\ell$, where the $c_\ell$ are positive rationals and the $V_\ell$ are vertex solutions. We denote by $S$ the sum

  \[S:=\sum_\ell (c_\ell - \lfloor c_\ell \rfloor) V_\ell= P- \sum_\ell \lfloor c_\ell \rfloor V_\ell,\]
  and observe that $S$ has integer coordinates since $P$ and $\sum_\ell \lfloor c_\ell \rfloor V_\ell$ do. Furthermore, since vertex solutions are fundamental quasi (almost) normal surfaces, by Theorem~\ref{th:fundamental}, the weight of such a solution is $2^{O(t+k)} \|M\|^{O(1)}$. Furthermore, by Theorem~\ref{th:fundamental}, there are $2^{O(t+k)}$ vertex solutions. Since each $c_\ell -\lfloor c_\ell \rfloor$ is smaller than one, it follows that the coordinates of $S$ are also bounded by $2^{O(t+k)} \|M\|^{O(1)}$. Now, we decompose $S$ among fundamental quasi (almost) normal surfaces: $S=\sum_m d_{m} F'_{m}$, where each $d_m$ is a positive integer and the $F'_m$ are vectors of fundamental quasi (almost) normal surfaces. Since each $F'_m$ is a nonnegative and nonzero vector and there are $O(t+k)$ dimensions in the space of normal vectors, there are at most $2^{O(t+k)} \|M\|^{O(1)}$ elements in this sum.

  Therefore, when we write

  \[P=\sum_\ell \lfloor c_\ell \rfloor V_\ell + S=\sum_\ell \lfloor c_\ell \rfloor V_\ell + \sum_m d_mF_m\]
we obtain, as desired, a decomposition of $P$ on quasi (almost) normal surfaces with $2^{O(t+k)}  \|M\|^{O(1)}$ summands in the decomposition.
\end{proof}

\blue{
The following lemma will allow us to use standard results in normal surface theory in the quasi-normal surface theory setting.
\begin{lemma}\label{l:fundamentals}
 Let $X$ be a triangulated manifold with degenerate solid tori and let $P$ be a(n) (almost) normal planar surface in $X$. 
 If $P$ is a vertex surface in the (almost) normal
  surface theory in $X$, then it is also a vertex surface in $P$-quasi
  (almost) normal surface theory.
\end{lemma}

\begin{proof}
  Let us denote by $v$ the vector of the surface $P$ in $P$-quasi (almost) normal surface theory. If $v= \sum_{\ell} c_\ell v_\ell$, where the $c_\ell$ are positive rationals and the $v_\ell$ are distinct vertex solutions in $P$-quasi (almost) normal surface theory corresponding to surfaces $S_\ell$, we also have that $w= \sum_\ell c_\ell w_\ell$ for $w$ and $w_\ell$ the vectors corresponding to $P$ and $S_\ell$ in (almost) normal surface theory in $X$. If $w$ is a vertex solution or the double of a vertex solution in this (almost) normal surface theory, all of the $w_\ell$ must be on the same ray as $w$ of the (almost) normal surface theory cone, i.e. they are all proportional to each other. Since the multiplicities of the prescribed quasi (almost) normal pieces can be recovered from their standard (almost) normal coordinates, it follows that the $v_\ell$ must also all be proportional to each other, and thus be on the same ray as $v$ in the $P$-quasi (almost) normal surface theory cone. Therefore, $v= c_1 v_1$ for some vertex solution $v_1$ with $c_1 \geq 1$, and $w=c_1 w_1$. Since $w$ is a vertex solution or the double of a vertex solution in (almost) normal surface theory, $c_1=1$ or $c_1=2$, and thus $P$ is a vertex surface in $P$-quasi (almost) normal surface theory.
\end{proof}
}

The next proposition shows that many interesting surfaces can be found among
vertex solutions. 

\begin{proposition}\label{prop:vertexsolutions}
  Let $X$ be an orientable triangulated manifold with degenerate solid tori.
    \begin{enumerate}
   \blue{ \item If $X$ has no boundary and there exists a non-vertex-linking normal $2$-sphere in $X$, then there exists one such non-vertex-linking normal $2$-sphere $S$ that is a vertex $S$-quasi normal surface.
      \item If there exists an essential $2$-sphere in $X$, then there exists one such essential $2$-sphere $S$ that is a vertex $S$-quasi normal surface.}
     \item If $X$ is irreducible and contains an essential disk, then there is one such essential disk $D$ that is a vertex $D$-quasi normal surface.
    \blue{ \item If $X$ is $0$-efficient, has only one vertex and there is an almost normal $2$-sphere in $X$ with an octagonal piece, then there exists one such almost normal $2$-sphere $S$ that is a vertex $S$-quasi almost normal surface.}
       \end{enumerate}
\end{proposition}

\blue{Note that in general, our definition of vertex surface is slightly more
general than in the literature we cite in the proof below. However, this is not
a problem as our conclusions are to obtain a vertex surface.}

    \begin{proof}
      The proofs follow from known results in normal surface theory.
      For the first item, if there exists a non-vertex-linking normal $2$-sphere in the normal surface theory of $X$, by a result of Jaco and Rubinstein~\cite[Proof of Proposition~5.7]{jr03}, one of these can be found among the vertex solutions in the normal surface theory of $X$, and we conclude using Lemma~\ref{l:fundamentals}.

      For the second item, if there exists an essential $2$-sphere $S$ in $X$, there exists one that is normal and of globally minimum weight, denote it by $v$. Then by Jaco and Sedgwick~\cite[Theorem~5.2]{js03}, who refer to Jaco and Oertel~\cite{jaco1984algorithm}, some multiple of any vector in a minimal face containing $v$ of the cone $\mathcal{C}$ also corresponds to an essential normal $2$-sphere. This is in particular the case for any vector in a ray contained in such a face. The vertex solution $v$ in such a ray therefore either corresponds to an essential normal $2$-sphere, or to a projective plane and $2v$ corresponds to an essential normal $2$-sphere. In both cases there is an essential $2$-sphere that is a vertex normal surface, and we conclude using Lemma~\ref{l:fundamentals}

      For the third item, it follows from Jaco and Tollefson~\cite[Corollary~6.4]{jaco1995algorithms} that there is an essential disk among the vertex surfaces in the normal surface theory of $X$, and we conclude using Lemma~\ref{l:fundamentals}.

      For the fourth item, if $X$ is $0$-efficient, has only one vertex and if there is an almost normal $2$-sphere with an octagonal piece in the almost normal surface theory of $X$, it follows from an argument of Casson explained by Jaco and Rubinstein~\cite[p.131]{jr03} that there is an almost normal $2$-sphere with an octagonal piece among the vertex almost normal surfaces, and we conclude using Lemma~\ref{l:fundamentals}.
    \end{proof}

\section{Crushing}\label{s:crush}
We will heavily rely on the operation of \emph{crushing} a normal surface introduced and studied by Jaco and Rubinstein~\cite{jr03} (see also Burton for a simplification~\cite{burton14}). One way to formulate this crushing procedure is as follows. Given a triangulated $3$-manifold $X$ and a normal surface $P$, the triangulation $X'$ obtained by \emph{crushing X along P} is defined as follows:

\begin{itemize}
\item The set of tetrahedra of $X'$ is the set of tetrahedra of $X$ that do not contain a quadrilateral of $P$. We call those \emph{surviving tetrahedra}.
  \item Let $T$ be a surviving tetrahedron and $\tau$ be one of its triangles.
    We identify a tetrahedron to which $T$ is attached in $X'$ along $\tau$  as follows:
  \begin{itemize}
  \item If the other tetrahedron $T'$ incident to $\tau$ in $X$ also survives in $X'$, it stays attached to $T$ along $\tau$.
  \item Otherwise, by definition, $T'$ contains a quadrilateral of $P$. This quadrilateral has an edge in $\tau$, and the opposite edge in a triangle $\tau'$, incident in $X$ to another tetrahedron $T''$. If $T''$ survives, we attach it to $T$ along $\tau$ and $\tau'$, otherwise the process goes on, defining a chain of quadrilaterals. This process does not cycle since $T$ contains no quadrilaterals. When it stops, \blue{we either reach another tetrahedron or a boundary face. In the first case, we attach $T$ to the tetrahedron at the other end of this chain of quadrilaterals along the corresponding triangles. In the second case, $\tau$ becomes a boundary face.}
    \end{itemize}
\end{itemize}

This presentation is equivalent to the more topological definitions of crushing in Jaco and Rubinstein~\cite{jr03} and Burton~\cite{burton14}, see Burton and Ozlen~\cite[Lemma~5]{burton2012fast}. In general, it is very destructive, and in particular $X'$ may not even be a manifold. However, when $P$ is a normal disk or sphere, the destruction can be controlled. We will repeatedly use the following result:

\begin{theorem}[{\cite[Theorem~2]{burton14}}]
\label{t:crushing}
  Let $X$ be a triangulated, orientable manifold and let $P$ be a normal sphere or disk in $X$. Let $X'$ denote the triangulated manifold obtained after crushing $X$ along $P$. Then the topology of $X'$ is obtained from that of $X$ by doing zero or more of the following operations:
  \begin{enumerate}
  \item undoing connected sums,
  \item cutting open along properly embedded disks,
  \item filling boundary spheres with $3$-balls,
  \item deleting $3$-ball, $3$-sphere, $\mathbb{R}P^3$, $L_{3,1}$ or $S^2 \times S^1$ components.
  \end{enumerate}
\end{theorem}

It is immediate from our definition of crushing that the crushed triangulation $X'$ has at most as many tetrahedra as $X$, and the equality case only occurs if $P$ has no quadrilaterals, i.e., is vertex-linking. Furthermore, given a
triangulation $X$ with $t$ tetrahedra and a normal surface $P$ described by a normal vector $v$, it is straightforward to carry out the crushing of $P$ along $X$ in time polynomial in $t$ and the bit-complexity of $v$, this is described in Burton and Ozlen~\cite[Lemma~5]{burton2012fast}.

The following technical proposition investigates the effect of crushing a normal sphere on the embeddability of a manifold of the form $X(\Gamma)$ in $S^3$. It shows that one can detect when such a crushing changes the embeddability, and when it does not, compute the result of the crushing efficiently.

\begin{proposition}
  \label{p:crush_ess_sphere}
  Let $X$ be a connected, orientable, triangulated manifold with $t$ tetrahedra such that
  all of its boundary components are tori with one-vertex triangulations. Let
  $\Lambda$ and $\Gamma$ be two partial collections of \blue{large} slopes on $X$ such that
  $\Lambda \subseteq \Gamma$, and write $Y=X(\Lambda)$. Furthermore, let $N$ be
  a non-vertex-linking normal sphere in $Y$ intersecting each of the layered solid
  tori corresponding to $\Lambda$ in at least one meridional disk. We are given $N$ with
  $N$-quasi normal coordinates (where the boundary tori filled by $\Lambda$ are
  treated as degenerate solid tori).

  Then one can, in time polynomial in $t$ and the bit-complexities of $\Gamma$ and $N$, either
  \begin{enumerate}
  \item deduce that $Y$ and thus $X(\Gamma)$ does not embed in $S^3$, or
  \item compute the result $Y'$ of crushing $Y$ along $N$, as well as a partial
    collection of \blue{large} slopes $\Gamma'$, and certify that each component of
      $X(\Gamma)$ embeds in $S^3$ if and only if each component of
      $Y'(\Gamma')$ does. In addition, the number of tetrahedra of $Y'$
      is strictly less than the number of tetrahedra of $X$.
    \end{enumerate}
\end{proposition}
  
\begin{proof}
Since $N$ is a normal sphere in $Y$, it has no normal disk incident to the boundary of $Y$. When crushing $N$ in $Y$,
  the tetrahedra incident to triangles on the boundary $\partial Y$ remain intact because whenever $\sigma$ is a
  triangle on the boundary and $\tau$ is a tetrahedron containing $\sigma$, the
  only possible normal pieces of $N$ inside $\tau$ are normal triangles not
  intersecting the interior of $\sigma$. Furthermore, the tetrahedra with one edge on the boundary
can only carry a single quadrilateral type, whose crushing along glues together the
adjacent tetrahedra with triangles on the boundary, see Figure~\ref{fig:crushing}.

\begin{figure}
  \centering
  \def\svgwidth{8cm}
\begingroup%
  \makeatletter%
  \providecommand\color[2][]{%
    \errmessage{(Inkscape) Color is used for the text in Inkscape, but the package 'color.sty' is not loaded}%
    \renewcommand\color[2][]{}%
  }%
  \providecommand\transparent[1]{%
    \errmessage{(Inkscape) Transparency is used (non-zero) for the text in Inkscape, but the package 'transparent.sty' is not loaded}%
    \renewcommand\transparent[1]{}%
  }%
  \providecommand\rotatebox[2]{#2}%
  \newcommand*\fsize{\dimexpr\f@size pt\relax}%
  \newcommand*\lineheight[1]{\fontsize{\fsize}{#1\fsize}\selectfont}%
  \ifx\svgwidth\undefined%
    \setlength{\unitlength}{3292.43717757bp}%
    \ifx\svgscale\undefined%
      \relax%
    \else%
      \setlength{\unitlength}{\unitlength * \real{\svgscale}}%
    \fi%
  \else%
    \setlength{\unitlength}{\svgwidth}%
  \fi%
  \global\let\svgwidth\undefined%
  \global\let\svgscale\undefined%
  \makeatother%
  \begin{picture}(1,0.32853782)%
    \lineheight{1}%
    \setlength\tabcolsep{0pt}%
    \put(0,0){\includegraphics[width=\unitlength,page=1]{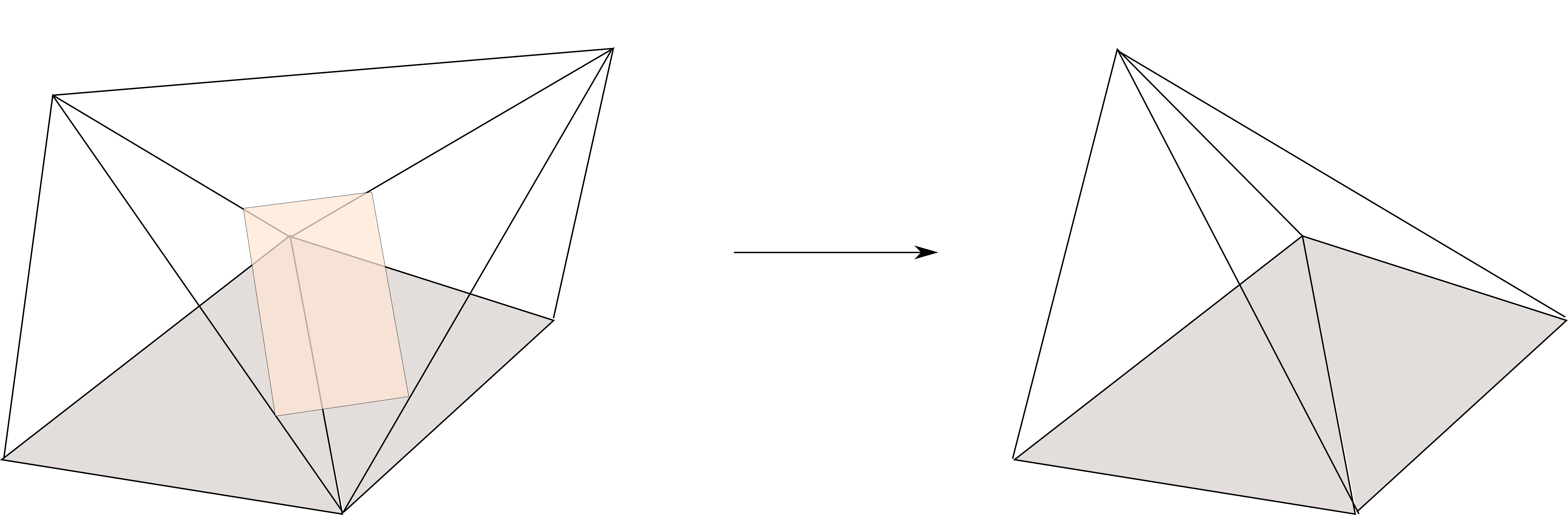}}%
    \put(0.01557015,0.27842312){\color[rgb]{0,0,0}\makebox(0,0)[lt]{\lineheight{0}\smash{\begin{tabular}[t]{l}$u$\end{tabular}}}}%
    \put(0.3847239,0.32162197){\color[rgb]{0,0,0}\makebox(0,0)[lt]{\lineheight{0}\smash{\begin{tabular}[t]{l}$v$\end{tabular}}}}%
    \put(0.77744064,0.2941318){\color[rgb]{0,0,0}\makebox(0,0)[lt]{\lineheight{0}\smash{\begin{tabular}[t]{l}$u \simeq v$\end{tabular}}}}%
  \end{picture}%
\endgroup%

  \caption{Crushing a closed surface leaves the boundary intact.}
  \label{fig:crushing}
\end{figure}
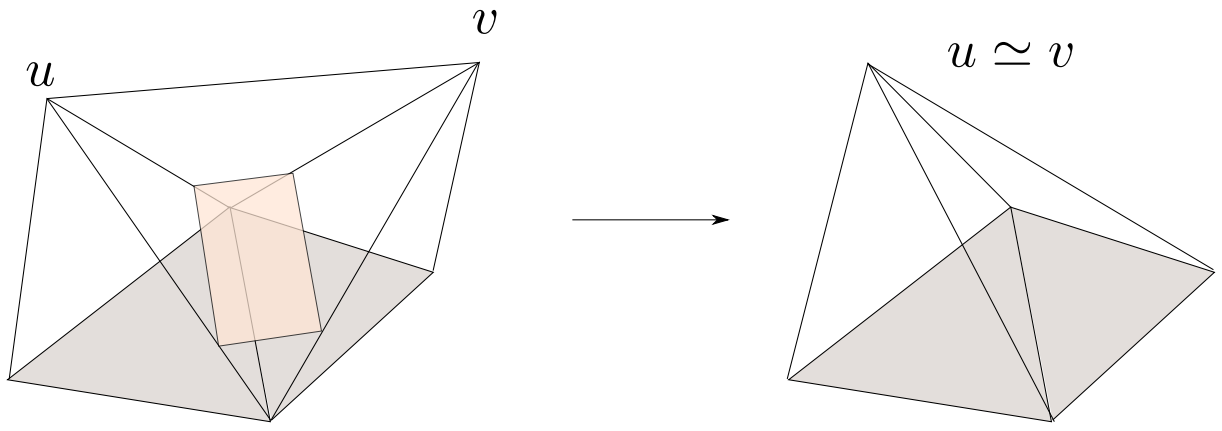

Let us denote by $Z$ the result of crushing $X(\Gamma)$ along $N$. Then since
  the crushing of $Y$ along $N$ has no impact on the boundary of $Y$, it
  follows immediately that the boundary components of $Y'$ are still tori with
  one-vertex triangulations and that there exists a partial collection of
  slopes $\Gamma'$ such that $Y'(\Gamma')$  and $Z$ are isomorphic.
  (Essentially one can take for $\Gamma'$ the same curves as in $\Gamma
  \setminus \Lambda$. \blue{This also means that the slopes in $\Gamma'$ are
  large.} )

Then we control the topological impact of crushing via Theorem~\ref{t:crushing}: $Y'$ is obtained from $Y$ via one of the following operations:

  \begin{enumerate}
  \item undoing connected sums,
  \item cutting open along properly embedded disks,
  \item filling boundary spheres with $3$-balls,
  \item deleting $3$-ball, $3$-sphere, $\mathbb{R}P^3$, $L_{3,1}$ or $S^2 \times S^1$ components.
  \end{enumerate}

  In our case, since the boundary of $Y$ is untouched, the second and the third operation do not happen. The fourth operation may directly impact embeddability into $S^3$, since $\mathbb{R}P^3$, $L_{3,1}$ or $S^2 \times S^1$ do not embed into $S^3$. But as explained by Burton~\cite[Algorithm~7]{burton14}, even though these summands have disappeared in $Y'$, they can be recovered using homology computations: the number of deleted components of type $S^2 \times S^1$, $\mathbb{R}P^3$ and $L_{3,1}$) can be directly read from the difference between the ranks of $H_1(Y',\mathbb{Z})$ and $H_1(Y,\mathbb{Z})$, $H_1(Y',\mathbb{Z}_2)$ and $H_1(Y,\mathbb{Z}_2)$, and $H_1(Y',\mathbb{Z}_3)$ and $H_1(Y,\mathbb{Z}_3)$. So it suffices to compute these three differences in ranks. Therefore, if we detect at least one $\mathbb{R}P^3$, $L_{3,1}$ or $S^2 \times S^1$ component, we can certify that $Y$ and hence $X(\Gamma)$ do not embed into $S^3$. If there are no such components, we have that if $Y'$ is made of connected components $Y'_1, \ldots , Y'_k$, then $Y$ is homeomorphic to a connected sum of $Y'_1, \ldots , Y'_k$, and the homeomorphism respects the triangulations of the boundaries (this is immediate from the way that the homeomorphism is defined cell by cell in Burton~\cite[Proof of Theorem~2]{burton14}). Then the embeddability of $Y$ into $S^3$ is equivalent to the embeddability of each connected component of $Y'$, and furthermore, the embeddability of $X(\Gamma)$ into $S^3$ is equivalent to the embeddability of each connected component of $Z \sim Y'(\Gamma')$.

\blue{  In order to compute the crushing of $Y=X(\Lambda)$ along $N$, we use the fact
  that $N$ meets each layered solid torus that it intersects in at least one meridional disk. For each such
  layered solid torus of boundary $T$, since this
  meridional disk contains quadrilaterals in each tetrahedron (by
  Item~\ref{item:meridional} of Proposition~\ref{prop:LST}), the crushing along $N$ removes every tetrahedron of the layered solid torus and identifies the two boundary triangles in a unique way (since the meridional disk is unique). There are three possible such identifications, and one can identify which one to do just based on the normal arcs of $N \cap T$, since they determine the quadrilaterals in the first tetrahedron of the layered solid torus. Therefore, the effect of the crushing on each of these layered solid tori can be computed just in time polynomial in $t$ and the bit-complexity of $N$.} The rest of the crushing in $X$ is computed following the definition of crushing that we provided, which takes time polynomial in $t$ and the bit-complexity of $N$. The homology computations can be carried out in $Y$ and $Y'$ in time polynomial in $t$ and the bit-complexity of $\Gamma$ by considering each minimal layered solid torus as a single cell with the attaching map described by $\Gamma$. 
  Overall, the computation of $Y'$ takes time polynomial in $t$ and the bit-complexities of $N$ and $\Gamma$. Furthermore, the boundaries of $Y$ are preserved in $Y'$ after the crushing, and thus one can take for the slopes in $\Gamma'$ the same slopes as in $\Gamma \setminus \Lambda$. 

It remains to bound the number of tetrahedra of $Y'$. Considering a
  tetrahedron of $Y$ which is not in $X$, it has to be in some layered solid torus
  corresponding to $\Lambda$. By item~\ref{item:meridional} of Proposition~\ref{prop:LST}, and the fact
  that $N$ meets each such layered solid torus meridionally, none of these
  tetrahedra is a surviving tetrahedron. Thus $Y'$ has at most as many
  tetrahedra as $X$. It remains to show that at least one tetrahedron of $X$ is
  not a surviving tetrahedron when crushing $Y$ along $N$. That is, we need to
  show that $N$ meets at least one tetrahedron of $X$ in a quadrilateral. For
  contradiction, $N$ meets $X$ only in triangles. Then $N \cap X$ is a union of
  vertex-linking spheres and disks. If $\Lambda$ is empty, then this is
  immediately a contradiction as $N$ is not a vertex-linking sphere. If
  $\Lambda$ is nonempty, consider $\gamma \in \Lambda$ and a boundary component
  $C$ of $X$ corresponding to $\gamma$. Then $C \cap N$ is a \blue{curve with
  at least one nontrivial component} \red{nontrivial
  curve}
  as $N$ meets the layered solid torus corresponding to $\gamma$ \blue{in at
  least one meridian.}
  \red{meridionally.}
  Such a curve cannot be a union of boundaries of vertex-linking disks. A
  contradiction.
\end{proof}

\section{Crushing into 0-efficient manifolds}
\label{s:irr+crush}

The results in the previous section allow us to use crushings to reduce to the case where we work with a manifold which is $\Gamma$-irreducible and $\Gamma$-boundary irreducible. In this section, we crush additional disks or spheres in order to reduce to the case where the manifold is furthermore $0$-efficient. These crushings have a more destructive effect on the manifold boundaries filled with layered solid tori than those in the previous section: technically this makes us work with degenerate layered solid tori instead of the nicer structure of $X(\Gamma)$ of the previous section.

We first analyze the effect of crushing normal spheres or disks which intersect degenerate layered solid tori nicely.

\begin{proposition}
\label{p:crush_sphere_or_disk}
  Let $Y$ be a connected, orientable, irreducible and boundary irreducible triangulated manifold \blue{with a non-empty boundary}
  such that all of its boundary components are tori with one vertex
  triangulations. Let $N$ be a normal sphere or disk in $Y$ and let $Y'$ be
  the result of crushing $N$ in $Y$. Then $Y'$ is a disjoint union of connected
  triangulated manifolds $Y'_1, \dots, Y'_\ell$ where $Y'_2, \dots, Y'_\ell$
  are homeomorphic to a 3-ball or to a 3-sphere; and $Y'_1$ is homeomorphic to
  $Y$ via a homeomorphism $f\colon Y \to Y'_1$ which preserves the boundary (that is, $f_{|\partial Y}$ preserves the triangulations of the boundaries).

  In addition, assume that $Y$ is a manifold with degenerate layered solid tori
  $(\hat L_1, f_1), \dots, (\hat L_k, f_k)$ and $N$ does not meet any tetrahedron
  of any $f_i(\hat L_i)$ (for $i \in [k]$) in a quadrilateral. Let $\hat
  \lambda_i$ be a core curve of $\hat L_i$ and $\hat N_i$ be the regular
  neighborhood of $\hat \lambda_i$ in the interior of $\hat L_i$. Then we can assume
  that $Y'_1$ is a manifold with degenerate layered solid tori  $(\hat L_i, g_i)_{i\in I}$ for some $I \subseteq [k]$ such that $f \circ f_i = g_i$ when restricted to $\hat  N_i$.
\end{proposition}

\begin{proof}
  The proof follows from a close reading of the arguments of Burton~\cite{burton14}. We start by using Theorem~\ref{t:crushing}, which states that  $Y'$ is obtained from $Y$ by applying zero or more of the following operations:
  \begin{enumerate}
  \item undoing connected sums,
  \item cutting open along properly embedded disks,
  \item filling boundary spheres with $3$-balls,
  \item deleting $3$-ball, $3$-sphere, $\mathbb{R}P^3$, $L_{3,1}$ or $S^2 \times S^1$ components.
  \end{enumerate}

  Since $Y$ is irreducible, the only components appearing from undoing
  connected sums are $3$-spheres. Furthermore, since $Y$ is boundary
  irreducible, the only pieces that can appear when cutting along properly
  embedded disks are $3$-balls, and it is easy to see that such a cutting and
  the deletion of the $3$-ball does not change the homeomorphism type of the
  manifold. Therefore, no $\mathbb{R}P^3$, $L_{3,1}$ or $S^2 \times S^1$ components ever appear. \blue{Since $Y$ has non-empty boundary, there were also no such components to start with}. Thus since removing $S^3$ summands does not change the homeomorphism type, we obtain that $Y'$ is a disjoint union $Y'_1, \dots, Y'_\ell$ where each of $Y'_2, \dots, Y'_\ell$ are homeomorphic to a 3-ball or to a 3-sphere; and $Y'_1$ is homeomorphic to $Y$ via a homeomorphism $f\colon Y \to Y'_1$. The remaining thing to verify is that $f$ preserves the boundary triangulation.

In order to do so, we first recall that as explained by Burton~\cite{burton14}, the map $f$ is defined in two steps: first shrinking $N$ to a point (using the quotient topology) and choosing the side that is not a $3$-ball or a $3$-sphere and thus is homeomorphic to $Y$, and then in a second step applying local flattening operations which in our case do not change the homeomorphism type, as pictured in Figure~7 of Burton~\cite{burton14}.
  
If $N$ is a sphere, $N$ does not intersect the boundary of $Y$ and thus has no quadrilateral disk in any tetrahedron incident to a triangle of $\partial Y$. It follows, as in the proof of Proposition~\ref{p:crush_ess_sphere}, that each such tetrahedron is kept intact by the crushing. Then the map $f$ sends each such tetrahedron of $Y$ to its intact copy in $Y'$, (except maybe for a small neighborhood of a vertex not on $\partial Y$). In particular, it sends each triangle on $\partial Y$ to its intact copy on $\partial Y'_1$.

If $N$ is a disk, since $Y$ is boundary irreducible, it follows that $\partial N$ is a contractible normal curve on a component $T_1$ of $\partial Y$. The other components of $\partial Y$ are untouched by $N$ and by the same argument as for spheres, $f$ preserves the boundary triangulations on these other components. The component $T_1$ is a one-vertex triangulation of a torus, and thus the only normal isotopy class that is contractible is the vertex-linking curve. During the first step of the crushing, shrinking this vertex-linking curve to a point leaves the one-vertex triangulation unchanged. During the second step, the only local flattening operations involving boundary triangles is the flattening of triangular pillows~\cite[Figure~6(a)]{burton14}, which in our case never identifies two triangles on the boundary (since this would remove the boundary component and thus change the homeomorphism type). Therefore, in this case too, $f$ sends each triangle on $\partial Y$ to its intact copy on $\partial Y'_1$.

For the second conclusion, we first observe that since $N$ does not meet any tetrahedron of any $f_i(\hat L_i)$ in a quadrilateral, all the tetrahedra in the degenerate layered solid tori are surviving tetrahedra after the crushing. We denote by $I$ the set of indices of degenerate layered solid tori which are in $Y'_1$ after the crushing. Since the homeomorphism $f$ is defined by sending each tetrahedron to its surviving copy, and thus each degenerate layered solid torus to its surviving copy, for any $i$ in $I$, we therefore have that $f \circ f_i = g_i$ when restricted to $\hat  N_i$.
\end{proof}

The following proposition provides assumptions to guarantee that normal spheres or disks do intersect degenerate layered solid tori nicely.

\begin{proposition}
\label{p:meet_meridionally}
  Let $X$ be a triangulated manifold with degenerate layered solid tori
  $(\hat L_1,f_1), \dots, (\hat L_k,f_k)$, \blue{whose slopes are assumed to be large}. Consider arbitrary core curves $\hat \lambda_i$,
  each in the interior of $\hat L_i$, for $i
  \in [k]$, and assume that after we remove an open regular
  neighborhood of an arbitrary subcollection of $f_1(\hat \lambda_1), \dots,
  f_k(\hat \lambda_k)$, we obtain a boundary irreducible
  manifold. Given $i \in [k]$ and a normal sphere or normal disk
  $P$ in $X$, let $\hat P_i$ be the preimage surface in $\hat L_i$. Then for every $i$ and
  $P$ as above either there is a meridional disk in $\hat P_i$, or
  $\hat P_i$ meets $\hat L_i$ only in vertex linking disks.
\end{proposition}

\begin{proof}
  Let $P$ be a normal sphere or a normal disk in $X$. Note that $\hat P_i$ is necessarily
  a planar surface as $f_i$ is a homeomorphism on the interior of $\hat L_i$. Let
  $\hat Q$ be a component of $\hat P_i$ in $\hat L_i$ for some $i \in [k]$. Then, by
  Proposition~\ref{prop:LST}, $\hat Q$ may be a meridional disk, a vertex linking
  disk, or an annulus. If, for a given $i \in [k]$, we have only meridional
  disks or vertex linking disks, then we satisfy the conclusion of the proposition
  (for this $i$). Thus, let us assume, for a fixed $i$, that at least one such
  $\hat Q$ is an annulus and no such $\hat Q$ is a meridional disk.

  Let $\hat \kappa$ be a core curve of $\hat Q$. Then $\kappa := f_i(\hat
  \kappa)$ is a
  curve in $P$. Without loss of generality, we can assume that $\kappa$ is
  innermost meaning that it bounds a disk $D$ in $P$ which does not contain any other such
  a core curve of an annulus component of $\hat P_i$ (for our specific $i$; we do
  not mind core curves of annuli of $\hat P_j$ with $j \neq i$).

  We can choose the core curve $\hat \lambda_i$ of $\hat L_i$ that avoids
  $\hat P_i$, as each component is either an annulus or a vertex-linking disk. Let
  $\hat N_i$ be a regular neighborhood of $\hat \lambda_i$ which still
  avoids $\hat P_i$.
  Take $\hat A$ to be an annulus (not necessarily properly embedded) in the closure
  of $\hat L_i \setminus \hat N_i$ such that one of its boundaries coincides with
  $\hat \kappa$ and the other boundary belongs to $\partial \hat N_i$. Then
  $f_i(\hat A) \cup
  D$ is a (possibly self-intersecting) compressing disk for the closure of $X
  \setminus f_i(\hat N_i)$. By the loop theorem (see for example Hempel~\cite[Section~4]{hempel20223}), it is possible to obtain an honest
  compressing disk contradicting the assumptions. 
\end{proof}

Putting the two previous results together, we obtain the following proposition which is the main result of this section.

\begin{proposition}
  \label{p:crushto0efficient}
  Let $X$ be a connected, orientable, triangulated manifold such that each
  component of $\partial X$ is a torus with a one vertex triangulation. Let
  $\Gamma = (\gamma_1, \dots, \gamma_k)$ be a partial collection of \blue{large} slopes (possibly empty). Assume that $X$
  is $\Gamma$-irreducible and $\Gamma$-boundary irreducible\blue{, and that $X(\Gamma)$ has non-empty boundary}. Let $\TT$ be the
  triangulation of $X(\Gamma)$ deduced from the triangulation of $X$. That is,
  each boundary component $T_i$ of $\partial X$ containing $\gamma_i$ is filled
  with the minimal layered solid torus $L_i$ corresponding to $\gamma_i$, for
  $i \in [k]$. 

  Then $X(\Gamma)$ admits a
  triangulation $\TT_0$ with the following properties:
  \begin{enumerate}[(i)]
    \item $\TT_0$ is $0$-efficient.
    \item $\TT_0$ agrees with $\TT$ on $\partial X(\Gamma)$, i.e., there is a homeomorphism $h: (X(\Gamma),\TT) \rightarrow (X(\Gamma),\TT_0)$ such that $h_{|\partial X(\Gamma)}$ preserves the triangulations of the boundary. 
    \item $X(\Gamma)$ with the triangulation $\TT_0$ is a triangulated manifold
      with degenerate layered solid tori $\{(L_i, f_i)\}_{i \in I}$
      for some $I \subseteq [k]$ and 
      suitable maps $f_i$ for $i \in I$. (Note that $L_i$ for $i \in I$ is a
      model torus for $\TT_0$ while it is an actual nondegenerate torus in $\TT$.)
    \item The number of tetrahedra of $\TT_0$ not contained in $\bigcup_{i \in
      I} f_i(L_i)$ is at most the number of tetrahedra of $\TT$ not
      contained in $L_1 \cup \cdots \cup L_k$.
  \end{enumerate}
\end{proposition}

\begin{proof}
  For each $i \in [k]$ we fix a core curve $\lambda_i$ in $L_i$ and a regular
  neighborhood $N_i$ of $\lambda_i$ in the interior of $L_i$. 
  We gradually build triangulations $\TT_1, \dots, \TT_s$ of $X(\Gamma)$
  with the following properties for every $j \in [s]$:

  \begin{itemize}
    \item[(ii)] $\TT_j$ agrees with $\TT$ on $\partial X(\Gamma)$.
    \item[(iii)] $X(\Gamma)$ with the triangulation $\TT_j$ is a triangulated manifold
      with degenerate layered solid tori $\{(L_i, f_i)\}_{i \in I}$
      for some $I \subseteq [k]$ and suitable maps $f_i$ for $i \in I$. (Here $I$ and $f_i$ depend on
      $j$ but we suppress it in the notation for sake of readability.)
    \item[(iv)] The number of tetrahedra of $\TT_j$ not contained in
      $\bigcup_{i \in I}f_i(L_i)$ is at most the number of tetrahedra of $\TT$ not
      contained in $L_1 \cup \cdots \cup L_k$.
    \item[(v)] Whenever $I' \subseteq I$,
      consider the manifold $X_{I'}$ obtained from $X(\Gamma)$ by removing the
      interiors of regular neighborhoods $f_{i'}(N_{i'})$ of curves
      $f_{i'}(\lambda_{i'})$ for all $i' \in I'$. Then $X_{I'}$ is
      homeomorphic to $X(\Gamma')$ where $\Gamma'$ consists of $\gamma_i$ such that $i \in [k] \setminus I'$. (Note that
      this is a property of $\TT_j$ as $f_{i'}$ depend on $\TT_j$.)
  \end{itemize}

  As $\TT_1$ we take the triangulation $\TT$. Then (ii), (iii) and (iv) are
  easily satisfied with $I = [k]$ and identity maps in item (iii). For (v), the torus
  $L_{i'}$ is actually a regular neighborhood of $\lambda_{i'} =
  f_{i'}(\lambda_{i'})$ for $i' \in I'$. Thus $X(\Gamma')$ is a manifold
  obtained from $X(\Gamma)$ by removing the
      interiors of (pairwise disjoint) regular neighborhoods of curves $f_{i'}(\lambda_{i'})$ for
      all $i' \in I'$. By the regular neighborhood theorem (see Rourke and Sanderson~\cite[Proposition~3.24]{rourkesanderson}), $X(\Gamma')$
      and $X_{I'}$ are homeomorphic.

  We intend to build $\TT_{j+1}$ from $\TT_j$ by crushing a normal sphere or a disk
  which is not vertex-linking, if possible (and possibly discarding
  components that are balls or spheres). This always removes at least one
  tetrahedron as such a normal sphere or disk contains at least one
  quadrilateral. In particular, this means that we have to stop at some point
  and at this moment, we obtain a $0$-efficient triangulation $\TT_s$. Then, it
  is sufficient to set $\TT_0 := \TT_s$. It remains to show that $\TT_{j+1}$
  can be obtained from $\TT_j$ while maintaining the properties, unless $\TT_j$
  is already 0-efficient.

  Let $j \geq 1$, assume that $\TT_j$ is already built. Let $P$ be a normal
  sphere or disk for $\TT_j$ which is not vertex linking. We apply
  Proposition~\ref{p:crush_sphere_or_disk} while setting $Y$ to be $X(\Gamma)$
  with the triangulation $\TT_j$. As hinted above, we set $\TT_{j+1}$ as
  the triangulation of $X(\Gamma)$ corresponding to $Y'_1$ in the notation of
  Proposition~\ref{p:crush_sphere_or_disk}. More precisely, we regard
  $\TT_{j+1}$ as the preimage of the triangulation of $Y'_1$ under the map $f$
  of Proposition~\ref{p:crush_sphere_or_disk}. 
  We need to check
  that (ii)-(v) remain satisfied.

  The fact that (ii) is preserved follows immediately from Proposition~\ref{p:crush_sphere_or_disk}.

  For (iii), we first want to verify that $X(\Gamma)$ with the triangulation
  $\TT_j$ satisfies the assumptions of Proposition~\ref{p:meet_meridionally}
  with respect to the degenerate layered solid tori $\{(L_i,f_i)\}_{i \in I}$. 
  Consider the manifold $X'$ obtained by
  removing the interior of the regular neighborhood of some subcollection of
  $\{f_i(\lambda_i)\}_{i \in I}$ as in the assumptions
  of Proposition~\ref{p:meet_meridionally}. Using (v) for $\TT_j$, we know that $X'$ is
  homeomorphic to $X(\Gamma')$ for some $\Gamma'$. In particular, $X'$ is
  boundary irreducible as we assume that $X$ is $\Gamma$-boundary
  irreducible and $\Gamma' \subseteq \Gamma$. (Note also that for verifying
  the assumptions of Proposition~\ref{p:meet_meridionally} it does not matter
  which core curves/regular neighborhoods we choose.)

  Now consider a layered solid torus $(L_i, f_i)$ in the
  triangulation $\TT_j$, with $i \in I$. According to Proposition~\ref{p:meet_meridionally},
  the preimage surface for $P$ in $L_i$ either contains a meridional disk, 
  or it meets $L_i$ in vertex linking disks. In the former case,
  all tetrahedra of $f_i(L_i)$ are destroyed when crushing $P$ in $\TT_j$. Then
  we remove $L_i$ from the list of layered solid tori in item (iii) for
  $\TT_{j+1}$. In the latter case, all tetrahedra of $f_i(L_i)$ survive crushing $P$ in
  $\TT_j$ and we call $i$ a surviving index. Let $I^*$ be the set of surviving
  indices. Now, we consider $Y = X(\Gamma)$ as manifold with degenerate solid
  tori $\{(L_i, f_i)\}_{i \in I^*}$. Then we use the additional claim of
  Proposition~\ref{p:crush_sphere_or_disk} with core curves $\lambda_i$ and
  regular neighborhoods $N_i$ for $i \in I^*$. We obtain maps $g_i$ for $i \in
  I^*$ such that $Y'_1$ is a triangulated manifold with degenerate layered
  solid tori $\{(L_i, g_i)\}_{i \in I^*}$. Consequently, $X(\Gamma)$ with the
  triangulation $\TT_{j+1}$ is a triangulated manifold with degenerate solid
  tori $\{(L_i, f^{-1} \circ g_i)\}_{i \in I^*}$ where we recall that $f$
  comes from Proposition~\ref{p:crush_sphere_or_disk} as well. We regard $\{(L_i,
  f^{-1} \circ g_i)\}_{i \in I^*}$ as the list of layered solid tori from item
  (iii) for $\TT_{j+1}$. We remember, for a later use, that $f^{-1} \circ g_i =
  f_i$ when restricted to $N_i$ according to the conclusion of
  Proposition~\ref{p:crush_sphere_or_disk}.

  The fact that condition (iv) is preserved immediately follows from the
  construction above.

  Finally, for (v), we use the notation introduced in (iii). In particular $I$
  is the index set corresponding to $\TT_j$ while $I^* \subseteq I$ is the set
  of surviving indices playing the role of $I$ for $\TT_{j+1}$. 
  In order to verify (v) for $\TT_{j+1}$, we consider $I' \subseteq I^*$. 
  Let $X_{I'}^j$ be the manifold obtained from $X(\Gamma)$ by removing the
  interiors of $f_{i'}(N_{i'})$ for $i' \in I'$. By condition (v), for
  the triangulation $\TT_j$, $X^j_{I'}$ is homeomorphic to $X(\Gamma')$ where
  $\Gamma'$ consists of those $\gamma_i$ that $i \in [k] \setminus I'$. We also
  consider the manifold $X_{I'}^{j+1}$ obtained from $X(\Gamma)$ by removing the
  interiors of $(f^{-1} \circ g_{i'})(N_{i'})$ for $i' \in I'$. (Recall that the maps
  $f^{-1} \circ g_{i'}$ are the maps defining the layered solid tori for
  $\TT_{j+1}$ as discussed in (iii)). Our goal is to verify
  that $X_{I'}^{j+1}$ is homeomorphic to $X(\Gamma')$, thus it is sufficient to
  verify that $X_{I'}^{j}$ is homeomorphic to $X_{I'}^{j+1}$. In fact,
  $X_{I'}^{j+1} = X_{I'}^j$ due to the fact mentioned earlier that $f_{i'}$ and
  $f^{-1} \circ g_{i'}$ agree on $N_i$.
\end{proof}

\section{The average length estimate}\label{sec:ale}

Let $(\hat L, f)$ be a degenerate layered solid torus inside a triangulated
manifold $X$. By the \emph{slope of $\hat L$}, we mean the slope of the meridian in $\partial \hat L$. We are now ready to establish the average length estimate for $0$-efficient triangulations.

\begin{proposition}
\label{p:ale}
Let $X$ be an orientable, irreducible and boundary irreducible triangulated manifold
  with degenerate layered solid tori $(\hat L_1, f_1), \dots, (\hat L_k, f_k)$
  and with a $0$-efficient triangulation. Assume that $\partial X \neq  \emptyset$ and that all boundary components of $X$ are tori. Assume also that
  $X$ embeds into $S^3$. Let $\sigma_1, \dots, \sigma_k$ be the slopes of $\hat L_1, \dots,
  \hat L_k$ respectively, assume that they are large and write $\|\Sigma\|=\prod_{i=1}^k \|\sigma_i\|$.

  Then $X$ contains a normal or almost normal planar surface $P$ which meets
  some boundary component of $X$ in a slope $\sigma$ of complexity bounded by
  $2^{O(t'+k)}\|\Sigma\|^{O(1)}$ where $t'$ is the number of tetrahedra of $X$
  which do not belong to any of $L_1, \dots, L_k$. Furthermore, this slope is a meridian, i.e., there is an embedding $i:X\hookrightarrow S^3$ so that $\sigma$ bounds a disk in $S^3 \setminus i(X)$.
\end{proposition}

The proof relies on the following technical lemma, whose proof is deferred to the next section.

\begin{restatable}{lemma}{blackmagic}\label{l:blackmagic}
  Let $X$ be a manifold with two boundary components $T_1$ and $T_2$
  homeomorphic to tori (and possibly with other boundary components).
  Assume that $X$ contains a properly embedded annulus $A$ such that $\partial A$ has one component in $T_1$ and another component in $T_2$. Assume that $P$
  is a properly embedded planar surface in $X$ which meets $A$ transversally
  and every arc of intersection of $A$ and $P$ meets both $T_1$ and $T_2$. (The
  intersection of $A$ and $P$ may also contain loops.) \blue{Let us also
  assume, for $i \in \{1,2\}$, that $A \cap T_i$ and $P \cap
  T_i$ are essential and mutually snug.}
  Let $N$ be the regular
  neighborhood of $T_1 \cup T_2 \cup A$ and let $Q$ be a component of $P \cap
  N$ which contains at least one arc of intersection of $P$ and $A$. Let $a$ be
  the number of arcs of intersection of $P$ and $A$ in $Q$. Then either
  \begin{enumerate}[(a)]
    \item the number of components of intersection of $\partial Q \cap (T_1 \cup
      T_2)$ is at least $a/2$; or
    \item $\partial Q$ meets $T_1$ in exactly one component as well as it meets
      $T_2$ in exactly one component.
  \end{enumerate}
\end{restatable}

\begin{proof}[Proof of Proposition~\ref{p:ale}]
  We first distinguish the special case where $X$ is homeomorphic to $T \times I$. Note that in a torus, the group of homeomorphisms acts transitively on the set of slopes, and thus in $T \times I$ the set of homeomorphisms also acts transitively on the set of slopes of one of the boundaries. It follows that when one glues a solid torus along one of the boundaries, one always gets the same manifold, no matter the attaching map, and it is easy to see that it is a solid torus. Since a solid torus embeds in $S^3$, it follows that in $T \times I$, every slope is meridional, and the result of the proposition holds trivially by taking any normal essential annulus connecting the two boundaries of $T \times I$ with a slope of complexity $O(1)$.

 We now handle the general case, where we can therefore assume that $X$ is not homeomorphic to $T\times I$ (this will be used in the proof of Claim~\ref{cl:mainclaim}). Since $X$ embeds in $S^3$, we know from the Fox re-embedding theorem~\cite{Fox1948imbedding} that it admits an embedding into $S^3$ where $S^3 \setminus \interior(X)$ is a disjoint collection of solid tori. Therefore $X$ is homeomorphic to the exterior of a link $L$ in $S^3$. By Theorem~\ref{th:PlanarMeridional}, it follows that there exists a connected planar almost meridional surface in $X$ which is either essential, or strongly irreducible and boundary strongly irreducible. Such a surface is not contained in a ball since it intersects the boundary essentially. By Theorem~\ref{th:normalization}, this surface is isotopic to a normal surface or an almost normal surface, which we denote by $P$ in both cases. Among all the possible choices of such a surface $P$ (including over all possible Fox re-embeddings), we choose one for which the boundary has minimal complexity.
The surface $P$ may intersect the degenerate layered solid tori, defining (almost) quasi normal pieces as explained in Section~\ref{s:quasi_decomposition}. By Proposition~\ref{prop:LST}, the slope $\mu_i$ of an intersection of $P$ with a degenerate layered solid torus $(\hat L_i,f_i)$ has complexity $O(\|\sigma_i\|)$. Then we consider $P$ as the (Haken) sum of quasi fundamentals, as given by Proposition~\ref{prop:numberfundamentals}:

\[ P= \sum k_j F_j \textrm{ and thus } \partial P=\sum k_j \partial F_j.\]

  Let $M := (\mu_1, \dots \mu_k)$\blue{, where some $\mu_i$ might be empty}. By Theorem~\ref{th:fundamental}, the complexity of each quasi fundamental surface $F_j$ is $2^{O(t'+k)}\|M\|^{O(1)}=2^{O(t'+k)}\|\Sigma\|^{O(1)}$.

If $P$ is essential, its boundary $\partial P$ is also essential, otherwise we could find a compression disk. Since $X$ is irreducible and boundary irreducible, this is also the case if $P$ is strongly irreducible, see~\cite[Lemma~3.8]{bachman2013almost}. As explained in the preliminaries on normal curves on a standard triangulation of the torus, since $\partial P$ is essential, the boundary of each summand
  $F_j$ is either empty, or essential as well. 
  \begin{claim}[Essentially~{\cite[Lemma~11.6]{mstw18}}]\label{cl:positive}
    No normal $F_j$ satisfies $\chi(F_j) > 0$.
  \end{claim}

  \begin{proof}
    The surfaces $F_j$ with $\chi(F_j) > 0$ may be spheres, projective planes or disks. Normal
    spheres cannot occur because the triangulation of $X$ is $0$-efficient. Projective
    planes cannot occur due to the fact that $X$ is irreducible and orientable;
    see~\cite[Proposition~4.2]{mstw18}. Finally, the disks would be compressing
    disks as each $F_j$ has a tight essential boundary (if nonempty). But we assume that  $X$ has incompressible boundary.
  \end{proof}

\begin{claim}[Essentially~{\cite[Lemma~11.7]{mstw18}}]\label{cl:compann}
  No $F_j$ is a compressible annulus.
\end{claim}

\begin{proof}
  A compressible annulus has trivial boundary by~\cite[Proposition~4.2]{mstw18}
  but each $F_j$ has a nontrivial boundary (if nonempty). 
\end{proof}

\begin{claim}\label{cl:easy-case}
  If some $F_j$ is an annulus with both boundaries on the same component $T$
  of $\partial X$; or some $F_j$ is the M\"{o}bius band (with boundary on
  $T$), then $P$ and $F_j$ meet $T$ in the same slope. Consequently, the
  complexity of this slope is bounded by $2^{O(t'+k)}\|\Sigma\|^{O(1)}$.
\end{claim}

\begin{proof}

 Let $\sigma$ be the slope of $P$ on $T$. Because $\partial P$ is essential,
  $\sigma$ is nontrivial and $P$ meets $T$ in a collection of curves with slope
  $\sigma$. Consider an $F_i$ (if it exists) such that $\partial F_i \cap T \neq \emptyset$. We
  know that both $F_j$ and $F_i$ meet $T$ in nontrivial slopes. Recall also
  that $T$ is triangulated via a one-vertex triangulation because the
  triangulation of $X$ is 0-efficient.
  By~\cite[Proposition~3.7]{js03}, since $F_j$ and $F_i$ are compatible, the slopes of $F_j$ and $F_i$ are either
  the same or complementary. (For using~\cite[Proposition~3.7]{js03}, we point
  out that although $F_i$ and $F_j$ are fundamentals in our quasi (almost)
  normal surface theory, they are (almost) normal surfaces as well considering
  the quasi (almost) normal pieces decomposed into (almost) normal pieces.
  Now if any such summand $F_i$ has a
  complementary slope then there are necessarily trivial curves in $\partial P
  \cap T$. This contradicts that $P$ meets $T$
  essentially. Thus every such $F_i$ meets $T$ in the same slope as $F_j$.
  Thus all these slopes have to be equal to $\sigma$ which finishes the first
  conclusion.

  The complexity of $\sigma$ is bounded by the length of the boundary of $F_j$. Since the weight of $F_j$ is bounded by $2^{O(t'+k)}\|\Sigma\|^{O(1)}$, so is the length of its boundary.
\end{proof}

\begin{claim}\label{cl:mainclaim}
If $F_j$ is a normal annulus with boundary curves on distinct components of $\partial X$, then either $F_j$ has the same slope as $P$ on both its boundaries, or
  $k_j \leq 3 |\partial P|$.
\end{claim}

\begin{proof}
  Let us denote by $T_1$ and $T_2$ the two components of $\partial X$ incident to $F_j$ and by $\beta_1$ and $\beta_2$ the boundary slopes of $F_j$ on them. We write $P=P'+k_jF_j$, where $P'$ has no $F_j$ summand and we denote by $\alpha_1$ and $\alpha_2$ the multicurves forming the intersections of $P'$ with $T_1$ and $T_2$, i.e., $\alpha_i=\partial P' \cap T_i$ for $i=\{1,2\}$. Since $P$ has essential boundary on $T_1$ and $T_2$, by Lemma~\ref{l:normalsigns}, all the intersections between snug normal curves representing $\beta_1$ and $\alpha_1$ have the same normal sign, and similarly for $\beta_2$ and $\alpha_2$. Now, $P'$ is normal or almost normal and $F_j$ is normal and up to applying a normal isotopy to one of them we can assume that they intersect transversely, away from the $1$-skeleton of $\mathcal{T}$, and minimally within each tetrahedron of $\mathcal{T}$. The intersections between $P'$ and $F_j$ form closed curves or arcs incident to the boundaries $T_1$ and $T_2$. It follows from the definition of normal sign that arcs necessarily connect intersections of $\partial P'$ and $\partial F_j$ of \emph{opposite sign} (see for example~\cite[Lemma~5.6]{mstw18}). Since, as we saw, all the intersections $\alpha_i \cap \beta_i$ on a torus $T_i$ have the same sign, it follows that each intersection on $T_1$ is connected via one such arc to an intersection on $T_2$ and thus we have $|\alpha_1 \cap \beta_1|=|\alpha_2 \cap \beta_2|$. If this number is zero, each $\alpha_i$ is empty or consists of curves parallel to $\beta_i$. Thus since $\partial P=\partial P'+k_j \partial F_j$, $F_j$ has the same slope as $P$ on both its boundaries. In that case, the claim is proved, so we assume henceforth that $|\alpha_1 \cap \beta_1|=|\alpha_2 \cap \beta_2| \neq 0$, and therefore $|\partial P' \cap \beta_1|\neq 0$.

  \begin{figure}
    \begin{center}
      \includegraphics[width=9cm]{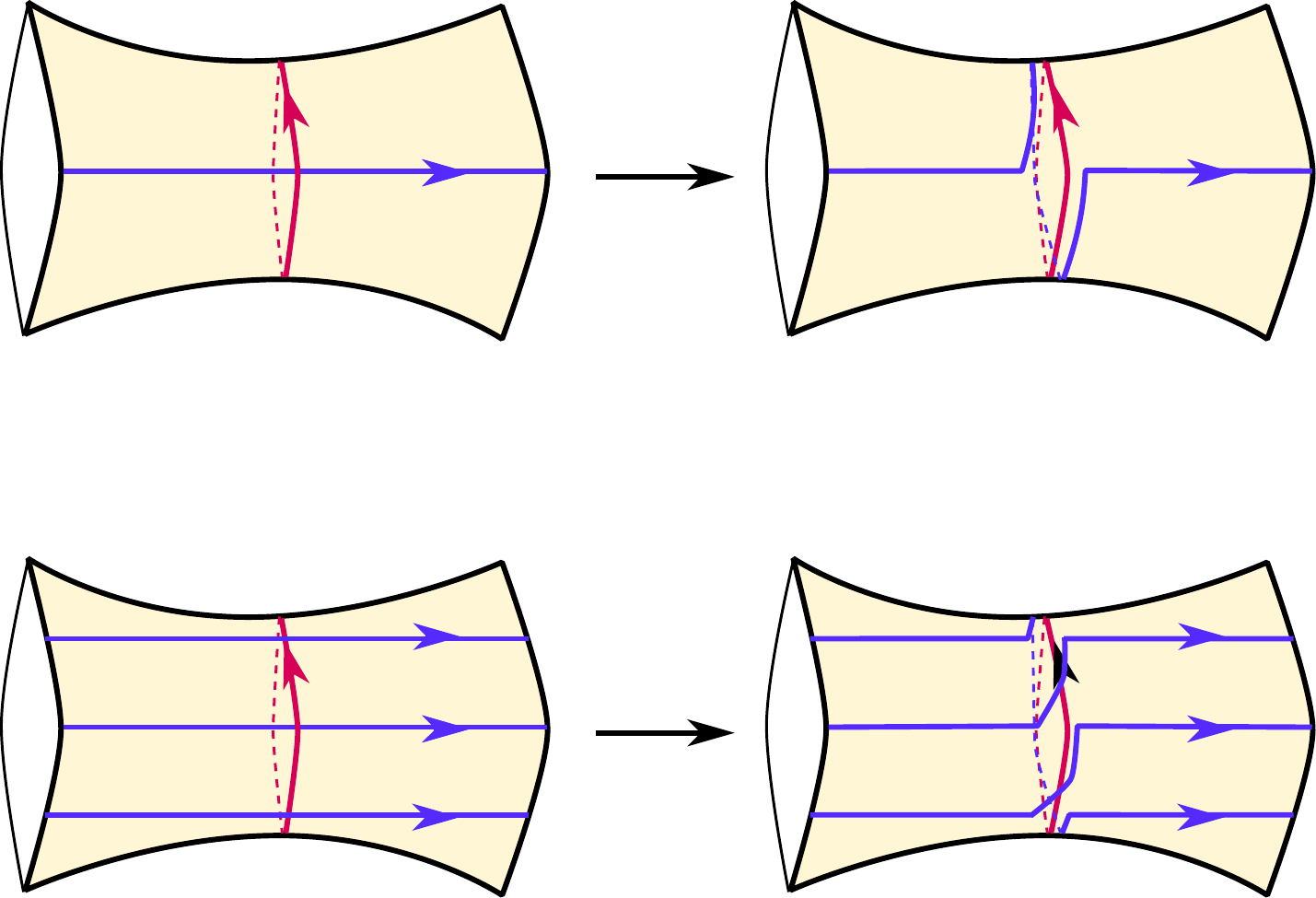}
      \caption{Top: A (full) Dehn twist, twisting everything once along a curve. Bottom: A fractional Dehn twist of fraction $1/3$.}
        \label{fig:fractional}
    \end{center}
  \end{figure}

  \textbf{First step:}  We first prove that $k_j \leq |\alpha_1 \cap \beta_1|$.  Since all the intersections between snug normal curves representing $\beta_1$ and $\alpha_1$ have the same normal sign, it follows that geometrically, $\partial P \cap T_1$ is obtained from $\partial P' \cap T_1$ by applying $k_j/|\alpha_1 \cap \beta_1|$ fractional Dehn twists on $T_1$ along the slope $\beta_1$ (see Figure~\ref{fig:fractional} for an illustration of fractional Dehn twists). Similarly, the intersections between normal curves representing $\beta_2$ and $\alpha_2$ are all of the same sign, and $\partial P \cap T_2$ is obtained from $\partial P' \cap T_2$ by applying $k_j/|\alpha_2 \cap \beta_2|$ fractional Dehn twists on $T_2$  along the slope $\beta_2$.

  Let us now assume for contradiction that $k_j > |\alpha_1 \cap \beta_1|$. Then the fractional Dehn twists on $T_1$ and $T_2$ have fraction greater than $1$, and thus we can define non-fractional Dehn twists on $T_1$ and $T_2$ taking $\partial P= \partial P'+ k_j \partial F_j$ to $\partial P'+ (k_j- |\alpha_1 \cap \beta_1|) \partial F_j$. Furthermore, since the intersections $\alpha_1 \cap \beta_1$ are connected to the intersections $\alpha_2 \cap \beta_2$ along disjoint arcs of $F_j$, one can extend these Dehn twists continuously along each slice $S^1 \times \{\cdot\}$ of the annulus $F_j$ (where we think of the annulus $F_j$ as $S^1 \times [0,1]$ where $S^1 \times \{0\} \subseteq T_1$ and $S^1 \times \{1\} \subseteq T_2$). Therefore we obtain a homeomorphism $h$ of $X$ that is the identity outside of a regular neighborhood of $F_j$: geometrically this amounts to extending the regular exchange at each extremity of an intersection arc in $P' \cap F_j$ to the entirety of this arc.

  We can now conclude: the image $h(P)$ of $P$ under this homeomorphism can be (almost) normalized without altering its boundary (this follows from Theorem~\ref{th:normalization} and recalling that isotopy and normal isotopy coincide for normal curves on $1$-vertex triangulations of tori). Since $P$ is almost meridional for an embedding $i$, then $h(P)$ is almost meridional for $i \circ h^{-1}$. Thus we obtain a connected almost meridional planar surface which is essential or strongly irreducible and boundary strongly irreducible. It has boundary of smaller complexity than $P$, contradicting our minimality assumption in the choice of $P$.

  \textbf{Second step:} We now aim at proving that $|\alpha_1 \cap \beta_1| \leq 3  |\partial P|$. As explained in the first step, the intersections $\partial P \cap F_j$ are obtained from $\partial P' \cap F_j$ by applying fractional Dehn twists along $\beta_1$ and $\beta_2$ on $T_1$ and $T_2$. Since a fractional Dehn twist along a curve does not change the number of intersections with that curve, we have that $|\partial P \cap F_j|=|\partial P' \cap F_j|=|\alpha_1 \cap \beta_1|+|\alpha_2 \cap \beta_2|=2|\alpha_1 \cap \beta_1|$. So it suffices to bound $|\partial P \cap F_j|=2|\partial P \cap \beta_1|$.
  Similarly as before, by applying normal isotopies, we can assume that $\partial P$ and $\beta_1$ (and $\partial P$ and $\beta_2$) are snug, and that $P$ and $F_j$ intersect transversely, away from the $1$-skeleton of $\mathcal{T}$ and minimally within each tetrahedron of $\mathcal{T}$. And similarly to the first step, by Lemma~\ref{l:normalsigns}, the intersections of $\partial P \cap F_j$ on $T_1$ (respectively $T_2$) all have the same normal sign. Therefore, applying~\cite[Lemma~5.6]{mstw18} to $P$ and $F_j$ shows that each intersection $\partial P \cap F_j$ on $T_1$ is connected by an arc of $P \cap F_j$ to an intersection $\partial P \cap F_j$ on $T_2$ (in particular no arc of $P \cap F_j$ connects a torus $T_i$ to itself).

We define a multi-graph $G$ as follows: the vertices are
  connected components of $P \cap T_i$ and we put an edge between two vertices
  whenever an intersection arc of $P \cap F_j$ joins the two connected
  components. Since $P$ is a planar surface, $G$ can be thought as a plane
  graph where every connected component of $P \cap T_i$ has been shrunk to a
  vertex. We now
  apply Lemma~\ref{l:blackmagic}, with $F_j$ for the properly embedded
  annulus. Rephrased in the language of $G$, its two conclusions are that $G$ can be partitioned into subgraphs $G_1, \ldots, G_m$ such that each
  $G_k$ either (a) has at least half as many vertices as edges or (b) consists
  of exactly two vertices. 
  
  Following the definitions, we have $|\partial P \cap
  \beta_1|=|\partial P \cap \beta_2|=\sum_k |E(G_k)|$ while $\sum_k
  |V(G_k)|=|\partial P \cap (T_1 \cup T_2)|\leq |\partial P|$, and thus the
  sum of all the edges of all the graphs $G_k$ of type (a) will contribute $2 |\partial P|$ to the bound on $|\partial P \cap
  \beta_1|$.

  Therefore we focus on graphs $G_k$ of type (b). Let us look at two adjacent
  edges $e_1$ and $e_2$ (for the circular order around either of the vertices)
  corresponding to arcs $a_1$ and $a_2$ on $P\cap F_j$. We claim that $e_1$
  and $e_2$ cannot be homotopic on $P$. Indeed, otherwise $a_1$ and $a_2$ would
  cobound a rectangle $R$ on $P$ with a segment $s_1$ of $P\cap T_1$ and a
  segment $s_2$ of $P \cap T_2$. By an innermost disk argument, this rectangle $R$ can be isotoped to have its interior disjoint from $F_j$. Then one could apply surgery to $F_j$,
  replacing one of the two rectangles between $a_1$ and $a_2$ by $R$, thereby
  obtaining another annulus $A$ between $T_1$ and $T_2$. Then if either $A$ and $F_j$ have the same boundary slope on $T_1$ or $A$ has a trivial boundary slope, it means that $\partial P$ and $\beta_1$ form a bigon on $T_1$, which is impossible due to the snugness assumption. We thus reach a contradiction by Lemma~\ref{l:stronglemma} and
  because $X$ is not homeomorphic to $T \times I$. Therefore, $e_1$ and $e_2$ cannot be homotopic on $P$, and since $P$ is planar, this implies that there is at least
  one boundary of $P$ between any two adjacent edges around a vertex of $G_k$. \blue{We claim that we can therefore charge one different boundary of $P$ for each different edge of
  each $G_k$ of type (b). Indeed, this can be done by considering an innermost graph $G_k$ of type (b). In $G_k$, each inner face of degree $2$ can be charged to a boundary of $P$ it contains, while the outer face can be charged to one of the two vertices of $G_k$. Since in $G_k$, the number of edges equals the number of faces, every edge gets charged to a different boundary. Then one can contract $G_k$ to the single uncharged vertex and induct.} It follows that the number of edges of all $G_k$ of
  type (b) is bounded by $|\partial P|$.

  Overall, we obtain that $k_j \leq |\partial P \cap \beta_1|\leq 3 |\partial P|$, as desired.
\end{proof}

\begin{claim}[Essentially~{\cite[Lemma~11.11]{mstw18}}]\label{cl:negEuler}
If we denote by $J$ the set of indices of summands for which $F_j$ has negative Euler characteristic, then $\sum_J k_j \leq |\partial P|$.
\end{claim}

\begin{proof}
The Euler characteristic is additive under Haken sum, and we know by Claim~\ref{cl:positive} that there are no summands of positive Euler characteristic except possibly for the one almost normal summand, which has Euler characteristic at most $2$. It follows that $\chi(P)\leq 2 +\sum_J k_j \chi(F_j)$, where by definition of $J$ each of the $\chi(F_j)$ is at most $-1$. Since $P$ is planar, we have $\chi(P)=2-|\partial P|\leq 2+\sum_J k_j \chi(F_j) \leq 2-\sum_J k_j$ and the result follows.
\end{proof}

We now have all the tools to complete the proof. We write the Haken sum decomposition into quasi (almost) normal surfaces:

\[ P= \sum_j k_j F_j \textrm{ and thus } \partial P=\sum_j k_j \partial F_j,\]
with the aim of bounding the length of one of the components of $\partial P$. We distinguish two cases.

If one of the $F_j$ summands is a M\"{o}bius band, or an annulus with both boundaries on the same component $T$ of $\partial X$, Claim~\ref{cl:easy-case} shows that $P$ has the same boundary slope as $F_j$ on $T$ and that its complexity is bounded by $2^{O(t'+k)}\|\Sigma\|^{O(1)}$. If $k_j>1$, then $P$ has at least two boundary components with this slope, and thus, since $P$ is almost meridional, the slope is meridional.

Similarly, if one of the $F_j$ summands is an annulus with boundaries in distinct components and with the same slope as $P$ on both its boundaries, these two slopes have complexity bounded by $2^{O(t'+k)}\|\Sigma\|^{O(1)}$ and one of them is meridional since $P$ is almost meridional, thus the theorem is proved.

Otherwise, we investigate separately the summands involved in the decomposition $\partial P=\sum_j k_j \partial F_j$. Each of the $F_j$ satisfies at least one of the following conditions.

\begin{enumerate}
\item $\partial F_j=\emptyset$;
\item $F_j$ is almost normal;
\item $F_j$ has inessential boundary;
\item $F_j$ is normal and has positive Euler characteristic;
\item $F_j$ is a compressible annulus;
\item $F_j$ is a normal annulus with both boundaries on the same component or a
  Möbius band;
\item $F_j$ is a normal annulus with boundaries on distinct components; or
\item $F_j$ has negative Euler characteristic.
\end{enumerate}

We analyse these separately:

\begin{itemize}
\item The surfaces in case (1) have no boundary and thus can be discarded from the decomposition $\partial P=\sum k_j \partial F_j$.
\item Case (2) occurs at most once since there is at most one almost normal piece.
\item Case (3) does not happen because $P$ has essential boundary.
\item Case (4) does not happen by Claim~\ref{cl:positive}.
\item Case (5) does not happen by Claim~\ref{cl:compann}.
\item Whenever Case (6) happens, by the discussion above, either we have found a meridional slope of complexity $2^{O(t'+k)}\|\Sigma\|^{O(1)}$, or $k_j=1$. 
\item By Claim~\ref{cl:mainclaim}, by the discussion above, either we have found a meridional slope of complexity $2^{O(t'+k)}\|\Sigma\|^{O(1)}$, or the indices $j$ for which $F_j$ is in case (7) satisfy $k_j\leq3|\partial P|$.
\item By Claim~\ref{cl:negEuler}, the indices $j$ for which $F_j$ is in case (8) satisfy $\sum_j k_j\leq|\partial P|$.
\end{itemize}

In all cases, we have that, for every summand with nonempty boundary, $k_j \leq 3|\partial P|$ and thus we obtain that, coordinate-wise,

\[\partial P \leq 3|\partial P| \sum_j  \partial F_j.\]

Since the decomposition was given by Proposition~\ref{prop:numberfundamentals}, there are $2^{O(t')}\|\Sigma\|^{O(1)}$ summands in this sum. Since $P$ is almost meridional, at least $|\partial P| -1$ of its boundary components are meridional (note that $|\partial P| >1$ since otherwise $P$ would be a compressing disk for $\partial X$).

It follows that the complexity of at least one of the boundary components of $P$ which is meridional can be bounded by $3\frac{|\partial P|}{|\partial P|-1}\sum_j \|\partial F_j\|$, which is at most $2^{O(t'+k)}\|\Sigma\|^{O(1)}$ by Theorem~\ref{th:fundamental}. This concludes the proof.
\end{proof}

We now have all the tools to prove our main technical result, providing a bound on the size of a short meridian in a $\Gamma$-irreducible and $\Gamma$-boundary irreducible triangulation. For $X$ a triangulated 3-manifold with toroidal boundaries and $\Gamma$
a partial collection of slopes on $\partial X$, by $\|\Gamma\|$ we denote the
product of the complexities of slopes in $\Gamma$. (For empty $\Gamma$, we set
$\|\Gamma\| = 1$.)

\begin{theorem}
  \label{t:ale}
 Let $X$ be a triangulated manifold with $t$ tetrahedra, such that each
  component of $\partial X$ is a torus with a one vertex triangulation. Let
  $\Gamma = (\gamma_1, \dots, \gamma_k)$ be a partial collection of \blue{large} slopes (possibly empty). Assume that $X$
  is $\Gamma$-irreducible and $\Gamma$-boundary irreducible. Let $\TT$ be the
  triangulation of $X(\Gamma)$ deduced from the triangulation of $X$. That is,
  each boundary component $T_i$ of $\partial X$ containing $\gamma_i$ is filled
  with the minimal layered solid torus $L_i$ corresponding to $\gamma_i$, for
  $i \in [k]$.
  
  If $X(\Gamma)$ embeds in $S^3$ and $X(\Gamma)$ has a nonempty
  boundary, then there exists a slope $\sigma$ on a boundary component of $X(\Gamma)$ such that the complexity of $\sigma$ in $\TT$ is bounded by $2^{O(t)}\|\Gamma\|^{O(1)}$, and this slope is a meridian, i.e., there is an embedding $i:X(\Gamma) \hookrightarrow S^3$ so that $\sigma$ bounds a disk in $S^3 \setminus i(X)$.
\end{theorem}

\begin{proof}
  We first apply Proposition~\ref{p:crushto0efficient}, which provides us with a triangulation $\TT_0$ of $X(\Gamma)$. By item (i) of that proposition, this triangulation is $0$-efficient. By item (iii), it contains degenerate layered solid tori $(\hat L_i, f_i)$ for $i$ in some subset $I$ of $[k]$. Importantly, for $i$ in $I$, the model torus $L_i$ is the same torus $L_i$ that was used to fill the boundary component $T_i$ of $X$, and the slope of $L_i$ is exactly $\gamma_i$. By item (iv) of Proposition~\ref{p:crushto0efficient}, the number of tetrahedra of $\TT_0$ which are not in any of these degenerate layered solid tori is at most $t$. Since $X$ has at least $k$ toroidal boundaries, we have that $2t \geq k$, and thus $O(t+k)=O(t)$. Then we can apply Proposition~\ref{p:ale} to $\TT_0$, thus obtaining a slope $\sigma$ of complexity $2^{O(t)}\|\Gamma\|^{O(1)}$ bounding a disk in some embedding of $(X,\TT_0)$ into $S^3$. By item (ii) of Proposition~\ref{p:crushto0efficient} there is a homeomorphism $h:(X(\Gamma),\TT_0) \rightarrow (X(\Gamma),\TT)$ preserving the boundary triangulations. Thus the slope $h(\sigma)$ has complexity $2^{O(t)}\|\Gamma\|^{O(1)}$ in $\TT$, and since $h$ is a homeomorphism, $h(\sigma)$ also bounds a disk in some embedding of $(X(\Gamma),\TT)$ into $S^3$.\end{proof}

\section{Planar surfaces in a neighborhood of an annulus connecting two tori}\label{sec:blackmagic}

The aim of this section is to prove Lemma~\ref{l:blackmagic}. The analysis will involve solving a relatively simple Diophantine equation, which we first investigate.

\begin{lemma}
\label{l:diophantine}
  The equation
\[
  a\left(\frac1x + \frac1y + \frac1z - 1\right) = 2
\]
 has the following solutions $(a,x,y,z)$ in positive integers. All solutions
  are obtained by permuting $x$, $y$ and $z$ in the list below.
  \begin{enumerate}[(a)]
    \item $\bigl(\frac{2ty'z'}{y'+z'},1,ty',tz'\bigr)$ where $y'$ and $z'$ are coprime
      positive integers and $t$ is a positive integer such that $y'+z'$ divides
      $2t$,
    \item $(2t,2,2,t)$ where $t$ is a positive integer.
    \item $(12, 2, 3, 3)$, $(24, 2, 3, 4)$, and $(60, 2, 3, 5)$.
  \end{enumerate}
\end{lemma}

\begin{proof}
  It is routine to check that the aforementioned 4-tuples are solutions. It
  remains to check that there are no other solutions. Let $(a,x,y,z)$ be a solution and without loss of generality assume that $x \leq y \leq z$.

 If $x = 1$, then the equation is equivalent with
\[a = \frac{2yz}{y+z}. \]
 Let $y = ty'$ and $z = tz'$ where $y'$ and $z'$ are coprime. Then we get
\[a= \frac{2ty'z'}{y'+z'}.\]
 Because $y'$ and $z'$ are coprime, we also get that $y' + z'$ is coprime with
  $y'$ as well as with $z'$. Consequently, because $a$ must be an integer,
  $y'+z'$ has to be a divisor of $2t$. This is a solution according to (a).

 If $x = 2$ and $y = 2$, then the equation is equivalent with $\frac az = 2$ which
  gives a solution according to (b), setting $t = z$.

  If $x = 2$ and $y = 3$, then the equation is equivalent with 
\[a\left(\frac{1}z - \frac16\right) = 2\]
  which gives $z < 6$. This gives solutions according to (c).

  If $x = 2$ and $y \geq 4$, then 
  \[\frac 1x + \frac 1y + \frac 1z \leq \frac 12 + \frac 14 + \frac 14 = 1.\]
 Hence the equation has no solution.

  Similarly, if $x \geq 3$, then
  \[\frac 1x + \frac 1y + \frac 1z \leq \frac 13 + \frac 13 + \frac 13 = 1;\]
 and the equation has no solution.
\end{proof}

We are now ready to prove Lemma~\ref{l:blackmagic}, which we restate for convenience.

\blackmagic*

\begin{proof}
We can decompose $N$ into a regular neighborhood $N_1$ of $T_1$ homeomorphic to
  $T_1 \times I$, a regular neighborhood $N_2$ of $T_2$ homeomorphic to $T_2
  \times I$ and a \emph{remainder} $R$ homeomorphic to $(A \setminus
  (N_1 \cup N_2)) \times I$. From now on let $i \in \{1,2\}$. By $T_i'$ we
  denote the boundary component of $N_i$
  different from $T_i$. The remainder $R$ meets $N_i$ in an
  annulus $A_i \subseteq T_i'$. Let $\alpha_i := A \cap T_i'$ and $\kappa_i
  := Q \cap T_i'$. The annulus $A_i$ is the regular neighborhood of
  $\alpha_i$ in $T_i'$. The curves $\alpha_i$ are connected while $\kappa_i$ may
  have more components. See Figure~\ref{f:Ts_and_A} while following the
  construction.

  \begin{figure}
    \begin{center}
      \includegraphics[scale=.9]{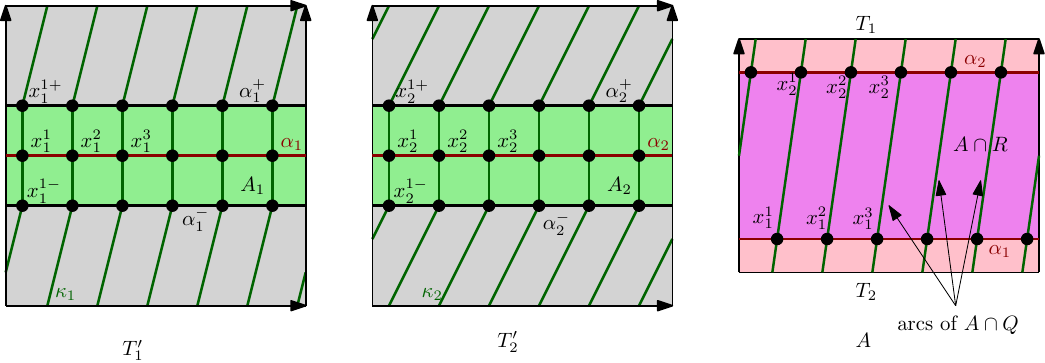}
      \caption{Intersections of $T_1$, $T_2$ and $A$ with other objects. In
      this example, $a = 6$, $d_1 = 1$ and $d_2 = 2$.}
      \label{f:Ts_and_A}
    \end{center}
  \end{figure}

  Because $P$ and $A$ are properly embedded, they meet transversally, and every
  arc of intersection of $A$ and $P$ meets both $T_1$ and $T_2$; we get that
  $a$ is equal to the number of intersections between $\alpha_1$ and
  $\kappa_1$ as well as the number of intersections between  $\alpha_2$ and $\kappa_2$. Let $x_1^1, \dots, x_1^a$ be the intersections of
  $\alpha_1$ and $\kappa_1$ in this cyclic order along $\alpha_1$. Let $x_2^j$
  be the intersection of $\alpha_2$ and $\kappa_2$ contained in the same arc of
  intersection of $Q$ and $A$ for $j \in \{1,\dots,a\}$. Note that $x_2^1,
  \dots, x_2^a$ also appear in this cyclic order along $\alpha_2$ as the
  intersection arcs of $Q$ and $A$ do not intersect inside the annulus $A \cap R$.

  Now we consider $R$ as the product $(A \cap R) \times I$ where $I = [-1,1]$
  and we identify $(A \cap R)$ with $(A \cap R) \times \{0\}$. We set
  $\alpha^+_i$ to be the arc $(A \cap R) \times \{1\}$ and $A_i$ and
  $\alpha^-_i$ to be the arc $(A \cap R) \times {-1}$ and $A_i$. We also set
  $x^{j+}_i$ to be the point of intersection of $\kappa_i$ and $\alpha^+_i$
  which is connected to $x^j_i$ by a subarc of $\kappa_i$ inside $A_i$.
  Analogously, we define $x^{j-}_i$ (on $\kappa_i$ and $\alpha^-_i)$, for $j
  \in \{1,\dots,a\}$. Each $x^{j+}_i$ is connected to some $x^{j'-}_i$ by a
  subarc of $\kappa_i$ avoiding $\alpha_i$. \blue{(This follows from the
  assumption that $A \cap T_i$ and $P \cap T_i$ are essential and mutually
  snug; thus $x^{j+}_i$ cannot be connected to $x^{j'+}_i$.)} Note that the difference $j' - j$
  modulo $a$ 
  does not depend on the choice of $j$ and we denote this difference by $d_i$.
  Let $T_3$ be the component of $N$ different from $T_1$ and $T_2$. Next we
  want to show that the number of components of $\partial Q$ inside $T_1$,
  $T_2$ or $T_3$ can be computed from the knowledge of $a$, $d_1$ and $d_2$. We
  will also show that the Euler characteristic of $Q$ can be computed from the
  knowledge of $a$, $d_1$ and $d_2$ (thus only some choices of $a$, $d_1$ and
  $d_2$ may correspond to a planar surface).

  The number of components of $\partial Q$ in $T_i$ for $i \in \{1,2\}$ equals the number of
  components $\kappa_i$. It is easy to check that $x^j_i$ and $x^{j'}_i$ belong
  to the same component of $\kappa_i$ if and only if $j'-j$ is divisible by
  $\gcd(a,d_i)$. Thus the number of such components is $\gcd(a,d_i)$. (Each
  component corresponds to a residue class modulo $\gcd(a,d_i)$.)

  In order to determine the number of components of $\partial Q$ in $T_3$, note
  that some of the points $x^{j+}_i$ and $x^{j-}_i$ belong to every such
  component. Consider a component $\gamma$ of $\partial Q \cap T_3$ containing
  $x^{j+}_1$ for some $j$. This component contains also $x^{j+}_2$ considering
  the trace of $\gamma$ on $A \cap R \times \{1\}$. Subsequently, it contains
  $x^{(j+d_2)-}_2$ according to the definition of $d_2$. Next, it contains
  $x^{(j+d_2)-}_1$ considering the trace of $\gamma$ on $A \cap R \times
  \{-1\}$. Finally, it contains $x^{(j+d_2-d_1)+}_1$ according to the
  definition of $d_1$. Altogether, if a component $\gamma$ of $\partial Q \cap T_3$
  contains a point $x^{j+}_1$, then it also contains $x^{(j+d_3)+}_1$ where
  $d_3 := d_2 - d_1$. In addition, it follows from the consideration above that
  these two points are consecutive points from $X^+_1 := \{x^{1+}_1, \dots,
  x^{a+}_1\}$ along $\gamma$ and $\gamma$ has to meet some such point. We
  conclude that $x^{j+}_1$ and $x^{j'+}_1$ belong to the same component of
  $\partial Q \cap T_3$ if and only if $j' - j$ is divisible by $\gcd(a,d_3)$;
  and the number of such components is $\gcd(a,d_3)$.

 Now we compute the Euler characteristic of $Q$: Note that $Q$ decomposes into
 a disjoint collection of annuli $Q \cap (N_1 \cup N_2)$ and strips $Q \cap R$.
 The Euler characteristic of each annulus is $0$ and because the collection is
 disjoint, the Euler characteristic of the union of these annuli is also $0$.
 Each strip meets two annuli and thus it decreases the Euler characteristic by
 $1$. The number of strips is equal to the number of intersection arcs of $Q$
 and $A$, that is, to $a$. We get that the Euler characteristic of $Q$ is equal
 to $-a$. The surface $Q$ is planar (assuming that it is connected) only if
 $\chi(Q) = 2 - c$ where $c$ is the number of components of $\partial Q$.
 Therefore we get

\[
  \gcd(a,d_1) + \gcd(a,d_2) + \gcd(a,d_3) - a = 2.
\]

 Setting $x := a/\gcd(a,d_1), y := a/\gcd(a,d_2)$ and $z := a/\gcd(a,d_3)$, we see that
 the $4$-tuple $(a,x,y,z)$ is a positive solution of the Diophantine equation
 from Lemma~\ref{l:diophantine}. In addition, $a/x$, $a/y$ and $a/z$ must be
 integers. We also remark that the number of components of $\partial Q \cap
 T_1$ is $a/x$ and the number of components of $\partial Q \cap T_2$ is $a/y$.
 Thus in order to arrive at the conclusion (a) of this lemma, it is sufficient
 to show that $a/x + a/y \geq a/2$; equivalently $1/x + 1/y \geq 1/2$.
 
 Now we distinguish cases according to which solution in Lemma~\ref{l:diophantine} we get.

 If $(a,x,y,z)$ is the solution (up to a permutation of $x$, $y$ and $z$) from
 the case (a) of Lemma~\ref{l:diophantine}, then we conclude that
 $\frac{2z'}{y'+z'}$ and $\frac{2y'}{y'+z'}$ must be integers as $a/x$, $a/y$
 and $a/z$ are integers. Assume that $y' \leq z'$, then 
 \[
   \frac{2y'}{y'+z'} \leq \frac{y' + z'}{y'+z'} = 1.\]
Thus the inequality above has to be equality. We conclude that $y' = z'$.
Consequently $y' = z' = 1$ because $y'$ and $z'$ are coprime. Similarly, we
conclude $y' = z' = 1$ if $z' \leq y'$. Thus $(a,x,y,z) = (t,1,t,t)$ for some
positive integer $t$ up to a possible permutation of $x$, $y$ and $z$. If $z
\neq 1$, then $1/x + 1/y \geq 1 \geq 1/2$ and we arrive at conclusion (a) of this lemma.
If $z = 1$, then $a/x = a/y = 1$, thus we arrive at conclusion (b) of this
lemma.

 If $(a,x,y,z)$ is the solution from the case (b) of Lemma~\ref{l:diophantine},
 up to a permutation of $x, y$ and $z$, we get $1/x + 1/y \geq 1/2 + 1/z \geq  1/2$ as required. Similarly, if $(a,x,y,z)$ is the solution from the case (c)
 of Lemma~\ref{l:diophantine},  up to a permutation of $x, y$ and $z$, we get
 $1/x + 1/y \geq 1/3 + 1/5 \geq 1/2$ as required.
\end{proof}

\section{Solid torus and 3-sphere recognition}\label{S:3-sphere}

We first show how to algorithmically recognize solid tori in our setting. 

\begin{proposition}\label{p:recognizesolidtorus}
Let $X$ be an orientable, connected, triangulated manifold with $t$ tetrahedra, such that
  each component of $\partial X$ is a torus with a one vertex triangulation.
  Let $\Gamma = (\gamma_1, \dots, \gamma_k)$ be a partial collection of \blue{large} slopes
  (possibly empty). Assume that $X$ is $\Gamma$-irreducible. 

  Then, there exists an algorithm running in time $2^{O(t)} \|\Gamma\|^{O(1)}$ deciding whether, for any $\Lambda \subseteq \Gamma$, $X(\Lambda)$ is homeomorphic to a solid torus. Furthermore, in the positive case, the algorithm can decide in the same running time whether $X(\Gamma)$ embeds in $S^3$.
\end{proposition}

\begin{proof}
  We first count the number of connected components in the boundary of $X(\Gamma)$. If there is exactly one, we continue with $X(\Gamma)$. If there are none, we continue separately for each manifold $X(\Lambda)$ obtained for a subset $\Lambda\subset \Gamma$ of size $|\Gamma|-1$. If there are more than one, we can already conclude that no $X(\Lambda)$ for $\Lambda \subseteq \Gamma$ is homeomorphic to a solid torus. \blue{Since $X(\Lambda)$ is irreducible and has boundary a single torus, it is a solid torus if and only if it contains a compression disk. Indeed, taking two copies of this compression disk $D$ and doing a surgery with $\partial X(\Lambda) \setminus \partial D$ yields a $2$-sphere which bounds a ball by irreducibility. Gluing back this ball along $D$ yields a solid torus.  Then by Proposition~\ref{prop:vertexsolutions}, if such a compression disk exists, there exists one, call it $D$, that is a vertex $D$-quasi normal surface. For each layered solid torus $L_i$, we can guess the $D$-quasi normal pieces in $L_i$ in time $\prod_{i=1}^k \|\gamma_i\|^{O(1)}$ since by Proposition~\ref{prop:LST}, there are $O(1)$ possible types for each slope $\sigma_i$ of complexity $O(\|\gamma_i\|)$. By Theorem~\ref{th:fundamental}, we can enumerate all the vertex $D$-quasi normal surfaces in time $2^{O(t)} \|\Gamma\|^{O(1)}$, and for each of them test whether it is a disk and whether the boundary is essential (see Remark~\ref{remark:bitcomplexity}). Then $X(\Lambda)$ is homeomorphic to a solid torus if and only if one of these tests is positive.}

  If $X(\Gamma)$ is a solid torus, then it embeds in $S^3$. So we now consider the case where $X(\Lambda)$ is a solid torus for some $\Lambda$ with $|\Lambda|=|\Gamma|-1$, and by the previous paragraph, we have found a compression disk $D$ for $X(\Lambda)$, of boundary slope $\delta$. Since $X(\Gamma)$ has no boundary, it embeds in $S^3$ if and only if it is homeomorphic to $S^3$. By construction, $X(\Gamma)$ is obtained from $X(\Lambda)$ by gluing a solid torus on the unique boundary of $X(\Lambda)$, such that the meridional slope is some prescribed $\gamma$. Therefore, $X(\Gamma)$ is the gluing of two solid tori provided with meridional slopes $\gamma$ and $\delta$. It is well-known (see for example~\cite[Chapter~9.B]{rolfsen2003knots}) that such a $X(\Gamma)$ is a $3$-sphere if and only if the intersection number between $\gamma$ and $\delta$ is exactly one. Computing this intersection number can be done in polynomial time from the normal coordinates of $\gamma$ and $\delta$: see for example Schaefer, Sedgwick, \v{S}tefankovi\v{c}~\cite[Theorem~1(f)]{schaefer2002algorithms}. Alternatively, since we are working in the very constrained standard triangulation of the torus, one can directly convert the normal coordinates of $\gamma$ and $\delta$ into homology classes for $\gamma$ and $\delta$ using the tools of Section~\ref{ss:normalcurves}, and using that the intersection number of curves of homology $(p,q)$ and $(p',q')$ on a torus is $|pq'-p'q|$. (Note that in our setting, we could even afford computing this intersection number in time polynomial in the \emph{uncompressed} coordinates for $\gamma$ and $\delta$, which is much easier.) Then we output that $X(\Gamma)$ is the $3$-sphere, if this intersection number is exactly one.
\end{proof}

The next proposition shows how to algorithmically recognize $3$-spheres in our setting, which is a bit more involved.

\begin{proposition}\label{p:3-sphere}
Let $X$ be an orientable, connected triangulated manifold with $t$ tetrahedra, such that
  each component of $\partial X$ is a torus with a one vertex triangulation.
  Let $\Gamma = (\gamma_1, \dots, \gamma_k)$ be a partial collection of \blue{large} slopes
  (possibly empty). Assume that $X$ is $\Gamma$-irreducible and
  $\Gamma$-boundary irreducible. 

  Then, there exists an algorithm running in time $2^{O(t)} \|\Gamma\|^{O(1)}$ deciding whether $X(\Gamma)$ is homeomorphic to the $3$-sphere.
\end{proposition}

  The proof follows from the classical exponential-time algorithm for $3$-sphere recognition~\cite{cassonthree,thompson1994thin}, we follow the presentation of Schleimer~\cite{schleimer11}.

\begin{proof}
We denote by $\TT$ be the triangulation of
  $X(\Gamma)$ deduced from the triangulation of $X$. That is, each boundary
  component $T_i$ of $\partial X$ containing $\gamma_i$ is filled with the
  minimal layered solid torus $L_i$ corresponding to $\gamma_i$, for $i \in
  [k]$.
  
  \blue{The first step of the algorithm is to test that $X(\Gamma)$ has no boundary, and that $X(\Gamma)$ has the homology of a $3$-sphere, which can be done in time polynomial in $t$ and the bit-complexity of $\Gamma$.} 

  The second step of the algorithm is to make the triangulation $\TT$
  0-efficient.  This is done inductively, in a way identical to the proof of
  Proposition~\ref{p:crushto0efficient}. We maintain at each step that we work
  with a triangulation $\TT$ with at most $k$ degenerate layered solid tori
  $\{(L_i, f_i)\}_{i \in I}$  for some $I \subseteq [k]$ of meridional slopes
  $(\gamma_i)_{i \in I}$ and at most $t$ tetrahedra outside of these degenerate
  layered solid tori. The main step is to find a non-vertex linking sphere and
  crush it. This is made algorithmic as follows: \blue{if there exists a non-vertex
    linking normal $2$-sphere $S$, by Proposition~\ref{prop:vertexsolutions}, there is one which is a vertex $S$-quasi normal surface. As in the proof of Proposition~\ref{p:crushto0efficient}, the hypothesis that $X$ is $\Gamma$-irreducible and
  $\Gamma$-boundary irreducible allows us to use Proposition~\ref{p:meet_meridionally}, and thus we have that $S$ intersects each degenerate layered solid torus either meridionally, along vertex-linking disks or not at all, therefore we can guess the $S$-quasi normal pieces in time $2^{O(k)}$.
    By Theorem~\ref{th:fundamental}, we can enumerate all the vertex $S$-quasi normal surfaces in time $2^{O(t)} \|\Gamma\|^{O(1)}$. For each such quasi-normal surface, as per Remark~\ref{remark:bitcomplexity}, we can test in time polynomial in its complexity whether it is a non-vertex-linking sphere. This takes time $2^{O(t)} \|\Gamma\|^{O(1)}$. Once such a sphere has been found, we crush it.}

\blue{We obtain a manifold triangulation
  $\TT'$, which may be disconnected or empty. By Theorem~\ref{t:crushing}, the crushing procedure mostly preserves embeddability in $S^3$, except that it might delete $\mathbb{R}P^3$, $L_{3,1}$ or $S^2 \times S^1$ components (even though $\TT$ is irreducible, the crushing procedure might still delete exactly one of those). Since $\TT$ has the homology of a $3$-sphere, this can be readily detected by comparing with the homology of $\TT'$: if any such deletion occurs we can output that $\TT$ is not homeomorphic to a $3$-sphere. If $\TT'$ is empty, i.e., every tetrahedron has been crushed, then $\TT$ is homeomorphic to a $3$-sphere. Otherwise, as in Proposition~\ref{p:crush_sphere_or_disk}, we have that $\TT$ is homeomorphic to a
  $3$-sphere if and only if each connected component of $\TT'$ is. Furthermore, since $S$ intersects each degenerate layered solid torus either meridionally, along vertex-linking disks or not at all, we have that in $\TT'$ each degenerate layered solid torus is either destroyed or completely preserved.}

  Each such crushing reduces the number of tetrahedra \blue{outside of the layered solid tori or the number of degenerate layered solid tori} by at least one. Therefore after at most $O(t)$ such crushing steps, we
  reach a 0-efficient triangulation $\TT'$ with at most $k$ degenerate layered
  solid tori $\{(L_i, f_i)\}_{i \in I}$  for some $I \subseteq [k]$ and
  meridional slopes $(\gamma_i)_{i \in I}$ and at most $t$ tetrahedra outside
  of these degenerate layered solid tori. Therefore the computation of this
  $\TT'$ can be done in time $2^{O(t)} \|\Gamma\|^{O(1)}$.

\blue{We now consider each connected component $\TT^j$ of $\TT'$ separately. Since
  each $\TT^j$ is 0-efficient, it is known that if it has at least $2$ vertices, it is a $3$-sphere (see Jaco and Rubinstein~\cite[Proposition~5.1]{jr03}). Otherwise, it follows from the work of
  Thompson~\cite{thompson1994thin} that it is homeomorphic to a $3$-sphere if
  and only if it contains an almost normal sphere $S^j$ with an octagonal piece. By Proposition~\ref{prop:vertexsolutions}, if there is such an almost normal sphere $S^j$, there is one which is a vertex $S^j$-quasi almost normal surface. As before, we can guess the $S^j$-quasi almost normal pieces with an octagonal piece in time $\|\Gamma\|^{O(1)}$ since, by Proposition~\ref{prop:LST}, there are $O(1)$ possible types of them for each slope. Then, by Theorem~\ref{th:fundamental} we can enumerate all vertex $S^j$-quasi almost normal $2$-spheres in time $2^{O(t)} \|\Gamma\|^{O(1)}$, and for each as per Remark~\ref{remark:bitcomplexity}, we can test in time polynomial in its complexity whether it is an almost normal sphere with an octagonal piece. Finally, we can output that $\mathcal{T}$ is a $3$-sphere exactly if one such almost normal sphere with an octagonal piece has been found in each connected component $\TT^j$.}
\end{proof}

\section{Correctness and complexity of the algorithm}\label{S:correctness}

In this section, we prove correctness of the $\EMB(X,\Gamma)$ algorithm and
provide an upper bound on its running time. This will prove
Theorem~\ref{t:main}.

\begin{lemma}\label{l:preprocessing}
  At the end of the pre-processing algorithm $\PREP(X)$, assuming that $X$ has a
  nonempty boundary, we obtain a \red{possibly disconnected} manifold $X'$ which embeds into a disjoint collection of $3$-spheres if and only if $X$ is a link complement.
\end{lemma}

\begin{proof}
  Since a link complement is connected and orientable, Step 0a is 
self-explanatory, so we can assume that $X$ is connected and orientable after
these two steps. Then, it follows from Fox's re-embedding
theorem~\cite{Fox1948imbedding} that $X$ is a link complement if and only if it
  embeds in $S^3$. Step 0b, does not change the topology of the manifold by
  Proposition~\ref{prop:preprocessing}, thus the lemma follows. (We also use
  that embeddability into a single $3$-sphere is equivalent to embeddability
  into a collection of $3$-spheres for a connected manifold.)
\end{proof}

\begin{lemma}
\label{l:N_properties}
  Let $(X, \Gamma)$ be an admissible input for the $\EMB$-algorithm \blue{where
  each slope in $\Gamma$ is large}. Assume
  that $X(\Gamma)$ is connected and that $X$ is not $\Gamma$-irreducible. Then
  $X(\Lambda)$ for some $\Lambda \subseteq \Gamma$ contains a
  non-vertex-linking normal sphere $N$
  which intersects each layered solid torus (from the closure of
  $X(\Lambda)\setminus X$) \blue{in at least one meridional disk. (But we do not
  require that each component of the intersection is a meridional disk.)}

  In addition, consider \blue{$X(\Lambda)$} \red{$X(\Gamma)$} as a manifold with
  degenerate solid tori $(L_1,\id), \dots,  (L_k, \id)$ where $L_1, \dots, L_k$
  are the layered solid tori of \blue{$X(\Lambda)$} which are not in $X$.
  Then $N$ can be taken so that \blue{it is a vertex $N$-quasi normal surface
  in $X(\Lambda)$.}
\end{lemma}

\blue{
\begin{proof}
Since $X$ is not $\Gamma$-irreducible, $X(\Lambda)$ contains an essential
  sphere $S$ for some $\Lambda \subseteq \Gamma$. We take a $\Lambda$ minimal
  with this property and assume that $S$ corresponds to this $\Lambda$. By
  Proposition~\ref{prop:vertexsolutions}, there is an essential sphere $N$ in
  $X(\Lambda)$ which is a vertex $N$-quasi normal surface. In addition, $N$ has
  to intersect each layered solid torus corresponding to $\Lambda$ in at least
  one meridional disk, otherwise the intersection of $N$ and a layered solid
  torus contradicting this assumption can be removed by an isotopy,
  contradicting our initial choice of $\Lambda$. Indeed, by
  Proposition~\ref{prop:LST} and the largeness assumption, $N$ intersects each layered solid torus along
  meridional disks, vertex-linking disks or boundary-parallel annuli. However,
  vertex-linking disks and boundary-parallel annuli can be isotoped away.
\end{proof}
}

\begin{corollary}
\label{c:step2}
  Each application of Step~\ref{step:crush} of the $\EMB(X, \Gamma)$ algorithm either
  certifies that $X(\Gamma)$ does not embed into $S^3$, or does not change
  embeddability into the disjoint union of $S^3$. Step 2 can be implemented so
  that the search for $N$ takes time at most $2^{O(t)}\|\Gamma\|^{O(1)}$ where
  $t$ is the number of tetrahedra of $X$. If $N$ is found, then $(Y', \Gamma')$
  can be constructed in time polynomial in $t$ and the bit complexity of $\Gamma$. 
  If $N$ is not found, then $X$ is
  $\Gamma$-irreducible.
\end{corollary}

\blue{
  \begin{proof}
First we explain the search for $N$. Let us start with the assumption that $X$
    is not $\Gamma$-irreducible. Consider $\Lambda$ and the sphere from
    Lemma~\ref{l:N_properties}; however, denote this sphere $N'$ (as this need
    not be yet the desired sphere from Step 2 of the algorithm). In particular,
    $N'$ is a vertex $N'$-quasi normal
    sphere. 

    We intend to enumerate all $N'$-quasi normal spheres using
    Theorem~\ref{th:fundamental} but before we enumerate them, we do not know
    $N'$ yet. (We just know that it exists under the assumption that $X$
    is not $\Gamma$-irreducible.) Similarly, we do not know $\Lambda$ in
    advance.

    In order to circumvent this problem, we first guess $\Lambda$ in $2^k =
    2^{O(t)}$ ways, where $k$ is the number of curves in $\Gamma$. Then we
    guess the quasi normal pieces used by $N'$. For a specific $\gamma \in
    \Lambda$, let $L_\gamma$ be the layered solid torus corresponding to
    $\gamma$. By Proposition~\ref{prop:LST}, there are at most $O(\|\gamma\|)$
    admissible quasi normal pieces in $L_\gamma$ but at most three of them may
    be really determined by $N'$. Thus, altogether, there are
    $\|\Gamma\|^{O(1)}$ choices for quasi normal pieces corresponding to $N'$.
    We perform all such guesses, and for a specific guess, we can enumerate all
    vertex quasi normal surfaces in time $2^{O(t)}\|\Gamma\|^{O(1)}$. (Note that
    the theorem and its proof apply even if we only specify the quasi normal
    pieces without the knowledge of the surface $P$ from the statement of the
    theorem.) For each surface we found, we test whether it is a
    non-vertex-linking sphere in spirit of Remark~\ref{remark:bitcomplexity} (by checking connectedness, computing the Euler
    characteristic and checking that it contains a quadrilateral). We also
    check whether it intersects each solid torus corresponding to $\Lambda$ in
    at least one meridional disk (by checking the coefficients on quasi normal
    pieces). All these guesses and tests can be performed in time
    $2^{O(t)}\|\Gamma\|^{O(1)}$ altogether. 

    Now, let us drop the assumption that $X$ is not $\Gamma$-irreducible.
    If one of the aforementioned tests succeeds, we denote it $N$. It need not
    be $N'$ we discussed above. We do not even claim, for example, that $N$ is
    a vertex $N$-quasi normal surface or anything about $\Gamma$-irreducibility
    of $X$. However, $N$ satisfies the assumptions of
    Proposition~\ref{p:crush_ess_sphere} thus it can be used in Step 2 of
    the $\EMB(X, \Gamma)$ algorithm. Thus, application of
  Proposition~\ref{p:crush_ess_sphere} either does not change the embeddability
  into the disjoint union of spheres, or it certifies that $X(\Gamma)$ does not
  embed into $S^3$. In addition, the resulting $(Y', \Gamma')$ can be
  constructed in time polynomial in $t$ and bit complexities of $\Gamma$ and $N$. 
    This concludes since the bit complexity of $N$ is polynomial in $t$ and the bit
  complexity of $\Gamma$.

    If $N$ is not found, then $X$ is $\Gamma$-irreducible by the previous
    discussion. (Otherwise, $N'$ would be a candidate.)

\end{proof}
}

\begin{theorem} 
\label{t:correct}
 Let $X$ be a triangulated orientable $3$-manifold such that each of its
  boundary components is a torus with one-vertex triangulation. Let $\Gamma$ be
  a (possibly empty) partial collection of slopes. Then the algorithm $\EMB(X,
  \Gamma)$ outputs TRUE if and only if $X(\Gamma)$ embeds into a disjoint union of
  spheres.
\end{theorem}

\begin{proof}
\blue{We prove correctness of the algorithm by a double induction, first on $k$, where $k$ is
  the number of boundary components of $X(\Gamma)$, then on $t$ where $t$ is
  the number of tetrahedra in $X$. If $t =  0$ (and $k$ is arbitrary) we correctly output TRUE in
  Step~\ref{step:conn}. If $k = 0$ and $t \geq 1$, we still use the secondary
  induction on $t$, thus it is sufficient to start the induction when $t = 0$.
}

Now, we assume $t \geq 1$ and $k \geq 0$. In particular, $X$ is nonempty.

  If $X$ is disconnected, then Step~\ref{step:conn} provides a correct answer
  by induction \blue{(for each $(X_i, \Gamma_i)$ either $k$ decreases, or $k$ is
  preserved and $t$ decreases)} as $X(\Gamma)$ embeds into the disjoint union of 3-spheres if and only if
  each connected component does. \blue{We also remark that
  all slopes in $\Gamma_i$ are large, thus we provide a correct input $(X_i,
  \Gamma_i)$ to the $\EMB$ algorithm.}

  If $X$ is connected, then we arrive at Step~\ref{step:crush}.
  If $N$ is found, then,
  by Corollary~\ref{c:step2}, we either correctly certify that $X(\Gamma)$ does
  not embed into $S^3$, or we correctly output $\EMB(Y', \Gamma')$ by
  induction. \blue{(The boundary is preserved as argued in the proof of
  Proposition~\ref{p:crush_ess_sphere} while $Y'$ has less than $t$ tetrahedra by
  Proposition~\ref{p:crush_ess_sphere}(2). In addition, the slopes in $\Gamma'$
  are large by  Proposition~\ref{p:crush_ess_sphere}(2).)}

It remains to consider the case that $X$ is connected and $N$ is not found in
  Step~\ref{step:crush}. Then $X$ is $\Gamma$-irreducible by Corollary~\ref{c:step2} and we
  arrive at Step~\ref{step:solid_torus}. After applying the algorithm from
  Proposition~\ref{p:recognizesolidtorus} we either have that $X(\Lambda)$ is
  the solid torus for some $\Lambda \subseteq \Gamma$, or not. In the former
  case, we correctly identify whether $X(\Gamma)$ embeds in $S^3$ by
  Proposition~\ref{p:recognizesolidtorus}. In the latter case, we get that $X$
  is $\Gamma$-boundary irreducible by Lemma~\ref{l:irred_incompress}. Then
  we pass to Step~\ref{step:sphere}.

  In Step~\ref{step:sphere}, a 3-manifold without boundary embeds into 3-sphere if and only if it
is a 3-sphere. Thus, if $X$ has no boundary, we use the 3-sphere recognition
  algorithm from Proposition~\ref{p:3-sphere} to decide whether $X(\Gamma)$
  embeds in 3-sphere. 

  If $X(\Gamma)$ has boundary, we arrive at Step~\ref{step:meridian}.

  \blue{  By induction on $k \geq 1$,
  $\EMB(X(\{\gamma_i\}), \Gamma)$ as well as $\EMB(X, \Gamma \cup \{\gamma_j\})$
  is correct for $i \in [h]$ and $j \in \{h+1, \dots, m\}$ and both of them
  determine embeddability of $X(\Gamma \cup
  \{\gamma_i\})$ or $X(\Gamma \cup
  \{\gamma_j\})$ respectively. In addition, $\Gamma \cup \{\gamma_j\}$ is
  large, thus the input is correct.} 

  If $X(\Gamma)$ does not embed into $S^3$, then, a fortiori, no $X(\Gamma \cup
  \{\gamma_i\})$ (for $i \in [m]$) embeds into $S^3$ and the algorithm provides a correct
  answer.

  If $X(\Gamma)$ embeds into $S^3$, then Theorem~\ref{t:ale} implies that there
  is $i \in [m]$ such that $X(\Gamma \cup \{\gamma_i\})$ embeds in $S^3$. Thus
  we again get a correct answer. 
\end{proof}

\begin{theorem} 
\label{t:fast}
  Let $X$ be a (nonempty) triangulated orientable $3$-manifold such that each of its
  boundary components is a torus with one-vertex triangulation. Let $\Gamma$ be
  a (possibly empty) partial collection of slopes. Then the algorithm $\EMB(X,
  \Gamma)$ can be implemented so that it runs in time
  $2^{t2^{O(k+1)}}\|\Gamma\|^{2^{O(k+1)}}$ where $t$ is the number of tetrahedra of $X$
  and $k$ is the number of boundary components of $X(\Gamma)$. 
\end{theorem}

\begin{proof}
  We will prove by induction that there are constants $A, C > 0$ such that $\EMB(X,
  \Gamma)$ runs in time $f(t,k) := C 2^{Ct A^k} \| \Gamma \|^{C(A^k - 1/2)}$, allowing
  even $X$ empty. This gives the desired asymptotic bound for $X$ nonempty.
  During the induction, we treat $A$ and $C$ as fixed constants though we do
  not specify them yet. We only need that they are large enough, where `large
  enough' means that we will require that they are larger than other specific
  constants specified during the proof.
  We use the same double induction as in the proof of Theorem~\ref{t:correct};
  that is, \blue{the first induction is on $k$, the second on $t$.} We again start induction with $t = 0$. In
  this case, the algorithm finishes in Step~\ref{step:conn} in constant time at most $C$.

  For the induction step, we assume $t \geq 1$ and $k \geq 0$. We first test
  connectedness of $X$ from Step~\ref{step:conn}. This can be done in time polynomial in $t$
  and this can definitely be bounded by $\frac1{10}f(t,k)$ for sufficiently
  large $C$ (and $A > 1$).

  If $X$ is disconnected, then we decompose it into connect components
  $X_1, \dots, X_\ell$. Then for each $\gamma \in \Gamma$ we consider the
  boundary component $T$ containing $\gamma$. We put $\gamma$ in $\Gamma_j$ if
  $T$ belongs to $X_j$. Thus the time needed to perform the decomposition can
  be again bounded by $\frac{1}{10} f(t,k)$
  for sufficiently large $C$. Then, by induction, $\EMB(X_j, \Gamma_j)$, can be
  computed in time $C 2^{C t_j A^k} \| \Gamma \|^{C(A^k - 1/2)}$ for any $j
  \in [\ell]$ where $t_j$ is the number of tetrahedra in $X_j$. Note that at
  most one $t_j$ is greater than $\frac{t}2$ (and this $t_j$, if it exists, is
  at most $t-1$). Thus the time required to run
  $\EMB(X_1, \Gamma_1) \wedge \cdots \wedge \EMB(x_\ell, \Gamma_\ell)$ is at most 
  \[C 2^{C(t-1)A^k} \| \Gamma \|^{C(A^k - 1/2)} + (\ell -1)2^{C \frac{t}2 A^k} \| \Gamma
  \|^{C(A^k - 1/2)} \leq \frac12 C 2^{C t A^k} \| \Gamma \|^{A(2^k - 1/2)} =
  \frac12 f(t,k)\] for
  sufficiently large $C$ (using $\ell \leq t$). Thus the total running time for $\EMB(X_j, \Gamma_j)$ in this
  case is at most $\frac{2}{10}f(t,k) + \frac12 f(t,k) \leq f(t,k)$ as requested.

  \blue{Now we assume that $X$ is connected.} 
  By Corollary~\ref{c:step2}, Step~\ref{step:crush} can
  be implemented so that it runs in time $2^{C't} \|\Gamma\|^{C'}$ for some
  constant $C' > 0$. This is at most $\frac{1}{10}f(t,k)$ if $C$ is
  sufficiently large.

  If $N$ is found in Step~\ref{step:crush}, then we either immediately finish, or we need to
  run $\EMB(Y', \Gamma')$. In the latter case, $Y'$ has at most $t-1$
  tetrahedra by Proposition~\ref{p:crush_ess_sphere}(2). In addition, the
  number of boundary components of $Y'(\Gamma')$ is exactly $k$ as the crushing
  from Proposition~\ref{p:crush_ess_sphere} does not touch the boundary (see
  the proof). We also get $\|\Gamma'\| \leq \|\Gamma\|$ as the curves of
  $\Gamma'$ correspond to curves of $\Gamma \setminus \Lambda$ for some
  $\Lambda$ (see again the proof of Proposition~\ref{p:crush_ess_sphere}).
  Thus, by induction, $\EMB(Y', \Gamma')$ can be executed in time 
  $C 2^{C (t-1)A^k } \| \Gamma \|^{C(A^k - 1/2)}$. This is at most
  $\frac{1}{10}f(t,k)$ for sufficiently large $C$. Therefore the total time
  requested for $\EMB(X, \Gamma)$ in this case is bounded by the sum of the
  time requested in Steps~\ref{step:conn} and~\ref{step:crush} and the aforementioned
  bound, that is, by $\frac{3}{10} f(t,k) \leq f(t,k)$. 

  From now on, we assume that $N$ is not found in Step~\ref{step:crush}. According to
  Proposition~\ref{p:recognizesolidtorus}, Step~\ref{step:solid_torus} can be preformed in time
  $2^{C''t} \|\Gamma\|^{C''}$ for some
  constant $C'' > 0$. For sufficiently large $C$, this is at most $\frac{1}{10}
  f(t,k)$. If Step~\ref{step:solid_torus} finds a solid torus, then the algorithm
  terminates in time accumulated from
  Steps~\ref{step:conn},~\ref{step:crush}
  and~\ref{step:solid_torus}, which is at most
  $f(t,k)$.

  From now on, we assume that Step~\ref{step:solid_torus} did not find a solid torus.  Then we need
  to perform Step~\ref{step:sphere}. Recall that it is performed using
  Proposition~\ref{p:3-sphere}. Thus Step~\ref{step:sphere} can be implemented in time
  $2^{C'''t} \|\Gamma\|^{C'''}$ for some
  constant $C''' > 0$. Again, this is at most $\frac{1}{10}
  f(t,k)$ for sufficiently large $C$.
  If we finish in this step, then the total requested time
  comes from Steps~\ref{step:conn} to~\ref{step:sphere} which is bounded by $f(t,k)$. 

  Last but not least, we assume that we did not finish in Step~\ref{step:sphere}, that is, $X(\Gamma)$ has a
  nonempty boundary and we arrive at Step~\ref{step:meridian}. (This is the bottleneck of the
  time complexity.)

  In Step~\ref{step:meridian}, we enumerate all connected curves $\gamma_1, \dots, \gamma_m$ of length
  bounded by Theorem~\ref{t:ale}, that is, by $B = 2^{Dt} \|\Gamma\|^D$ for some
  constant $D > 0$. It is sufficient to enumerate them for each boundary
  component of $X(\Gamma)$ separately. On a single boundary component we have
  two triangles, in each triangle, there are three types of normal arcs, thus
  altogether, we have six types of normal arcs. Number of vectors with six
  integer coordinates whose sum is bounded by $B$ is given by the binomial
  coefficient $\binom{B+5}5 = O(B^5)$. Thus this is also an upper bound on the
  number of curves on a single boundary component. (In fact, this bound can be
  further optimized, each such curve is uniquely determined by the number of
  intersections with two edges on the corresponding boundary component but we
  do not need this.) The number of boundary components is $O(t)$, all curves
  can be enumerated in a polynomial time in their complexity and number
  (together with checking that we indeed get a connected closed curve for given
  normal coordinates). \blue{It is routine to reorder the curves so that we
  start with small slopes.} Thus,
  $m$ as well as the time required to enumerate all curves can be upper bounded
  by $2^{D't} \|\Gamma\|^{D'}$ for some constant $D' > 0$. 

\blue{Now, let us bound the running time of $\EMB(X(\{\gamma_i\}), \Gamma)$ when
$\gamma_i$ is small. The manifold $X(\{\gamma_i\})$ has at most $t+c$
tetrahedra for some constant $c$. Thus, by induction on $k$ (note that $k$
decreases), the running time for
$\EMB(X(\{\gamma_i\}), \Gamma)$ can be bounded by

\begin{equation}
\label{e:small}
  C 2^{C(t+c) A^{k-1}} \| \Gamma \|^{C(A^{k-1} - 1/2)}.
\end{equation}
}

  \blue{Now, assume that $\gamma_i$ is large.} Let $\Gamma_i := \Gamma \cup \{\gamma_i\}$. By
  induction on $k$ the time required to execute $\EMB(X, \Gamma_i)$ is upper
  bounded by
\begin{align*}
  C2^{C t A^{k-1}}\|\Gamma_i\|^{C(A^{k-1} -1/2)} &= 
  C2^{C t A^{k-1}}\|\Gamma\|^{C(A^{k-1}-1/2)}\|\gamma_i\|^{C(A^{k-1}-1/2)} \\
  &\leq 
C2^{C t A^{k-1}}\|\Gamma\|^{C(A^{k-1}-1/2)}2^{CDt(A^{k-1} -
1/2)}\|\Gamma\|^{CD(A^{k-1} - 1/2)} \\
  &= C2^{Ct((D+1)A^{k-1} - 1/2)}\|\Gamma\|^{C(D+1)(A^{k-1} - 1/2)}.
\end{align*}

Assuming $A \geq D+ 1$, the time requested to perform $\EMB(X, \Gamma_i)$ can
be upper bounded by
\begin{equation}
\label{e:large}
  C2^{Ct(A^k - 1/2)}\|\Gamma\|^{C(A^k - A/2)}.
\end{equation}
\blue{Note that \eqref{e:small} is upper bounded by \eqref{e:large} for sufficiently large $A$.}

Consequently \blue{$\EMB(X(\{\gamma_1\}),\Gamma) \vee \cdots \vee
\EMB(X(\{\gamma_h\}),\Gamma) \vee \EMB(X, \Gamma_{h+1}) \vee \cdots \vee \EMB(X, \Gamma_m)$} can be
executed in time
\[
  C2^{Ct(A^k - 1/2) + D't}\|\Gamma\|^{C(A^k - A/2) + D'}.
\]

For sufficiently large $C$ and $A$, this is at most $\frac{1}{10}f(t,k)$.
Together with bounds for the previous steps, we obtain that the running time
of $\EMB(X, \Gamma)$ is upper bounded by $f(t,k)$ also in this case.
\end{proof}

\begin{proof}[Proof of Theorem~\ref{t:main}]
The algorithm we use is the following: We first run the preprocessing algorithm
  $\PREP(X)$ obtaining a manifold $X'$. Then we run $\EMB(X', \emptyset)$ to
  decide whether $X'$ embeds into the disjoint union of 3-spheres.  By
  Lemma~\ref{l:preprocessing} and Theorem~\ref{t:correct}, this is indeed an
  algorithm for recognition whether $X$ is a link complement.

 Step 0a of $\PREP(X)$ can be performed in polynomial time in $t$ and by
  Proposition~\ref{prop:preprocessing}, Step 0b as well.
  \blue{By Proposition~\ref{prop:preprocessing}, $X'$ has $O(t)$ tetrahedra. Thus, by Theorem~\ref{t:fast},
  $\EMB(X', \emptyset)$ runs in time $2^{O(t)2^{O(k+1)}}$, which is again
  $2^{t2^{O(k+1)}}$ by adjusting the constant in the top $O$.} Thus the total running
  time is also of this form. However, this is also $2^{t2^{O(k)}}$ as we assume
  that $X$ has nonempty boundary and consequently $X'$ as well. 
\end{proof}

\fi

\iflipics
\bibliographystyle{plainurl}
\else
\bibliographystyle{alpha}
\fi
\bibliography{e3tori}
\blue{
\textbf{AI statement:} 
All the ideas and technical steps are by the authors. The writing was
fully done by the authors. AI models (ChatGPT Astra and Sol) were used to
proofread the text and helped in identifying errors, including some
mathematical mistakes (missing assumptions, incorrect enumeration, etc.).
Corrections were performed by the authors with a small help of ChatGPT in
one case. (Originally, we did not use vertex solutions. After the error in
enumeration we asked ChatGPT what is the standard approach to
find/enumerate fundamental normal spheres quickly. We got an answer, using
linear programming, that could probably be implemented in our quasi
(almost) normal setting. We did not use this; however, it inspired us to
use vertex solutions, which was, probably, a technically easier fix.)
}

\end{document}